\documentclass[11pt,a4paper]{article}
\usepackage[T1]{fontenc}
\usepackage{amsmath,amsthm,amssymb,geometry,xcolor}
\IfFileExists{newtxmath.sty}{\usepackage{newtxtext,newtxmath}}{}
\usepackage{microtype,fancyhdr}
\usepackage[sort&compress,numbers]{natbib}
\usepackage[bookmarksnumbered=true,colorlinks=true]{hyperref}
\definecolor{refblue}{RGB}{14,61,101}
\hypersetup{linkcolor=refblue,citecolor=refblue,urlcolor=refblue,
 pdftitle={Well-posedness and random attractors for fully locally monotone SPDEs driven by nonlinear multiplicative fractional noise},
 pdfsubject={Young integration, variational solutions and random dynamical systems}}
\allowdisplaybreaks[2]
\numberwithin{equation}{section}
\newtheorem{theorem}{Theorem}[section]
\newtheorem{lemma}{Lemma}[section]
\newtheorem{proposition}{Proposition}[section]
\newtheorem{corollary}{Corollary}[section]
\theoremstyle{definition}
\newtheorem{definition}{Definition}[section]
\newtheorem{remark}{Remark}[section]
\newcommand{\R}{\mathbb R}
\newcommand{\N}{\mathbb N}
\newcommand{\Z}{\mathbb Z}
\newcommand{\E}{\mathbb E}
\newcommand{\Prob}{\mathbb P}
\newcommand{\X}{\mathcal H}
\newcommand{\At}{\mathcal A}
\newcommand{\D}{\mathcal D}
\newcommand{\LL}{\mathcal L}

\newcommand{\ph}{\varphi}
\newcommand{\ep}{\varepsilon}
\newcommand{\om}{\omega}
\newcommand{\ka}{\kappa}
\newcommand{\dd}{\,\mathrm d}

\newcommand{\du}[2]{\langle #1,#2\rangle}
\newcommand{\vr}[3]{[#1]_{#2\text{-var};#3}}
\newcommand{\ho}[2]{[#1]_{\ka;#2}}
\newcommand{\loc}{\mathrm{loc}}
\newcommand{\dist}{\operatorname{dist}}
\newcommand{\id}{\mathrm{id}}
\newcommand{\doi}[1]{\href{https://doi.org/#1}{\nolinkurl{#1}}}
\newcommand{\ass}[1]{\smallskip\noindent{\bfseries #1}\enspace}
\begin{document}
\title{Random attractors for fully locally
monotone SPDEs driven by nonlinear multiplicative  fractional noise}
	\date{\today}
	
	\author {Guangjun Shen, Huan Zhou}

\maketitle

\thispagestyle{plain}

\medskip
\hrule height .5pt
\medskip
\begingroup\small
\noindent\textbf{Abstract}\par\smallskip
\noindent
In this paper, we study well-posedness and random attractors for fully locally monotone stochastic partial differential equations driven by nonlinear multiplicative fractional Brownian motion with Hurst index $H\in(1/2,1)$. We obtain global variational solutions and give sufficient conditions for pathwise uniqueness and the existence of pullback random attractors. For scalar noise and smooth compactly supported diffusion in finite dimensions, we characterize the concave drift moduli that guarantee uniqueness for all one-sided Lipschitz drifts of at most linear growth. The critical logarithmic exponent is $1/(1-H)$, with uniqueness at equality. Above it a four-dimensional equation admits adapted solutions with mutually singular path laws and no selection of marginal laws weakly continuous at the origin at any positive time. Several applications are given.
\par\medskip
\noindent\textit{Keywords:} fractional Brownian motion, fully local monotonicity, Young integral, variational solution, random attractor.\par
\noindent\textit{2020 Mathematics Subject Classification:} 60H15, 37L55, 60G22, 35R60.
\endgroup
\medskip\hrule height .5pt

\section{Introduction}\label{sec:intro}

Let $V\subset\X\equiv\X^*\subset V^*$ be a Gelfand triple with compact first embedding. We consider the equations
\begin{align}
 \dd u_t&=A(u_t)\dd t+\ep G(u_t)\dd B^H_t,\label{eq:auto}\\
 \dd u_t&=A(t,u_t)\dd t+\ep G(u_t)\dd B^H_t,\label{eq:nonauto}
\end{align}
where $B^H$ is a two-sided $m$-dimensional fractional Brownian motion, $1/2<H<1$, and $\ep\ge0$. The stochastic term is interpreted by integrating each column of $G$ against the corresponding component of $B^H$ in the sense of Young. In particular, the vector fields need not commute. We seek a solution theory on the whole pivot space $\X$ and a compact, strictly invariant random set attracting all tempered bounded sets in the pullback sense.

The point of departure is Remark~3.1 in the journal version of Cao and Gao \cite{CG}. In their treatment of scalar linear multiplicative fractional noise, multiplication by a random exponential converts the stochastic equation into an evolution equation with random coefficients. Their remark asks how to extend the fully local monotonicity framework to nonlinear multiplicative fractional noise. For two solutions $u,v$ driven by the same signal, the difference of the noise terms now contributes
\begin{equation}\label{eq:introterm}
  2\ep\int_s^t \big(G(u_r)-G(v_r)\big)^*(u_r-v_r)\dd B^H_r
\end{equation}
to the energy balance. Even a global Lipschitz bound on $G$ controls only the size of the integrand by a multiple of $\sup|u-v|^2$. Estimating its Young integral requires a bound on its time increments of the same order in the difference. This issue is distinct from the construction of a single trajectory.

Local monotonicity is central to the variational approach to stochastic evolution equations \cite{LR,Liu}. The fully local condition of R\"ockner, Shang and Zhang \cite{RSZ} allows the coefficient in the difference inequality to depend on both arguments. The Brownian theory uses the It\^o formula and estimates for martingales. For additive noise, the transformation used by Gess, Liu and R\"ockner \cite{GLR} and the locally monotone theory of Gess, Liu and Schenke \cite{GLS} exploit the cancellation of the noise in the difference equation. In the multiplicative setting, Gao, Garrido-Atienza and Schmalfuss \cite{GGS} obtained random attractors for mild solutions of fractional evolution equations under a smallness condition on the noise. Blessing Neam\c{t}u and Seitz \cite{NS} treated nonlinear rough perturbations of parabolic equations, including rough boundary noise. Qu and Gao \cite{QG} obtained mild solutions for semilinear equations with mixed Brownian and fractional noise. In the variational setting considered here the leading operator itself may be nonlinear and degenerate.

Bechtold and Wichmann \cite{BW} developed a variational theory for Young perturbations based on Besov regularity. In the published article, Theorem~2.12 gives an energy formula. Under Assumptions~2.1, 2.2 and 2.18 their Theorem~2.19 yields existence for a multiplicative Young integral with a multiplier-valued driver of H\"older exponent greater than $3/4$ and a globally Lipschitz coefficient of linear growth. They then ask whether the same hypotheses imply uniqueness. For $H>3/4$, Theorem~\ref{th:nonunique}(ii) below answers this question negatively in the sense of their Definition~2.7. Their Theorem~2.20 treats a linear spatially homogeneous perturbation. We take finitely many driving components and use a bound uniform over time partitions. Our uniqueness results impose separate conditions on drift differences and the diffusion derivative. Here is a special case.

\begin{theorem}\label{th:short}
Suppose $V$ is separable and reflexive, and $A:V\to V^*$ is Borel measurable and hemicontinuous. Write $|\cdot|$ and $\|\cdot\|$ for the norms of $\X$ and $V$. Suppose, for some $c,\lambda,\nu>0$, that
\begin{align*}
 2\du{A(u)}u&\le C-c\|u\|^2-\lambda |u|^2,\qquad
 \|A(u)\|_{V^*}\le C(1+\|u\|),\\
 2\du{A(u)-A(v)}{u-v}&\le (C+\eta(u)+\rho(v))|u-v|^2-\nu\|u-v\|^2 ,
\end{align*}
where $\eta,\rho$ are nonnegative Borel functions with
$\eta(u)+\rho(u)\le C(1+\|u\|^2)(1+|u|^d)$ for some $d\ge0$. On each $\X$-ball assume that
\[
 \|A(u)-A(v)\|_{V^*}^2
 \le C_R\big(\|u-v\|^2+(1+\|u\|^2+\|v\|^2)|u-v|^2\big).
\]
Let $G:\X\to\LL(\R^m,\X)$ be bounded, globally Lipschitz and continuously differentiable, with derivative $\chi$-H\"older on bounded sets for some $0<\chi\le1$. For every $1-\chi/2<H<1$ and every $\ep\ge0$, equation \eqref{eq:auto} has a unique global Young variational solution for each initial condition in $\X$. On a common invariant set of full probability the solutions generate a continuous random dynamical system, compact at every positive time, with a unique tempered random pullback attractor.
\end{theorem}

Our first estimate concerns a prescribed perturbation $Y\in C^\ka(I;\X)$, $1/2<\ka<1$. If $z\in C(I;\X)\cap L^\alpha(I;V)$ satisfies $\dd z=f\dd t+\dd Y$ in $V^*$ with $f\in L^{\alpha'}(I;V^*)$, then
\begin{equation}\label{eq:introV}
 \vr z2{I;\X}^{\,2}\le
 C\|f\|_{L^{\alpha'}(I;V^*)}\|z\|_{L^\alpha(I;V)}
 +C |I|^{2\ka}\ho YI^2,\qquad
 \alpha'=\frac{\alpha}{\alpha-1}.
\end{equation}
Here the left-hand side is the supremum of sums of squared increments over arbitrary partitions. The proof selects a reference time of low $V$-energy in each partition interval. It works even if the endpoints of that interval lie outside $V$. For a multiplicative perturbation we test against increments from the same reference time and estimate the Young term directly. The resulting estimate separates the power due to drift growth from the term containing the driving seminorm. The variation estimate requires only $\ka>1/2$, independently of $\alpha$. To close the energy estimate one must also satisfy \eqref{S} or \eqref{T} below. Condition \eqref{S} can impose a further restriction on $\ka$. In particular, if $\varpi=0$ in \eqref{eq:grow}, condition \eqref{T} holds for every globally Lipschitz $G$ and the threshold $H>1-1/\alpha$ used in \cite{CG} is unnecessary in our solution class.

For uniqueness we give two sufficient conditions. A weighted comparison in $V$ allows a reference time adapted to the difference dissipation. If the diffusion extends from $V^*$ into operators with values in $V$, we instead estimate increments in $V^*$. The second method uses the better time regularity of the drift primitive in $V^*$ and requires less regularity of the diffusion derivative. In Section~\ref{sec:pl} we give a family of perturbations of the $p$-Laplace operator, for every $p>2$, for which a local coefficient depending on only one state is impossible.

Theorem~\ref{th:nonunique} gives a criterion uniform over finite dimensions with scalar fractional noise and smooth compactly supported diffusion. For a concave modulus $g$, divergence of $\int_0^1(r/g(r))^{1-H}\dd r/r$ guarantees uniqueness under a one-sided Lipschitz bound and linear growth, whereas convergence permits counterexamples. Under these hypotheses, for a drift with modulus $Cr(1+|\log r|)^s$ near zero, uniqueness holds up to and including $s=1/(1-H)$. For each larger exponent a four-dimensional autonomous example admits a continuum of solutions from zero, simultaneously at all positive intensities. Corollary~\ref{cor:adapt} gives adapted solutions with mutually singular path laws. Corollary~\ref{cor:nosel} excludes a weakly continuous choice of the marginal laws at any positive time. The counterexample embeds into a parabolic equation. The sufficient conditions of Section~\ref{sec:U} need not be necessary for individual equations.

The multiplicative case under a one-sided Lipschitz drift was also raised by Zhou, Hu and Liu \cite{ZHL} in their discussion of additive fractional equations. Our example uses a drift that fails to be locally Lipschitz and violates the transverse bound of Riedel and Scheutzow \cite[Theorem~4.3]{RS}. Its scalar diffusion in four dimensions has rank at most one. This rules out the uniform ellipticity used by Dareiotis and Gerencs\'er \cite{DG} and by Matsuda and Mayorcas \cite{MM} in the driftless case. In the additive case Hess-Childs and Rowan \cite{HR} study nonuniqueness with drift regularity below $1-1/(2H)$. Here the one-sided Lipschitz inequality would give uniqueness for any common additive signal by cancellation.

The long-time estimates distinguish the growth of $G(u)^*u$ from that of $G$ itself. At critical growth and with superquadratic coercivity, a low-energy time in the last short interval gives a sublinear power of the incoming squared norm. For quadratic coercivity a different argument is required. We obtain a negative mean logarithmic growth criterion and give an example showing that one cannot in general remove all restrictions on the intensity in this case. In finite dimensions, Duc and Hong \cite[Theorems~3.9 and 3.11]{DH} study linear and bounded nonlinear diffusions under different hypotheses. The diffusion in our example is unbounded and nonlinear. Positive logarithmic growth also occurs for the Anderson polymer in a fractional Brownian environment \cite{KMV}. Here we estimate a single pullback orbit for a system with two coupled modes driven with opposite signs by the same scalar path. The linear Young spectrum has been studied in \cite{CDH}. We use the order structure of the two-mode system to compare the nonlinear flow at large amplitude with its linear limit. Proposition~\ref{prop:sign} gives a transition away from the zero of that exponent. Corollary~\ref{cor:escape} identifies the positive pullback rate from every strictly positive diagonal initial state for each fixed supercritical intensity.

Section~\ref{sec:pre} gives the assumptions and the variation estimates. Section~\ref{sec:sol} proves existence, stability and compactness. In Section~\ref{sec:rds} we construct the cocycles and their attractors. Section~\ref{sec:inst} treats both large-noise instability and failure of uniqueness. Section~\ref{sec:examples} presents four applications. We first treat the two-dimensional Navier--Stokes equations, the $p$-Laplace equation and the porous medium equation in $H^{-1}$. For the Cahn--Hilliard equation, Theorem~\ref{th:ch} retains the positive part of $\Phi^{\prime}$ in the energy estimate to cover the growth exponents in \cite[Example~4.4]{RSZ} for $H>1/2$. Attraction holds on each fixed-mass space under an additional condition at infinity.

\section{Preliminaries}\label{sec:pre}
\subsection{The variational setting}

Throughout, $V$ is a separable reflexive Banach space densely and compactly embedded into a real separable Hilbert space $\X$. Let $i:V\to\X$ be the embedding and $j:\X\to V^*$ its adjoint under the Riesz identification. We suppress these maps when no confusion is possible. We write $(\cdot,\cdot)$ for the inner product in $\X$, $\du{\cdot}{\cdot}$ for duality, $\|\cdot\|_*=\|\cdot\|_{V^*}$ and $|v|\le c_e\|v\|$. For a nondegenerate compact time interval $I$, $\|f\|_{p,I;E}$ denotes the Bochner $L^p(I;E)$ norm. Norms on finite-dimensional spaces are Euclidean. Constants denoted by $C$ may change between occurrences.

Fix $2\le\alpha<\infty$, $q=\alpha/(\alpha-1)$, and $1/2<\ka<1$. For $u,v\in V$, set
\[
 S(u,v)=1+\|u\|^\alpha+\|v\|^\alpha,\quad z=u-v,\qquad
 \Delta A_t=A(t,u)-A(t,v).
\]
The following assumptions are imposed for all $u,v\in V$ and almost every $t\in\R$, with a common exceptional set and constants independent of $t$. In the autonomous case we omit $t$.

\ass{(A1) Hemicontinuity.}
$A:\R\times V\to V^*$ is Borel measurable and the map
$r\mapsto\du{A(t,u+rv)}w$ is continuous on $\R$ for every $w\in V$.

\ass{(A2) Fully local monotonicity.}
There exist nonnegative Borel functions $\eta,\rho:V\to[0,\infty)$ and $D:\R\times V\times V\to[0,\infty)$ such that, for some $d\ge0$,
\begin{align}
 2\du{\Delta A_t}z+D(t,u,v)&\le L(u,v)|z|^2,\qquad L(u,v)=C+\eta(u)+\rho(v),\label{eq:lm}\\
 \eta(u)+\rho(u)&\le C(1+\|u\|^\alpha)(1+|u|^d).\label{eq:lr}
\end{align}
For existence alone one can discard $D$. For estimates on differences, $D$ will always refer to the same function as in \eqref{eq:lm}.

We use \emph{one-sided local monotonicity} for the drift inequality
\begin{equation*}\tag{LM}\label{eq:one}
 2\du{\Delta A_t}z\le (K+\rho(v))|z|^2,\qquad u,v\in V ,
\end{equation*}
where $K$ is constant and $\rho$ is nonnegative, Borel and bounded on bounded subsets of $V$. This is the drift part of (H2) in Liu and R\"ockner \cite{LR}. Following \cite{RSZ}, we use \emph{fully local} when the coefficient may depend on both states. Cao and Gao \cite[(A2)]{CG} also allow both states and call this local monotonicity.

\ass{(A3) Dissipativity.}
For some $c,\lambda>0$,
\begin{equation}\label{eq:co}
 2\du{A(t,u)}u\le C-c\|u\|^\alpha-\lambda |u|^2 .
\end{equation}

\ass{(A4) Growth.}
For some $\varpi\ge0$,
\begin{equation}\label{eq:grow}
 \|A(t,u)\|_*^q\le C(1+\|u\|^\alpha)(1+|u|^\varpi).
\end{equation}

\ass{(G) Diffusion.}
The map $G:\X\to\LL(\R^m,\X)$ is globally Lipschitz. Let $F(x)=G(x)^*x\in\R^m$. For some $0\le\sigma,\mu\le1$ assume
\begin{equation}\label{eq:fg}
 |F(x)|\le C(1+|x|)^{1+\sigma},\qquad
 |F(x)-F(y)|\le C R^\mu |x-y|,\quad |x|,|y|\le R,\quad R\ge1 .
\end{equation}
The choice $\sigma=\mu=1$ is always possible. Boundedness of $G$ permits $\sigma=0$. A linearly growing component tangent to spheres does not contribute to $F$.

We distinguish two conditions, which may overlap. Put $a=1+\varpi/(2q)$.
\begin{align}
 &\sigma<1,\quad \exists\,\theta\in(2(1-\ka),1):
 \quad\delta=(1+\sigma)(1-\theta)+(\mu+a)\theta<2; \tag{S}\label{S}\\
 &\mu+a\le2. \tag{T}\label{T}
\end{align}
We call \eqref{S} the subcritical condition and use \eqref{T} to include critical growth. If $\varpi=0$, every globally Lipschitz diffusion satisfies \eqref{T}. If $\alpha>2$, the usual coercivity bound with $+K|u|^2$ in place of $-\lambda|u|^2$ implies \eqref{eq:co} with a smaller $c$. For $\alpha=2$ this implication is guaranteed if $Kc_e^2<c$.

The following distinction is useful when choosing $\ka<H$. If $\sigma<1$ and $\mu+a\le2$, every $\ka>1/2$ admits a $\theta$ in \eqref{S}. If $\sigma<1$ and $\mu+a>2$, the affine function $\delta$ is strictly increasing in $\theta$. For the given growth exponents, existence of $\ka\in(1/2,H)$ and $\theta$ as in \eqref{S} is then equivalent to
\[
 H>1-\frac{1-\sigma}{2(\mu+a-1-\sigma)} .
\]
This is a restriction of the estimate. A more precise energy inequality may improve it, as in Section~\ref{sec:ch}.

\subsection{Two conditions for uniqueness}\label{sec:U}

Use either hypothesis below. The drift inequalities hold outside a single null set of times for all $u,v\in V$. The constants $C_R$ are uniform in time for $|u|,|v|\le R$. The notation $C^{1,\chi}_{\loc}$, $0<\chi\le1$, means continuously Fr\'echet differentiable with $\chi$-H\"older derivative on each bounded ball. The exponents below refer to the chosen $\ka$ of the driver.

\ass{(U1) A weighted estimate in the pivot space.}
Assume $G\in C^{1,\chi}_{\loc}$ on $\X$ for some $\chi>2(1-\ka)$. There is a positive Borel weight $w=w(t,u,v)$ with $w\le C_R S(u,v)$, and a constant $\nu>0$, such that
\begin{equation}\label{eq:uw}
 D(t,u,v)\ge\nu w\|z\|^2,\qquad
 \frac{\|\Delta A_t\|_*^2}{w}\le C_R\big(D(t,u,v)+S(u,v)|z|^2\big).
\end{equation}
In particular, for $\alpha=2$ one may take $w=1$ if the drift satisfies the two difference estimates in Theorem~\ref{th:short}.

\ass{(U2) An estimate in the dual space.}
There is a $C^{1,\chi}_{\loc}$ map $\widetilde G:V^*\to\LL(\R^m,V)$ for some $\chi>1/\ka-1$, with $i\widetilde G(jx)=G(x)$ for all $x\in\X$, and
\begin{equation}\label{eq:ud}
 \|\Delta A_t\|_*\le C_R\left(S(u,v)^{1/2}D(t,u,v)^{1/2}+S(u,v)|z|\right).
\end{equation}
Condition (G) is retained on $\X$ in both cases. In (U2) the dissipation may control a weighted spatial integral that is weaker than $\|z\|^2$.

For fractional Brownian motion one needs a common $\ka\in(1/2,H)$ for the energy and difference estimates. The derivative restrictions alone allow such a choice precisely when $\chi>2(1-H)$ in (U1) and $\chi>1/H-1$ in (U2). If \eqref{S} imposes a further lower bound on $\ka$, both restrictions must be met. No claim of optimality is made at equality.

\begin{remark}\label{rem:weight}
There is a distinction between the one-time pairing in \eqref{eq:lm} and a pairing of $\Delta A_t$ with $z$ at a different time. In the proof of uniqueness, the latter pairing appears when we estimate time increments. In (U1) the same weight occurs in both estimates in \eqref{eq:uw}. For the same $D$, \eqref{eq:uw} implies the drift bound \eqref{eq:ud}, since $w\le C_RS$. The extension of $G$ in (U2) is a separate requirement.

For a direct test of \eqref{eq:uw}, suppose $D>0$ off the diagonal and set
\[
 w_0=\left(S(u,v)^{-1}+\frac{\|z\|^2}{D(t,u,v)}\right)^{-1}
 \quad (z\ne0),\qquad w_0=S(u,u)\quad(z=0).
\]
Then $w_0\le S$ and $w_0\|z\|^2\le D$. Off the diagonal every admissible weight satisfies
\[
 \frac{w}{w_0}=\frac{w}{S}+\frac{w\|z\|^2}{D}\le C_R+\nu^{-1}.
\]
On the diagonal $w/w_0=w/S\le C_R$ and both differences vanish. Consequently the second inequality of \eqref{eq:uw} holds for $w_0$ whenever it holds for an admissible $w$, after adjustment of the constant. Conversely $w_0$ itself then satisfies \eqref{eq:uw} with $\nu=1$. No uniform positive lower bound is needed.

The extra drift assumption has content even in dimension one. Let $V=\X=\R$, $A(x)=-x-\operatorname{sgn}(x)\sqrt{|x|}$ and $G(x)=\sin x$. Conditions (A1)--(A4) hold with $\alpha=2$, $\varpi=0$, and one may use $D=|z|^2$. Both \eqref{S} and \eqref{T} hold. For \emph{any} choice of $D$ in \eqref{eq:lm}, \eqref{eq:lr} implies $D(t,r,0)\le C r^{3/2}$ for $0<r\le1$. Estimate \eqref{eq:ud} would imply $r+\sqrt r\le C(r^{3/4}+r)$, a contradiction as $r\downarrow0$. This shows that the difference hypotheses are additional sufficient conditions. This scalar example by itself makes no assertion of nonuniqueness. See Theorem~\ref{th:nonunique}(ii) for a separate construction.
\end{remark}

\subsection{Young integration and the solution concept}

For a continuous path $g:I\to E$ in a Banach space and $p\ge1$, set
\[
 \vr gp{I;E}=\left(\sup_{\pi}\sum_{[l,r]\in\pi}
       \|g_r-g_l\|_E^p\right)^{1/p},
 \qquad
 [g]_{\gamma;I}=\sup_{l<r\in I}\frac{\|g_r-g_l\|_E}{(r-l)^\gamma}.
\]
Here $\pi$ ranges over all finite partitions of $I$ and $|\pi|$ is the mesh. We omit the space from the notation when it is clear. Let $E_1,E_2$ be Banach spaces and write $xy$ for a fixed bounded bilinear pairing from $E\times E_1$ into $E_2$. We absorb the norm of the pairing into the constants. For $b\in C^\ka(I;E_1)$ write $M_I(b)=\ho bI$. If $\vr gpI<\infty$ and $1/p+\ka>1$, the Young integral satisfies \cite{Young,FV}
\begin{equation}\label{eq:yl}
 \left\|\int_l^r g\dd b-g_l(b_r-b_l)\right\|
 \le C_{p,\ka}\vr gp{[l,r]}\,M_{[l,r]}(b)(r-l)^\ka .
\end{equation}
Indeed the $1/\ka$-variation of $b$ on $[l,r]$ is at most $M_{[l,r]}(b)(r-l)^\ka$. We define the integral on a reversed interval by antisymmetry. If $p=2$, changing the left endpoint to any tag $\xi_J\in J$ yields
\begin{equation}\label{eq:tag}
 \left\|\int_I g\dd b-\sum_{J=[l,r]\in\pi}g_{\xi_J}(b_r-b_l)\right\|
 \le C M_I(b)|I|^{1/2}|\pi|^{\ka-1/2}\vr g2I .
\end{equation}
In fact, the extra error on $J$ is bounded by $M_I(b)|J|^\ka\vr g2J$. Apply Cauchy--Schwarz and use $\sum_J\vr g2J^2\le\vr g2I^2$, which follows by concatenating partitions.

\begin{lemma}\label{lem:tags}
Let $b_n\to b$ uniformly with $\sup_n M_I(b_n)<\infty$. Suppose $g_n$ are continuous with uniformly bounded $2$-variation and $g_n\to g$ strongly on a common dense subset of $I$, where $g$ is continuous. Then $g$ has finite $2$-variation and the integrals $\int_J g_n\dd b_n$ converge to $\int_Jg\dd b$ for every closed subinterval $J$ of $I$.
\end{lemma}
\begin{proof}
For any ordered set of points in the dense subset, the sum of squared increments of $g$ is bounded by $\sup_n\vr{g_n}2I^2$. Approximating each partition point, including both endpoints, from this set gives the same bound by continuity. For any fixed partition of $J$ choose all tags in that dense set. The tagged sums converge term by term, and \eqref{eq:tag} bounds the errors uniformly by a constant times $|\pi|^{\ka-1/2}$. Refining the partition proves the assertion.
\end{proof}

\begin{definition}\label{def:sol}
Let $I=[s,T]$, $x\in\X$ and $b\in C^\ka(I;\R^m)$. A Young variational solution is a path
$u\in C(I;\X)\cap L^\alpha(I;V)$ such that $G(u)$ has finite $p$-variation in $\LL(\R^m,\X)$ for some $p\ge1$ with $1/p+\ka>1$, and
\begin{equation}\label{eq:path}
 u_t=x+\int_s^t A(r,u_r)\dd r+\int_s^t G(u_r)\dd b_r
 \quad\text{in }V^*,\qquad t\in I .
\end{equation}
The drift is Bochner integrable by (A1), (A4) and boundedness of $u$ in $\X$. The second integral is an $\X$-valued Young integral. We include the noise intensity in $b$.
\end{definition}

\subsection{A variation estimate and the energy identity}

The next estimate uses a separate reference value on each partition interval. It also yields a continuous pivot representative. Neither compactness of the embedding nor the lower bound $\alpha\ge2$ is needed in this lemma.

\begin{lemma}\label{lem:var}
In this lemma let $1<\alpha<\infty$, $q=\alpha/(\alpha-1)$, $z\in L^\alpha(I;V)$ and $f\in L^q(I;V^*)$. Let $Y:I\to\X$ be continuous with finite $\rho$-variation for some $1\le\rho<2$. Suppose
\[
  (j i z)'=f+(jY)' \quad\text{in distributions on the interior of } I.
\]
Then $z$ has a unique representative in $C(I;\X)$ and
\[
 \vr z2{I;\X}^2\le
 C\|f\|_{q,I;V^*}\|z\|_{\alpha,I;V}+C\vr Y{\rho}{I;\X}^2.
\]
In particular \eqref{eq:introV} holds for $Y\in C^\ka(I;\X)$. Time mollifications converge uniformly and in $2$-variation in $\X$ on compact interior intervals. For every $\xi\in V$ and $l,r\in I$,
\begin{equation}\label{eq:chain}
 |z_r-\xi|^2-|z_l-\xi|^2
 =2\int_l^r\du{f_h}{z_h-\xi}\dd h
   +2\int_l^r(z_h-\xi,\dd Y_h).
\end{equation}
\end{lemma}
\begin{proof}
Fix a closed interval $I'\subset\mathrm{int}\,I$. Convolve $z,f,Y$ in time with the same nonnegative smooth approximate identity of mass one, supported in $(-\delta,\delta)$ with $\delta<\mathrm{dist}(I',\partial I)$. Then $z^\delta$ is smooth with values in $V$, and $j\dot z^\delta=f^\delta+j\dot Y^\delta$ on $I'$. Jensen's inequality bounds the Bochner norms of $z^\delta,f^\delta$ by those on $I$. Applying Minkowski's inequality to the increments over each partition gives $\vr{Y^\delta}{\rho}{I';\X}\le\vr Y{\rho}{I;\X}$. We first prove the estimate for these smooth paths, suppressing $\delta$.

For each $J=[l,r]$ of an arbitrary partition of $I'$, choose $\tau\in J$ such that
\begin{equation}\label{eq:ref}
 \|z_\tau\|^\alpha\le \frac{2}{|J|}\int_J\|z_h\|^\alpha\dd h .
\end{equation}
For $e=l,r$ the ordinary chain rule gives
\[
 |z_e-z_\tau|^2
 =2\int_\tau^e\du{f_h}{z_h-z_\tau}\dd h
  +2\int_\tau^e(z_h-z_\tau,\dd Y_h).
\]
Taking absolute values in either orientation, \eqref{eq:ref} bounds the drift contribution by
\[
 2\|f\|_{q,J;V^*}\big(\|z\|_{\alpha,J;V}+|J|^{1/\alpha}\|z_\tau\|\big)
 \le C\|f\|_{q,J;V^*}\|z\|_{\alpha,J;V}.
\]
Put $W_J=\vr z2{J;\X}$ and $V_J^Y=\vr Y{\rho}{J;\X}$. Both the supremum and the $2$-variation of $z-z_\tau$ on $J$ are bounded by $W_J$. The Young--Loeve estimate for variations $2,\rho$ \cite{Young,FV} bounds the noise term by $C W_J V_J^Y$ in either orientation. Estimating the increment from $l$ to $r$ through $\tau$ and summing over $J$, we use
\begin{align}
 \sum_J\|f\|_{q,J;V^*}\|z\|_{\alpha,J;V}
 &\le \|f\|_{q,I';V^*}\|z\|_{\alpha,I';V},\nonumber\\
 \sum_J V_J^Y W_J
 &\le\Big(\sum_J (V_J^Y)^\rho\Big)^{1/\rho}\Big(\sum_J W_J^2\Big)^{1/2}
 \le V_{I'}^Y W_{I'} .\label{eq:sum}
\end{align}
Here we used $\ell^\rho\subset\ell^2$ and concatenated partitions. We shall also use $\sum_J |J|^\ka W_J\le |I'|^\ka W_{I'}$, since $2\ka>1$. Taking the supremum gives
\[
 W_{I'}^2\le C\|f\|_{q,I';V^*}\|z\|_{\alpha,I';V}
       +C V_{I'}^Y W_{I'} .
\]
The smooth path has finite variation, so half of $W_{I'}^2$ can be absorbed. The resulting bound for $z^\delta$ is uniform in $\delta$ and $I'$ in terms of the data on $I$.

Choose $\rho<\rho'<2$. On $I'$ the noise mollifications converge uniformly and in $\rho'$-variation, by
\[
 \vr{Y^\delta-Y}{\rho'}{I'}\le
 (2\|Y^\delta-Y\|_\infty)^{1-\rho/\rho'}
 \vr{Y^\delta-Y}{\rho}{I'}^{\rho/\rho'} .
\]
Apply the smooth estimate with exponent $\rho'$ to two mollifications. Strong convergence in the Bochner spaces gives
\begin{align*}
 \vr{z^\delta-z^\eta}2{I';\X}^2
 &\le C\|f^\delta-f^\eta\|_{q,I';V^*}\|z^\delta-z^\eta\|_{\alpha,I';V}
       +C\vr{Y^\delta-Y^\eta}{\rho'}{I';\X}^2\longrightarrow0 .
\end{align*}
For a continuous $v$ the supremum norm on $I'$ is at most $|I'|^{-1/\alpha}\|v\|_{\alpha,I';\X}+\vr v2{I';\X}$. Thus the mollifications converge uniformly to a representative of $z$, consistently on overlapping intervals. For each fixed partition pass to the limit $\eta\downarrow0$ in the squared increments of $z^\delta-z^\eta$. Taking the supremum afterwards gives $\vr{z^\delta-z}2{I';\X}\le\liminf_{\eta\downarrow0}\vr{z^\delta-z^\eta}2{I';\X}$, which tends to zero as $\delta\downarrow0$.

The uniform bound on $I'$ gives finite $2$-variation on the entire open interval. At either endpoint a failure of the Cauchy criterion would produce arbitrarily many disjoint intervals with increments bounded away from zero. Hence there are strong limits at the endpoints. Extending by them and approximating the points of any partition from the interior yields the asserted estimate on $I$. Uniqueness follows from continuity. For a $\ka$-H\"older perturbation take $\rho=1/\ka$ and use $\vr Y{\rho}{I;\X}\le |I|^\ka\ho YI$.

Finally, the ordinary chain rule for $z^\delta$ against the reference value $\xi$ passes to the limit on $I'$ by Bochner duality and continuity of the Young pairing for variations $2,\rho'$. Continuity of the indefinite integrals extends \eqref{eq:chain} to both endpoints.
\end{proof}

The variation bound also controls the $B^{1/2}_{2,\infty}$ time seminorm used in \cite{BW}. Indeed, integrating the sums of squared increments over grids of step $h$ starting at $s+r$, $0\le r<h$, gives
\[
 \int_s^{T-h}|z_{t+h}-z_t|^2\dd t
 \le h\,\vr z2{I;\X}^2,\qquad 0<h<T-s .
\]

For a solution as in Definition~\ref{def:sol}, \eqref{eq:yl} first gives $Y=\int_s^\cdot G(u)\dd b\in C^\ka(I;\X)$. Lemma~\ref{lem:var} and (G) then give finite $2$-variation of $u$ and $G(u)$. For any continuous $\X$-valued $v$ of finite $2$-variation the product $G(u)^*v$ has finite $2$-variation, and
\begin{equation}\label{eq:sub}
 \int_l^r(v_h,\dd Y_h)=\int_l^r G(u_h)^*v_h\dd b_h .
\end{equation}
Indeed, replacing each increment of $Y$ in a left sum by its leading term incurs a total error at most $C\|v\|_\infty M_I(b)|I|^{1/2}|\pi|^{\ka-1/2}\vr{G(u)}2I$. The argument applies to any continuous operator-valued integrand of finite $2$-variation in place of $G(u)$. Taking $\xi=0$ in \eqref{eq:chain} and $v=u$ in \eqref{eq:sub} gives
\begin{equation}\label{eq:energy}
 |u_t|^2=|u_s|^2+2\int_s^t\du{A(r,u_r)}{u_r}\dd r
                   +2\int_s^t F(u_r)\dd b_r .
\end{equation}
Since the Young integral in \eqref{eq:energy} is $\ka$-H\"older and the drift integral is absolutely continuous, the formula for a $C^1$ weight follows by integration by parts.

\section{Global variational solutions}\label{sec:sol}

\begin{theorem}[Existence]\label{th:exist}
Assume (A1)--(A4), (G) and either \eqref{S} or \eqref{T}. For any $s\in\R$, $x\in\X$ and $b\in C^\ka_{\loc}(\R;\R^m)$, equation \eqref{eq:path} has a global solution on $[s,\infty)$. Every solution satisfies \eqref{eq:energy} and has locally finite $2$-variation in $\X$. On intervals of bounded length its supremum norm, $L^\alpha(V)$ norm and $2$-variation are bounded uniformly for bounded initial data and bounded driving seminorms.
\end{theorem}

\begin{theorem}[Stability and compactness]\label{th:uniq}
Under the hypotheses of Theorem~\ref{th:exist}, assume in addition (U1) or (U2). Then the solution is unique. For $I=[s,t]$ of length at most $T$, let $u,v$ be solutions starting from $x,y$ and driven by $b,\widetilde b$, respectively. If $|x|+|y|+M_I(b)+M_I(\widetilde b)\le R$, put $(\iota_0,E_0,p_0)=(\id,\X,2)$ in (U1) and $(\iota_0,E_0,p_0)=(j,V^*,1/\ka)$ in (U2). Then
\begin{equation}\label{eq:stab}
 \sup_{r\in I}|u_r-v_r|^2+\vr{\iota_0(u-v)}{p_0}{I;E_0}^2+\int_I D(r,u_r,v_r)\dd r
 \le C_{R,T}\big(|x-y|^2+M_I(b-\widetilde b)^2\big).
\end{equation}
For $t>s$, the map $S_b(t,s):x\mapsto u_t$ sends bounded sets of $\X$ into relatively compact sets of $\X$. The constant in \eqref{eq:stab} is independent of $s$.
\end{theorem}

\subsection{A priori estimates}

On $I=[s,t]$ with $|I|\le1$, write
\[
 E_I=1+\sup_I|u|^2+\int_I\|u_r\|^\alpha\dd r,\quad
 W_I=\vr u2{I;\X},\quad y_I=M_I(b)|I|^\ka .
\]
The estimates below apply both to solutions and to the finite-dimensional approximations in \eqref{eq:gal}, with $b^n$ in place of $b$ in the latter case.

\begin{lemma}\label{lem:single}
Under (A1)--(A4) and (G),
\begin{equation}\label{eq:WI}
 W_I\le C\big(E_I^{a/2}+y_I E_I^{1/2}\big).
\end{equation}
\end{lemma}
\begin{proof}
Put $U=1+\sup_I|u|$. For a partition interval $J=[l,r]$, select $\tau\in J$ as in \eqref{eq:ref} for $u$, with $u_\tau\in V$. Use \eqref{eq:chain} and \eqref{eq:sub} on the two intervals from $\tau$ to $l,r$. The drift is bounded exactly as in Lemma~\ref{lem:var}. For $g_h=G(u_h)^*(u_h-u_\tau)$ we have $\|g\|_{\infty,J}\le CUW_J$ and
\[
 |g_h-g_k|\le \|G(u_h)\|\,|u_h-u_k|
 +\|G(u_h)-G(u_k)\|\,|u_k-u_\tau|\le CU|u_h-u_k|.
\]
In the last term we used $|u_k-u_\tau|\le2U$. Consequently
\begin{equation}\label{eq:partition}
 |u_r-u_l|^2\le
 C\|A(\cdot,u)\|_{q,J;V^*}\|u\|_{\alpha,J;V}
 +CM_I(b)|J|^\ka U W_J.
\end{equation}
By \eqref{eq:sum} and \eqref{eq:grow},
\[
 W_I^2\le C E_I^{(1+\varpi/2)/q+1/\alpha}+Cy_I E_I^{1/2}W_I .
\]
The first exponent equals $a$. Since $W_I$ is finite by Lemma~\ref{lem:var}, the quadratic inequality gives \eqref{eq:WI}.
\end{proof}

\begin{lemma}\label{lem:energy}
Assume (A1)--(A4) and (G). The following bounds hold with constants independent of the left endpoint of $I$.
\begin{enumerate}
\item[(i)] Under \eqref{S}, put $\zeta=\max\{1+\sigma,\delta\}/2<1$ and $N=(1+\theta)/(1-\zeta)$. There are $C_0,C_1>0$ and $0<\xi<1$ such that
\begin{align}
 E_I&\le C_0\big(1+|u_s|^2+(1+M_I(b))^N\big),\label{eq:subglobal}\\
 |u_{s+1}|^2&\le \xi |u_s|^2+C_1(1+M_{[s,s+1]}(b))^N .\label{eq:stepS}
\end{align}
The second estimate is for a full unit interval.
\item[(ii)] Under \eqref{T}, there are $y_0>0$, $C_2,C_3\ge1$ and $L_0(z)=C_3\exp(C_3 z^{1/\ka})$ such that
\begin{align}
 y_I\le y_0\quad&\Longrightarrow\quad E_I\le C_2(1+|u_s|^2),\label{eq:short}\\
 E_I&\le L_0(M_I(b))(1+|u_s|^2).\label{eq:exp}
\end{align}
\end{enumerate}
\end{lemma}
\begin{proof}
Write $E=E_I$, $y=y_I$. Let $w_0$ be either $1$ or $e^{\lambda(r-s)}$ on $I$. Its supremum norm and total variation have a uniform bound. By (G) and Lemma~\ref{lem:single},
\begin{equation}\label{eq:Fbound}
 \|F(u)\|_{\infty,I}\le CE^{(1+\sigma)/2},\qquad
 \vr{F(u)}2I\le CE^{\mu/2}W_I\le C(1+y)E^{(\mu+a)/2}.
\end{equation}
Under \eqref{S}, take $p=2/\theta$. Then $1/p+\ka>1$ and
\[
 \vr{F(u)}pI\le (2\|F(u)\|_{\infty,I})^{1-\theta}\vr{F(u)}2I^\theta
 \le C(1+y)^\theta E^{\delta/2}.
\]
The first inequality follows by bounding the $(p-2)$nd power of each increment by the oscillation to that power. The product has $p$-variation at most $\|w_0\|_\infty\vr{F(u)}pI+\|F(u)\|_{\infty,I}\vr{w_0}1I$. Hence for every $J\subset I$ and $\eta_0>0$,
\begin{equation}\label{eq:subnoise}
 2\left|\int_J w_0 F(u)\dd b\right|
 \le Cy(1+y)^\theta E^\zeta
 \le\eta_0 E+C_{\eta_0}(1+M_I(b))^N .
\end{equation}
From \eqref{eq:energy} and \eqref{eq:co} for $r\in I$ we obtain
\begin{equation}\label{eq:energyneg}
 |u_r|^2+c\int_s^r\|u_h\|^\alpha\dd h
 \le |u_s|^2+C(r-s)+2\left|\int_s^r F(u_h)\dd b_h\right|.
\end{equation}
First drop the integral on the left and take the supremum. Then set $r=t$ and retain the integral. Adding the first bound to $c^{-1}$ times the second and choosing $(1+c^{-1})\eta_0\le1/2$ proves \eqref{eq:subglobal}. On a full unit interval the weighted identity gives
\begin{equation}\label{eq:wenergy}
 |u_{s+1}|^2\le e^{-\lambda}|u_s|^2+C+
 2e^{-\lambda}\left|\int_s^{s+1}e^{\lambda(r-s)}F(u_r)\dd b_r\right|.
\end{equation}
Apply \eqref{eq:subnoise} again with $C_0$ already fixed. Taking $\eta_0 C_0\le(1-e^{-\lambda})/2$ yields \eqref{eq:stepS} with $\xi=(1+e^{-\lambda})/2$.

Under \eqref{T} use $p=2$ and \eqref{eq:Fbound} directly. For $J\subset I$,
\begin{equation}\label{eq:critnoise}
 2\left|\int_J w_0 F(u)\dd b\right|\le Cy(1+y)E .
\end{equation}
Choose $y_0>0$ with $(1+c^{-1})Cy_0(1+y_0)\le1/2$. The same two applications of \eqref{eq:energyneg} give \eqref{eq:short}. Partition $I$ into
\begin{equation}\label{eq:pieces}
 n(z)=\max\{1,\lceil(z/y_0)^{1/\ka}\rceil\},\qquad z=M_I(b),
\end{equation}
equal intervals. On each of them the local noise scale is at most $y_0$. Iterating \eqref{eq:short} and summing the integral terms bounds $E_I$ by $2n(z)(1+C_2)^{n(z)}(1+|u_s|^2)$. Increasing $C_3$ gives \eqref{eq:exp}.
\end{proof}

\subsection{Galerkin approximation and identification of the drift}

\begin{proof}[Proof of Theorem~\ref{th:exist}]
Fix $I=[s,T]$. Construct an $\X$-orthonormal basis $(e_j)$ in $V$ by orthogonalising a countable dense set in $V$ and omitting dependent vectors. Its span is dense in $V$. Let $P_n$ be the $\X$-orthogonal projection onto $V_n=\operatorname{span}\{e_1,\dots,e_n\}$. In finite dimension we take $V_n=V$ once the basis is exhausted. Extend $P_n$ to $V^*$ by $(P_nf,h)=\du f h$ for $h\in V_n$. Let $b^n$ be piecewise affine interpolations of $b$ on uniform meshes tending to zero. Then $b^n\to b$ uniformly and $M_I(b^n)\le C M_I(b)$ by considering increments inside a mesh interval and splitting longer increments at mesh points.

\smallskip\noindent\emph{Step 1. Approximation.}
Solve in $V_n$ the Carath\'eodory equation
\begin{equation}\label{eq:gal}
 \dot u_n=P_n A(t,u_n)+P_n G(u_n)\dot b^n,\qquad u_n(s)=P_n x .
\end{equation}
For completeness, $P_n A(t,\cdot)$ is continuous on $V_n$ for almost every $t$. If $v_k\to v$ there, its values are bounded by \eqref{eq:grow}. For any limit point $g$, compare $v_k$ with $v-\ell h$ in \eqref{eq:lm}, for $h\in V_n$ and $0<\ell\le1$. Drop $D$, pass to the subsequence limit and divide by $\ell$. Local boundedness of $L$ gives
$(g-P_n A(t,v-\ell h),h)\le C_{v,h}\ell|h|^2$.
By hemicontinuity and use of $-h$, $g=P_nA(t,v)$. On each ball of radius $R$ in $V_n$, equivalence of norms, \eqref{eq:grow} and (G) bound the right-hand side by $C_{n,R}(1+|\dot b^n|)\in L^1(I)$. Measurability follows from (A1) and (G). The Carath\'eodory existence theorem gives a local absolutely continuous solution.

The approximations have finite variation on compact intervals of existence. In testing against $u_n$ or $u_n-u_n(\tau)$ both projections disappear. In particular the scalar energy integrand is precisely $F(u_n)$. The proof of \eqref{eq:partition} thus uses $\|A(t,u_n)\|_*$, without a uniform bound on $P_n:V\to V$. Lemmas~\ref{lem:single} and \ref{lem:energy} bound each trajectory up to any finite continuation time. The integrable majorant then gives a limit at that time from which the solution can be continued. Subdividing $I$ into a fixed finite number of intervals of length at most one gives
\begin{equation}\label{eq:unif}
 \sup_n\left(\|u_n\|_{\infty,I;\X}+\|u_n\|_{\alpha,I;V}
 +\|A(\cdot,u_n)\|_{q,I;V^*}+\vr{u_n}2{I;\X}\right)<\infty .
\end{equation}
For the last term use subadditivity of the variation seminorm across adjacent intervals, obtained by splitting the increment crossing the common endpoint and using Minkowski's inequality.

\smallskip\noindent\emph{Step 2. Compactness in time and space.}
Pass to weakly convergent subsequences in $L^\alpha(I;V)$ and $L^q(I;V^*)$ for $u_n$ and $A(\cdot,u_n)$, respectively, and denote their limits by $u,f$. For a fixed $e_j$, when $n\ge j$, \eqref{eq:yl} and \eqref{eq:unif} give
\[
 |(u_n(r)-u_n(l),e_j)|\le C_j\big(|r-l|^{1/\alpha}+|r-l|^\ka\big).
\]
Diagonal extraction by the Arzel\`a--Ascoli theorem gives uniform convergence of all these coordinates. By the uniform $\X$-bound and density of their finite span, $(u_n(\cdot),h)$ converges uniformly for every $h\in\X$. At each time the limit is a bounded linear functional of $h$. Its Riesz representative is weakly continuous and agrees almost everywhere with $u$ by the weak Bochner convergence. Thus $u_n(t)\rightharpoonup u(t)$ in $\X$ at every time for this representative. Weak lower semicontinuity on every fixed partition implies $\vr u2{I;\X}<\infty$. It follows that $u$ has strong one-sided limits. Indeed failure of the Cauchy criterion on one side produces arbitrarily many disjoint intervals on which the increment has norm bounded away from zero. Weak continuity identifies the one-sided limits with $u(t)$, so $u\in C(I;\X)$.

The projections $P_k$ converge strongly to the identity in $\X$ and are contractions. Convergence is uniform on the relatively compact image of the unit ball of $V$, so $\gamma_k=\sup_{\|v\|\le1}|(1-P_k)v|\to0$. For $\alpha\ge2$,
\[
 \|(1-P_k)(u_n-u)\|_{2,I;\X}
 \le\gamma_k|I|^{1/2-1/\alpha}
       \big(\|u_n\|_{\alpha,I;V}+\|u\|_{\alpha,I;V}\big).
\]
For fixed $k$ the first $k$ coordinates converge uniformly. Hence $u_n\to u$ in $L^2(I;\X)$ and, along a further subsequence, strongly in $\X$ on a common dense set of full measure. By (G) and \eqref{eq:unif}, $G(u_n)$ and $F(u_n)$ have uniformly bounded $2$-variation and converge there. Lemma~\ref{lem:tags} yields convergence of both Young integrals on every subinterval. Test the integrated form of \eqref{eq:gal} against $e_j$ for $n\ge j$. For the drift use $\mathbf{1}_{[s,t]}e_j\in L^\alpha(I;V)$ in the weak convergence. Both projections disappear, and density of the span of the $e_j$ in $V$ gives, for every $t\in I$,
\begin{equation}\label{eq:inter}
 u_t=x+\int_s^t f_r\dd r+\int_s^t G(u_r)\dd b_r\quad\text{in }V^*.
\end{equation}

\smallskip\noindent\emph{Step 3. Identification.}
Write $A_n=A(\cdot,u_n)$. Lemma~\ref{lem:var} and \eqref{eq:sub} give the energy identity for \eqref{eq:inter} with drift $f$. Subtracting this identity at $T$ from the Galerkin identity gives
\begin{align*}
 2\int_I\du{A_n}{u_n-u}\dd r
 &= |u_n(T)|^2-|u(T)|^2+|x|^2-|P_nx|^2\\
 &\quad-2\int_I\du{A_n-f}u\dd r
 -2\left(\int_I F(u_n)\dd b^n-\int_I F(u)\dd b\right).
\end{align*}
The second line tends to zero by weak convergence and Step~2. Since $P_nx\to x$ and $u_n(T)\rightharpoonup u(T)$ in $\X$, we have
\begin{equation}\label{eq:liminf}
 h_n(r)=\du{A(r,u_n(r))}{u_n(r)-u(r)},\qquad
 \liminf_n\int_I h_n(r)\dd r\ge0 .
\end{equation}
By \eqref{eq:grow} and \eqref{eq:unif}, $\|A_n\|_*\le C_I(1+\|u_n\|^{\alpha-1})$ almost everywhere. Applying \eqref{eq:co} to $\du{A_n}{u_n}$ and Young's inequality to $\du{A_n}u$, we obtain, for some $c_1>0$,
\begin{equation}\label{eq:h}
 h_n(r)\le -c_1\|u_n(r)\|^\alpha+C_I(1+\|u(r)\|^\alpha).
\end{equation}
Fix a time of strong convergence in $\X$ at which all the hypotheses hold and all the paths are in $V$. If $\limsup h_n(r)>0$, choose a subsequence along which $h_n(r)\ge\varepsilon>0$. By \eqref{eq:h}, $u_n(r)$ is bounded in $V$ along this subsequence and, after extraction, converges weakly in $V$ to $u(r)$. By \eqref{eq:lm} with $v=u(r)$ and the local bound \eqref{eq:lr},
\[
 2h_n(r)\le L(u_n,u)|u_n-u|^2+2\du{A(r,u)}{u_n-u}\longrightarrow0
\]
along this subsequence, a contradiction. Thus $h_n^+\to0$ almost everywhere and in $L^1(I)$ by the integrable majorant in \eqref{eq:h}. It follows from \eqref{eq:liminf} that $\int_I h_n^-\dd r\to0$ as well. Extract a further subsequence with $h_n(r)\to0$ almost everywhere.

At each such time, \eqref{eq:h} bounds the extracted sequence in $V$. Every weak limit in $V$ must equal the strong $\X$-limit $u(r)$, so $u_n(r)\rightharpoonup u(r)$ in $V$. The sequence $A_n(r)$ is bounded in $V^*$ by \eqref{eq:grow}. Let $g$ be any weak cluster point. For $w\in V$ and $0<\ell\le1$, use $v=u-\ell w$ in \eqref{eq:lm} at this time. Then
\[
 2h_n+2\ell\du{A_n}w-2\du{A(r,v)}{u_n-v}
 \le L(u_n,v)|u_n-v|^2 .
\]
By \eqref{eq:lr} the coefficient is bounded independently of $n$ and $\ell$. Passing to the subsequence defining $g$ and then dividing by $2\ell$ gives
\[
 \du{g-A(r,u-\ell w)}w\le C_{r,w}\ell |w|^2 .
\]
Let $\ell\downarrow0$ and apply hemicontinuity with $w$ and $-w$. Thus $g=A(r,u)$, which proves $A_n(r)\rightharpoonup A(r,u(r))$ in $V^*$ almost everywhere along the extracted sequence. The set of times was fixed before choosing $w$, since the inequalities in (A1)--(A4) hold outside a common null set.

By (A1), separability of $V^*$ and \eqref{eq:grow}, $A(\cdot,u)$ is strongly measurable and belongs to $L^q(I;V^*)$. For every bounded simple $V$-valued function $\psi$ and measurable $E\subset I$,
\[
 \sup_n\int_E|\du{A_n}\psi|\dd r
 \le |E|^{1/\alpha}\|\psi\|_{\infty,I;V}
       \sup_n\|A_n\|_{q,I;V^*}.
\]
This proves uniform integrability. Vitali's theorem and the weak convergence to $f$ give $\int_I\du{f-A(\cdot,u)}\psi\dd r=0$. Bounded simple functions are dense in $L^\alpha(I;V)$, so duality yields $f=A(\cdot,u)$ in $L^q(I;V^*)$.

We have obtained a solution on $I$. Concatenating on successive unit intervals is legitimate by additivity of the integrals and subadditivity of the variation seminorm. The estimates for all solutions follow from the preceding lemmas.
\end{proof}

\subsection{The difference estimate}\label{sec:diff}

Fix $I_0$ and data as in Theorem~\ref{th:uniq}. Constants $C_R$ may depend on $R,T$ and the structural constants, uniformly in the endpoints of all intervals considered below. Put $Z=u-v$, $\Delta A_r=A(r,u_r)-A(r,v_r)$, $L_r=L(u_r,v_r)$, $S_r=S(u_r,v_r)$ and $D_r=D(r,u_r,v_r)$. For $I\subset I_0$ write $D_I=\int_I D_r\dd r$. Theorem~\ref{th:exist}, \eqref{eq:lr} and \eqref{eq:grow} give
\begin{equation}\label{eq:preD}
 \int_{I_0}(L_r+S_r)\dd r+\|\Delta A\|_{q,I_0;V^*}
 +\vr u2{I_0;\X}+\vr v2{I_0;\X}\le C_R.
\end{equation}
Consequently, by \eqref{eq:lm},
\begin{equation}\label{eq:finiteD}
 0\le D_I\le \sup_I|Z|^2\int_I L_r\dd r+
 2\|\Delta A\|_{q,I;V^*}\|Z\|_{\alpha,I;V}<\infty
\end{equation}
on every subinterval. The last product need not yet be of quadratic order in the difference of the data.

We use embeddings $\iota_0:\X\to E_0$, $\iota_1:E_1\to\X$ and a diffusion $\mathcal G:E_0\to\LL(\R^m,E_1)$ given by
\[
 (E_0,E_1,\iota_0,\iota_1,\mathcal G)=
 \begin{cases}
  (\X,\X,\id,\id,G)&\text{in (U1)},\\
  (V^*,V,j,i,\widetilde G)&\text{in (U2)}.
 \end{cases}
\]
Thus $\iota_1\mathcal G(\iota_0 x)=G(x)$. Put $\beta=M_{I_0}(b-\widetilde b)$ and set
\[
 \widehat b=(b,(b-\widetilde b)/\beta),\qquad
 K=(\mathcal G(\iota_0 u)-\mathcal G(\iota_0 v),\,\beta\mathcal G(\iota_0 v)).
\]
If $\beta=0$, we set the second component of $\widehat b$ equal to zero since the signals have identical increments. Thus $M_{I_0}(\widehat b)\le R+1$. Let $\chi$ be the H\"older exponent of $D\mathcal G$ on bounded balls and put
\[
 p_0=\begin{cases}
 2&\text{in (U1)},\\
 1/\ka&\text{in (U2)},
 \end{cases}
 \qquad p_1=p_0/\chi .
\]
The two restrictions on $\chi$ give the same Young condition $\ka+1/p_1>1$. For $J\subset I\subset I_0$ write
\begin{align*}
 P_I&=\sup_I|Z|+\beta,\qquad W_J=\vr{\iota_0 Z}{p_0}{J;E_0},\\
 B_J&=\vr{\iota_0 u}{p_0}{J;E_0}+\vr{\iota_0 v}{p_0}{J;E_0}.
\end{align*}
Then $W_J\le B_J\le C_R$. In (U1) this follows from \eqref{eq:preD}. In (U2) the drift primitive in \eqref{eq:path} has bounded total variation in $V^*$ by \eqref{eq:grow} and Theorem~\ref{th:exist}. The noise primitive has bounded $\ka$-H\"older seminorm in $\X$ by \eqref{eq:yl}, (G) and \eqref{eq:preD}, hence bounded $1/\ka$-variation after applying $j$.

\begin{lemma}\label{lem:diff}
For some $h_1\in(0,1]$ depending only on the preceding bounds, and for every $I\subset I_0$ with $|I|\le h_1$,
\begin{equation}\label{eq:WD}
 W_I\le C_R(P_I+\sqrt{D_I}).
\end{equation}
\end{lemma}
\begin{proof}
First, for both choices of spaces,
\begin{equation}\label{eq:K}
 \|K\|_{\infty,J}\le C_R P_I,\qquad
 \vr K{p_1}J\le C_R(W_J+P_I B_J^\chi).
\end{equation}
Here the operator norms are taken in $\LL(\R^{2m},E_1)$. The first block of $K$ is
\[
 \Delta\mathcal G_r=\int_0^1 D\mathcal G\big(\iota_0(v_r+\ell Z_r)\big)\iota_0 Z_r\dd\ell .
\]
On the ball containing these arguments the derivative is bounded and $\chi$-H\"older. Write $d_{l,r}=\|\iota_0(u_r-u_l)\|_{E_0}+\|\iota_0(v_r-v_l)\|_{E_0}$. Subtracting the representations at $l,r$ gives
\[
 \|\Delta\mathcal G_r-\Delta\mathcal G_l\|_{\LL(\R^m,E_1)}
 \le C_R\big(\|\iota_0(Z_r-Z_l)\|_{E_0}+P_I d_{l,r}^{\chi}\big).
\]
The second block has increments bounded by $C_R\beta d_{l,r}\le C_R'\beta d_{l,r}^\chi$ since $d_{l,r}$ is bounded. For any partition of $J$ the $\ell^{p_0}$ norm of $(d_{l,r})$ is at most $B_J$. Taking the $\ell^{p_1}$ norm of the increments and using $\chi p_1=p_0$ and $p_1\ge p_0$ proves \eqref{eq:K}.

For the substitution formula \eqref{eq:sub}, observe also that $K$ has finite $p_0$-variation, hence finite $2$-variation, by local Lipschitz continuity of $\mathcal G$. We use \eqref{eq:K} with exponent $p_1$ to retain the dependence on $P_I$ and $W_J$. By \eqref{eq:yl} the primitive $\int K\dd\widehat b$ is $\ka$-H\"older in $E_1$. Applying the embeddings to its Young sums gives the difference equation in $V^*$,
\[
 jZ_r-jZ_l=\int_l^r\Delta A_h\dd h+
 (j\circ\iota_1)\int_l^r K_h\dd\widehat b_h .
\]

\smallskip\noindent\emph{Case (U1).}
Put $w_r=w(r,u_r,v_r)$ and $\dd\gamma=w_r\dd r$. Since $0<w_r\le C_R S_r$ almost everywhere, $\gamma$ is finite and equivalent to Lebesgue measure on $I_0$. By \eqref{eq:uw}, \eqref{eq:preD} and \eqref{eq:finiteD},
\begin{align}
 Q_I:=\int_I\|Z_h\|^2\dd\gamma(h)&\le \nu^{-1}D_I,\nonumber\\
 R_I:=\int_I\frac{\|\Delta A_h\|_*^2}{w_h}\dd h
 &\le C_R\left(D_I+P_I^2\int_I S_h\dd h\right)\le C_R(D_I+P_I^2).\label{eq:weighted}
\end{align}
On each nondegenerate interval $J=[l,r]\subset I$ choose $\tau\in(l,r)$ where the continuous representative of $Z$ agrees with its $V$-valued representative and $\gamma(J)\|Z_\tau\|^2\le2Q_J$. For $Q_J>0$ the admissible set has $\gamma$-measure at least $\gamma(J)/2$ by Chebyshev's inequality. For $Q_J=0$ one has $Z=0$ almost everywhere on $J$. Thus in either case
\[
 \int_J\|Z_h-Z_\tau\|^2\dd\gamma(h)
 \le 2Q_J+2\gamma(J)\|Z_\tau\|^2\le6Q_J .
\]
Apply \eqref{eq:chain} and \eqref{eq:sub} with reference vector $Z_\tau$ from $\tau$ to each $e\in\{l,r\}$. The two drift integrals run over disjoint interiors. Weighted Cauchy--Schwarz gives
\[
 2\sum_{e\in\{l,r\}}\left|\int_\tau^e\du{\Delta A_h}{Z_h-Z_\tau}\dd h\right|
 \le 2\sqrt{6R_JQ_J}.
\]
Over any partition of $I$ these bounds sum to at most $2\sqrt{6R_IQ_I}\le C_R(D_I+P_I^2)$ by \eqref{eq:weighted}. This step uses no integrability assumption on $1/w$.

For $g_h=K_h^*(Z_h-Z_\tau)$ use $\sup_J|Z-Z_\tau|\le W_J$ in the supremum estimate and $\sup_J|Z-Z_\tau|\le2P_I$ in the product increment. By \eqref{eq:K},
\begin{align*}
 \|g\|_{\infty,J}&\le C_R P_I W_J,\\
 \vr g{p_1}J&\le \|K\|_{\infty,J}W_J+2P_I\vr K{p_1}J
 \le C_R(P_I W_J+P_I^2 B_J^\chi).
\end{align*}
For the integral from $\tau$ to $l$ we reverse orientation and retain the leading term in \eqref{eq:yl}, since $g_l$ need not vanish. Thus
\[
 \sum_{e\in\{l,r\}}\left|\int_\tau^e g_h\dd\widehat b_h\right|
 \le C_R|J|^\ka(P_IW_J+P_I^2B_J^\chi).
\]
To sum over a partition of $I$, use $(\sum_J B_J^2)^{1/2}\le B_I$ and H\"older's inequality to obtain
\[
 \sum_J |J|^\ka B_J^\chi
 \le \Big(\sum_J |J|^{2\ka/(2-\chi)}\Big)^{1-\chi/2}
     \Big(\sum_J B_J^2\Big)^{\chi/2}
 \le |I|^\ka B_I^\chi .
\]
The last inequality uses $\chi>2(1-\ka)$. Estimating $|Z_r-Z_l|^2$ by $2\sum_e|Z_e-Z_\tau|^2$, using \eqref{eq:sum} for $W_J$ and taking the supremum gives
\[
 W_I^2\le C_R(D_I+P_I^2)+C_R |I|^\ka(P_I W_I+P_I^2 B_I^\chi).
\]
Since $B_I\le C_R$ and $W_I$ is finite, absorbing $W_I^2/2$ by Young's inequality proves \eqref{eq:WD} for $|I|\le1$.

\smallskip\noindent\emph{Case (U2).}
By \eqref{eq:ud} and \eqref{eq:preD},
\begin{equation}\label{eq:driftDual}
 \int_I\|\Delta A_r\|_*\dd r
 \le C_R\left(\Big(\int_I S_r\dd r\Big)^{1/2}\sqrt{D_I}
              +P_I\int_I S_r\dd r\right)
 \le C_R(P_I+\sqrt{D_I}).
\end{equation}
This bounds the total variation of the drift primitive in $V^*$. For each partition interval $J$, \eqref{eq:yl} and \eqref{eq:K} give
\[
 \left\|\int_J K\dd\widehat b\right\|_V
 \le C_R|J|^\ka(P_I+W_J+P_I B_J^\chi)
 \le C_R|J|^\ka(P_I+W_I).
\]
Apply $j\circ i$ to the noise increments. Taking the $\ell^{p_0}$ norm of the increments in the difference equation and using $\sum_J|J|^{\ka p_0}=|I|$, we obtain
\[
 W_I\le C_R(P_I+\sqrt{D_I})+C_R|I|^\ka(P_I+W_I).
\]
Take $h_1\le1$ with $C_Rh_1^\ka\le1/2$ and absorb the last term containing $W_I$. This gives \eqref{eq:WD} in $V^*$, which suffices for pairing with the $V$-valued columns of $K$.
\end{proof}

\begin{proof}[Proof of Theorem~\ref{th:uniq}]
Fix a starting time $s$ in $I_0$ and an arbitrary end time $t\in I_0$ with $0<t-s\le h_1$. Write $I=[s,t]$ and
\[
 X_t=\sup_{s\le r\le t}|Z_r|^2,\quad Y_t=D_I,\quad
 A_t^0=|Z_s|^2+\int_s^t L_h|Z_h|^2\dd h .
\]
For $e\in\R^{2m}$ put $f_r\cdot e=(Z_r,\iota_1 K_r e)$. In (U2) this is precisely $\du{jZ_r}{K_r e}$. In either case the product increment is bounded using the $E_0$-norm of $\iota_0 Z$ and the operator norm of $K$ into $E_1$. Thus \eqref{eq:K} and \eqref{eq:WD} give
\begin{equation}\label{eq:f2}
 \|f\|_{\infty,I}\le C_R P_I^2,\qquad
 \vr f{p_1}I\le C_R(P_I W_I+P_I^2 B_I^\chi)
 \le C_R(P_I^2+P_I\sqrt{Y_t}).
\end{equation}
By \eqref{eq:yl} on each $[s,r]\subset I$, the absolute value of $2\int_s^r f_h\dd\widehat b_h$ is bounded by $C_R(t-s)^\ka(P_I^2+Y_t)$, using $2P_I\sqrt{Y_t}\le P_I^2+Y_t$. Applying \eqref{eq:chain}, \eqref{eq:sub} and \eqref{eq:lm} with $P_I^2\le 2X_t+2\beta^2$ gives, for a constant $C_*$ independent of $s,t$,
\begin{equation}\label{eq:shortdiff}
 |Z_r|^2+D_{[s,r]}
 \le A_t^0+C_*(t-s)^\ka(2X_t+2\beta^2+Y_t),\qquad s\le r\le t .
\end{equation}
Dropping the dissipation and taking the supremum over $r$ bounds $X_t$. Setting $r=t$ and dropping $|Z_t|^2$ bounds $Y_t$. Add the two bounds and put $c_t=C_*(t-s)^\ka$ to obtain
\[
 (1-4c_t)X_t+(1-2c_t)Y_t\le2A_t^0+4c_t\beta^2 .
\]
Choose $h_0\le h_1$ such that $C_*h_0^\ka\le1/8$. Since Lemma~\ref{lem:diff} holds on every truncated interval $[s,t]\subset I_0$ of length at most $h_0$, we have throughout this range
\[
 X_t+Y_t\le4A_t^0+\beta^2
 \le4|Z_s|^2+\beta^2+4\int_s^t L_h(X_h+Y_h)\dd h .
\]
The integral Gronwall inequality now gives
\begin{equation}\label{eq:gron}
 X_t+Y_t\le(4|Z_s|^2+\beta^2)
      \exp\left(4\int_s^t L_h\dd h\right).
\end{equation}
Partition $I_0$ into $N\le1+T/h_0$ intervals $I_j=[s_j,s_{j+1}]$ of length at most $h_0$. By \eqref{eq:preD} and \eqref{eq:gron}, with the same $C_R$ on every piece,
\[
 \sup_{I_j}|Z|^2+D_{I_j}+\beta^2\le C_R(|Z_{s_j}|^2+\beta^2).
\]
Iteration at the endpoints and summation give $\sup_{I_0}|Z|^2+D_{I_0}\le C_R(|x-y|^2+\beta^2)$. Finally, subadditivity of the variation seminorm, \eqref{eq:WD} and Cauchy--Schwarz yield
\[
 W_{I_0}^2\le\Big(\sum_j W_{I_j}\Big)^2
 \le C_R\big(N^2 P_{I_0}^2+N D_{I_0}\big).
\]
This proves \eqref{eq:stab} on the arbitrary interval $I_0$, and identical data give uniqueness.

To prove compactness, fix $t>s$, a driver $b$ and a bounded sequence $(x_n)$ in $\X$. The energy and variation estimates of Theorem~\ref{th:exist} and \eqref{eq:grow} give the bounds in \eqref{eq:unif} for $u_n=S_b(\cdot,s)x_n$ themselves. Testing their equations against each fixed basis vector gives the same equicontinuity as in Step~2 of the existence proof. By the projection argument there, a subsequence converges in $L^2(s,t;\X)$ and, after further extraction, strongly in $\X$ almost everywhere. Choose one such $r\in(s,t)$. The values $u_n(r)$ are uniformly bounded. Applying \eqref{eq:stab} to the restrictions to $[r,t]$ gives
\[
 |u_n(t)-u_k(t)|^2\le C_{R,T}|u_n(r)-u_k(r)|^2\longrightarrow0 .
\]
Hence the image sequence has a convergent subsequence in $\X$ at time $t$. No $V$-regularity at a prescribed time is needed.
\end{proof}

\begin{corollary}\label{cor:approx}
Under the assumptions of Theorem~\ref{th:uniq}, fix $I=[s,t_1]$ and write $u_n=S_{b_n}(\cdot,s)x_n$, $u=S_b(\cdot,s)x$. If $d_n=|x_n-x|+M_I(b_n-b)\to0$, then under either uniqueness hypothesis
\[
 \sup_I|u_n-u|+\vr{u_n-u}2{I;\X}
 +\|A(\cdot,u_n)-A(\cdot,u)\|_{q,I;V^*}\longrightarrow0 .
\]
If $b$ is $\gamma$-H\"older for $\ka<\gamma<1$ and $b^\pi$ is its affine interpolation on a partition of $I$ with mesh $|\pi|$, put $u^\pi=S_{b^\pi}(\cdot,s)x$. For $|x|\le R$,
\[
 \sup_I|u^\pi-u|+\vr{\iota_0(u^\pi-u)}{p_0}{I;E_0}
 \le C_{R,I,b}|\pi|^{\gamma-\ka}.
\]
In (U2) this gives a rate in the uniform norm of $\X$ and in $1/\ka$-variation in $V^*$. The convergence in $2$-variation in $\X$ holds for each fixed $x$.
\end{corollary}
\begin{proof}
Put $Z_n=u_n-u$ and $f_n=A(\cdot,u_n)-A(\cdot,u)$. The drift estimate \eqref{eq:ud} holds also under (U1) by Remark~\ref{rem:weight}. Hence \eqref{eq:driftDual} and \eqref{eq:stab} give $\|f_n\|_{1,I;V^*}\le C d_n$. To obtain convergence in $L^q$, use the full difference dissipation
\[
 D^\sharp(t,v,w)=L(v,w)|v-w|^2-2\du{A(t,v)-A(t,w)}{v-w}.
\]
By \eqref{eq:lm}, $D^\sharp\ge D$ outside the common exceptional set of times. We take the pointwise maximum with $D$ to make $D^\sharp$ nonnegative everywhere. Both \eqref{eq:uw} and \eqref{eq:ud}, whenever assumed, remain valid with $D^\sharp$. Applying \eqref{eq:stab} with this choice yields
\[
 0\le\int_I D^\sharp(r,u_n(r),u(r))\dd r\le C d_n^2.
\]
The pivot norms are uniformly bounded. Expanding the pairing, using \eqref{eq:co} on $u_n$ and applying \eqref{eq:grow} and Young's inequality to the remaining terms gives, almost everywhere,
\[
 2\du{f_n}{Z_n}\le -\tfrac c2\|u_n\|^\alpha+C(1+\|u\|^\alpha).
\]
Indeed the mixed terms are bounded by $C(1+\|u_n\|^{\alpha-1})\|u\|+C(1+\|u\|^{\alpha-1})\|u_n\|$. Since $L\ge0$, it follows that
\[
 \|f_n(r)\|_*^q\le C\big(1+\|u_n(r)\|^\alpha+\|u(r)\|^\alpha\big)
 \le C'\big(1+\|u(r)\|^\alpha+D^\sharp(r,u_n(r),u(r))\big).
\]
The last term in parentheses tends to zero in $L^1(I)$. Thus $(\|f_n\|_*^q)$ is uniformly integrable. Since $f_n\to0$ in $L^1(I;V^*)$, it converges to zero in measure. Vitali's theorem gives $\|f_n\|_{q,I;V^*}\to0$.

Let $Y_n$ be the difference of the two noise primitives starting at $s$. With $I_0=I$ and the pair $(u_n,u)$, estimates \eqref{eq:K} and \eqref{eq:stab} give $\|K\|_{\infty,I}+\vr K{p_1}I\le C d_n$. Applying \eqref{eq:yl} on all subintervals to $Y_n=\iota_1\int_s^\cdot K\dd\widehat b$ gives $\ho{Y_n}I\le C d_n$. Lemma~\ref{lem:var} now yields
\[
 \vr{Z_n}2{I;\X}^2
 \le C\|f_n\|_{q,I;V^*}\|Z_n\|_{\alpha,I;V}+C|I|^{2\ka}\ho{Y_n}I^2
 \longrightarrow0
\]
since the $L^\alpha(I;V)$ norms are uniformly bounded. Uniform convergence follows from \eqref{eq:stab}.

The interpolation error in supremum norm is at most $2[b]_{\gamma;I}|\pi|^\gamma$. Splitting an increment at the first and last intervening mesh points gives $[b^\pi]_{\gamma;I}\le3[b]_{\gamma;I}$. For $e=b^\pi-b$ use $[e]_{\ka;I}\le (2\|e\|_{\infty,I})^{1-\ka/\gamma}[e]_{\gamma;I}^{\ka/\gamma}$ and apply \eqref{eq:stab}.
\end{proof}

\begin{remark}[Finite-time coercivity]\label{rem:co}
Theorems~\ref{th:exist} and \ref{th:uniq}, together with Corollary~\ref{cor:approx}, continue to hold if \eqref{eq:co} is replaced by
$2\du{A(t,u)}u\le C-c\|u\|^\alpha+K|u|^2$ with $K\ge0$. Indeed \eqref{eq:energyneg} then has an extra term bounded by $K|I|E_I$. In the two estimates used to control $\sup_I|u|^2$ and the integral of $\|u\|^\alpha$, its combined coefficient is at most $(1+c^{-1})K|I|$. Work first on intervals where this is at most $1/4$, taking the noise absorption coefficient at most $1/4$ as well. Subdivide a finite interval to meet both restrictions. The negative term in \eqref{eq:h} remains valid since the pivot norms are bounded. The bound on $2\du{f_n}{Z_n}$ in Corollary~\ref{cor:approx} is unchanged for the same reason. The remaining arguments use only the finite-time bounds. The weighted estimate \eqref{eq:wenergy} in the attractor argument uses the strict dissipation in \eqref{eq:co}.
\end{remark}

\section{Random dynamical systems and pullback attractors}\label{sec:rds}
\subsection{The driving system and the cocycle}

Fix $1/2<\ka<H<1$. Let $\Omega=C_0(\R;\R^m)$ be the space of continuous paths vanishing at zero, with the compact-open topology and its Borel $\sigma$-field. Under the fractional Wiener measure $\Prob$, the coordinate process $B^H_t(\om)=\om(t)$ is centred Gaussian with covariance
\[
 \E[B^{H,i}_tB^{H,j}_s]=\tfrac12\delta_{ij}
       (|t|^{2H}+|s|^{2H}-|t-s|^{2H}).
\]
The shifts $\theta_r\om(h)=\om(r+h)-\om(r)$ preserve $\Prob$. For the remainder of this section (A1)--(A4), (G), either \eqref{S} or \eqref{T}, and either (U1) or (U2) are understood unless stated otherwise.

\begin{lemma}\label{lem:shift}
The map $\theta_1$ is mixing. For any fixed $\ka<\gamma<H$ there is a measurable set $\Omega_0$ of full probability, invariant under all real shifts, such that every path in $\Omega_0$ is locally $\gamma$-H\"older and
\begin{equation}\label{eq:poly}
 M_k^*(\om):=\ho{\om}{[k,k+2]}\le C_\eta(\om)(1+|k|)^\eta,
 \qquad k\in\Z,\quad \eta>0 .
\end{equation}
Moreover $M_0^*$ has moments of all finite orders.
\end{lemma}
\begin{proof}
For two fixed increments separated by $n$, their covariance is a second difference of $|t|^{2H}/2$, hence is $O(n^{2H-2})$. The joint covariance matrix of two fixed finite vectors of increments, one shifted by $n$, converges to a block diagonal matrix. Gaussianity gives mixing for bounded continuous cylinder functions. Density in $L^2(\Omega)$ and invariance of the measure extend it to all events.

On $[0,2]$, let $d_l$ be the maximum norm of adjacent increments on its $2^l$ equal subintervals. For $p\ge1$, $\|d_l\|_{L^p(\Prob)}\le C_p2^{-l(H-1/p)}$. Dyadic chaining gives $[\om]_{\gamma;[0,2]}\le C_\gamma\sum_{l\ge0}2^{l\gamma}d_l$ by approximating both endpoints from the first scale comparable to their separation. Taking $p$ arbitrarily large with $H-1/p>\gamma$ proves the moment assertion. By stationary increments this holds on all translated windows. Markov's inequality and Borel--Cantelli with $p\eta>1$ give \eqref{eq:poly} for positive rational $\eta$, and hence for all $\eta>0$. These properties can be tested at rational times and positive rational exponents $\eta$. For $h\in\R$ and $j=k+\lfloor h\rfloor$, split $[k+h,k+h+2]$ at $j+2$. Then
\[
 M_k^*(\theta_h\om)\le M_j^*(\om)+M_{j+1}^*(\om).
\]
Thus the set $\Omega_0$ of paths with the stated regularity and growth is measurable and invariant under all real shifts.
\end{proof}

For a starting time $\tau\in\R$ define
\begin{equation}\label{eq:coc}
 \ph_\ep(t,\tau,\om)x
 =S_{\ep\theta_{-\tau}\om}(\tau+t,\tau)x,\qquad t\ge0 .
\end{equation}
This convention makes the increments acting during elapsed time $[0,t]$ equal to those of $\ep\om$ on $[0,t]$. In the autonomous case $\ph_\ep$ is independent of $\tau$.

\begin{proposition}\label{prop:coc}
On $\Omega_0$, \eqref{eq:coc} defines a jointly measurable continuous cocycle over $(\tau,\om)\mapsto(\tau+t,\theta_t\om)$. More precisely, $\ph_\ep(0,\tau,\om)=\id$ and
\begin{equation}\label{eq:property}
 \ph_\ep(t+r,\tau,\om)
 =\ph_\ep(t,\tau+r,\theta_r\om)\circ\ph_\ep(r,\tau,\om)
\end{equation}
for all $r,t\ge0$. For fixed $\om$ the map $(t,\tau,x)\mapsto\ph_\ep(t,\tau,\om)x$ is continuous. It is compact in $x$ for $t>0$. For deterministic initial data the forward solution is adapted on $\Omega_0$ to the trace of the natural filtration of the driving increments.
\end{proposition}
\begin{proof}
The flow property of $S_b$ follows from uniqueness and concatenation. The identity $\theta_{-(\tau+r)}\theta_r=\theta_{-\tau}$ gives \eqref{eq:property}. Time translation of the integrals gives independence of $\tau$ for an autonomous drift.

We give details of continuity at varying starting times, since $A$ is only measurable in time. Suppose $s_n\to s$, $x_n\to x$, and $b_n\to b$ in $C^\ka$ on a common compact time interval. For $r_n\ge s_n$ with $r_n-s_n\to0$, the bounds of Theorem~\ref{th:exist} imply
\[
 S_{b_n}(r_n,s_n)x_n-x_n\longrightarrow0\quad\text{in }V^*
\]
at rate $O((r_n-s_n)^{1/\alpha}+(r_n-s_n)^\ka)$ by H\"older's inequality for the drift and \eqref{eq:yl} for the noise. The uniform pivot bound and density of $V$ imply weak convergence to $x$ in $\X$. From \eqref{eq:energyneg}, the noise integral is $O((r_n-s_n)^\ka)$ by the common variation bound, and the integrated constant in \eqref{eq:co} is $O(r_n-s_n)$. Thus the upper limit of the squared norms is at most $|x|^2$, proving strong convergence. This covers $t_n\to t=s$. If $t_n\to t>s$, work up to a common endpoint $T_*>t$ containing all sufficiently late $t_n$. At $\max(s_n,s)$ the two values approach $x$. Estimate \eqref{eq:stab} gives uniform convergence on $[\max(s_n,s),T_*]$. Evaluating at $t_n$ and using time continuity proves joint continuity.

For fixed $\om\in\Omega_0$, translation is continuous in the local $C^\ka$ topology by interpolation with the local $\gamma$-H\"older bound. On any compact interval, approximate $(\tau,\om)\mapsto\theta_{-\tau}\om$ by dyadic piecewise affine interpolation. Each approximation is jointly measurable by continuity of evaluation in the compact-open topology. Their ranges lie in a countable union of finite-dimensional subspaces. By the interpolation estimate of Corollary~\ref{cor:approx} the maps converge in $C^\ka$, so the limit is measurable with values in the separable closure of that union. Composition with the continuous solution map and exhaustion by compact intervals yield joint measurability. At elapsed time $t$ only increments on $[0,t]$ enter the solution. Interpolation on this interval alone gives measurable approximants. Their limit, assigned a fixed value in case of nonconvergence, is measurable with respect to $\sigma(\om(r):0\le r\le t)$ on the whole path space. By \eqref{eq:stab} it equals the endpoint on every path in $\Omega_0$. Restricting the filtration proves the assertion without testing membership of $\Omega_0$ from the past. Compactness follows from Theorem~\ref{th:uniq}.
\end{proof}

\begin{corollary}[Moments and approximation of the driver]\label{cor:moment}
Fix $I=[s,T]$, $\ep\ge0$ and a deterministic $x\in\X$. Let $u$ and $u^\pi$ solve \eqref{eq:path} with drivers $\ep B^H$ and the piecewise affine interpolation $\ep B^{H,\pi}$ on $I$, respectively. For each $r\in[1,\infty)$,
\begin{align}
 &\sup_{\pi}\E\left(1+\sup_I |u^\pi|^2+\int_I\|u^\pi_h\|^\alpha\dd h
        +\vr{u^\pi}2{I;\X}^2\right)^r<\infty,\label{eq:mom}\\
 &\lim_{|\pi|\to0}\E\left(\sup_I|u^\pi-u|^2+
                \vr{u^\pi-u}2{I;\X}^2\right)^r=0,\label{eq:Lconv}
\end{align}
where the variation in \eqref{eq:Lconv} is in the pivot space in both cases. Bound \eqref{eq:mom} holds for $u$ as well.
\end{corollary}
\begin{proof}
For clarity, the dyadic argument in Lemma~\ref{lem:shift} yields a Gaussian tail. On $I$ the adjacent dyadic increments at level $l$ have standard deviation $|I|^H2^{-Hl}$ in each coordinate. For $\ka<\gamma<H$ the union bound gives, for $z\ge1$,
\[
 \Prob\{\sup_{l\ge0} 2^{l\gamma}d_l>z\}
 \le C\sum_{l\ge0}2^l\exp(-c z^2 2^{2l(H-\gamma)})
 \le C'\exp(-c'z^2).
\]
Here $d_l$ is defined on $I$ and the final estimate follows by splitting the exponential into two equal factors. Chaining gives $\ho{B^H}I\le C_I\sup_l2^{l\gamma}d_l$. Interpolation preserves the $\ka$-seminorm up to a fixed multiple. Lemmas~\ref{lem:single} and \ref{lem:energy}, iterated on a fixed finite number of intervals, therefore bound the quantity inside the parentheses in \eqref{eq:mom} by $C\exp(C(1+\ho{B^H}I^{1/\ka}))$. This is integrable to every finite power because $1/\ka<2$. By the Lusin--Souslin theorem $i(V)$ is Borel in $\X$ and $i^{-1}$ is Borel there. Extending the $V$-norm by $+\infty$ off $i(V)$ gives a measurable integrand. Variation can be tested on partitions with rational interior points and the prescribed endpoints. Finally Corollary~\ref{cor:approx} gives convergence in pivot $2$-variation, and the preceding envelope permits dominated convergence in \eqref{eq:Lconv}. The pathwise rate $|\pi|^{\gamma-\ka}$ applies in the uniform pivot norm and in $p_0$-variation in $E_0$. We do not use any moment bound on the random constant in that rate.
\end{proof}

\subsection{Attraction in continuous time}

For a bounded set $E\subset\X$ write $|E|=\sup_{x\in E}|x|$. A family of nonempty closed bounded sets $E(\tau,\om)$ is called random if the distance from each $x\in\X$ to $E(\tau,\om)$ is measurable in $(\tau,\om)$. Let $\D$ consist of such families satisfying
\begin{equation}\label{eq:temp}
 \lim_{t\to\infty} e^{-\eta t}|E(\tau-t,\theta_{-t}\om)|=0
 \quad\text{for every }\eta>0\text{ and every base point }(\tau,\om).
\end{equation}
Throughout this subsection and Section~4.3 we work on the invariant full-measure set in use. We use the one-sided Hausdorff semidistance $\dist(E,K)=\sup_{x\in E}\inf_{y\in K}|x-y|$.

\begin{definition}
A $\D$-pullback attractor is a compact-valued family $\At\in\D$ satisfying
\begin{align}
 \ph_\ep(t,\tau,\om)\At(\tau,\om)&=\At(\tau+t,\theta_t\om),\quad t\ge0,\label{eq:inv}\\
 \lim_{t\to\infty}\dist\big(\ph_\ep(t,\tau-t,\theta_{-t}\om)
 E(\tau-t,\theta_{-t}\om),\At(\tau,\om)\big)&=0,\quad E\in\D.\label{eq:attr}
\end{align}
In the autonomous case omit $\tau$ throughout. Taking closures extends the attraction assertion to bounded families with measurable tempered closures.
\end{definition}

The following form of the pullback construction \cite{CF,Arnold} makes the role of noninteger times explicit. Suppress the intensity subscript and abbreviate $p=(\tau,\om)$ and $\Theta_t p=(\tau+t,\theta_t\om)$.

\begin{lemma}\label{lem:ball}
Let $\ph$ be a jointly measurable cocycle over $\Theta$, continuous in $x$, such that $\ph(t,p)$ maps bounded sets into relatively compact sets for every $t>0$ and $p$. Suppose that there are measurable functions $a_1>0$, $c_1\ge0$, $L_1\ge1$ of $\om$ alone such that for all $\tau,x$,
\begin{equation}\label{eq:rec}
 |\ph(1,p)x|^2\le a_1(\om)|x|^2+c_1(\om),\qquad
 \sup_{0\le h\le1}|\ph(h,p)x|^2\le L_1(\om)(1+|x|^2).
\end{equation}
Write $P_0=1$, $P_k(\om)=\prod_{i=1}^k a_1(\theta_{-i}\om)$. Assume that on an invariant full-measure set, for some $d_0>0$, all sufficiently small $\eta>0$ and all real $r$,
\begin{align}
 1+c_1(\theta_r\om)+L_1(\theta_r\om)&\le C_\eta(\om)e^{\eta|r|},\label{eq:tempL}\\
 P_k(\theta_r\om)&\le C_\eta(\om)\exp\big(-(d_0-\eta)k+2\eta|r|\big),\quad k\ge0 .\label{eq:prod}
\end{align}
Then $\ph$ has a unique $\D$-pullback attractor.
\end{lemma}
\begin{proof}
Define a radius and a closed ball by
\begin{equation}\label{eq:R}
 R^2(\om)=\sum_{k\ge1}P_{k-1}(\om)\big(1+c_1(\theta_{-k}\om)\big),
 \qquad B(p)=\{x:|x|\le R(\om)\}.
\end{equation}
After a real shift $r$, the $k$th summand is bounded by $C'_\eta(\om)e^{3\eta|r|-(d_0-2\eta)k}$. Hence the radius is finite, measurable and tempered. Reindexing gives
\[
 R^2(\theta_1\om)=1+c_1(\om)+a_1(\om)R^2(\om),\qquad
 \ph(1,p)B(p)\subset B(\Theta_1p).
\]
This inclusion is only needed at time one.

For pullback time $t=n+h$, $n\in\N$, $0\le h<1$, start in $E(\Theta_{-t}p)$ and run for $h$ to obtain $y$ at $\Theta_{-n}p$. The second bound in \eqref{eq:rec} gives
$|y|^2\le L_1(\theta_{-t}\om)(1+|E(\Theta_{-t}p)|^2)$.
After the remaining $n$ steps the squared norm is bounded by
\begin{equation}\label{eq:iterate}
 P_n(\om)|y|^2+\sum_{k=1}^n P_{k-1}(\om)c_1(\theta_{-k}\om)
 \le P_n(\om)|y|^2+R^2(\om)-1 .
\end{equation}
Choose $\eta>0$ sufficiently small that $4\eta<d_0$. By \eqref{eq:temp}, $|E(\Theta_{-t}p)|\le e^{\eta t}$ for all sufficiently large real $t$. Equations \eqref{eq:tempL} and \eqref{eq:prod} now give
\[
 P_n(\om)|y|^2\le C_\eta'(\om)e^{-(d_0-4\eta)n+3\eta}
\]
uniformly in $0\le h<1$. Thus \eqref{eq:iterate} proves absorption in $B(p)$ at all sufficiently large real pullback times.

For $n\ge1$ put
\begin{equation}\label{eq:Ksets}
 K_n(p)=\overline{\ph(n,\Theta_{-n}p)B(\Theta_{-n}p)},\qquad
 \At(p)=\bigcap_{n\ge1}K_n(p).
\end{equation}
The $K_n$ are nonempty decreasing compact subsets of $B(p)$ by the unit-time inclusion and positive-time compactness. Thus $\At$ is nonempty, compact and tempered. If $(d_j)$ is dense in the closed unit ball of $\X$, then
\[
 \dist(\{x\},K_n(p))=
 \inf_j |x-\ph(n,\Theta_{-n}p)(R(\theta_{-n}\om)d_j)|.
\]
The limit of these distances equals the distance to $\At(p)$ by nested compactness. This proves measurability. Moreover $\dist(K_n(p),\At(p))\to0$, since otherwise counterexamples in $K_1(p)$ would have a limit in every $K_n(p)$. For fixed $n$ and sufficiently large $t$, the first $t-n$ units of a pullback orbit from $E(\Theta_{-t}p)$ bring it into $B(\Theta_{-n}p)$. The final $n$ units bring it into $K_n(p)$. Letting $n$ increase proves \eqref{eq:attr}.

To prove strict invariance, take $x\in\At(p)$, choose $x_n\in B(\Theta_{-n}p)$ whose images at $p$ approach $x$, and run for $r\ge0$ more units. Attraction of $B$ at $\Theta_rp$ for times $n+r$ and continuity imply $\ph(r,p)x\in\At(\Theta_rp)$. Conversely, approximate $y\in\At(\Theta_rp)$ by images of $y_n\in B(\Theta_{r-n}p)$ over time $n>r$. For $z_n=\ph(n-r,\Theta_{r-n}p)y_n$, attraction of $B$ at $p$ gives $\dist(\{z_n\},\At(p))\to0$. Choose $a_n\in\At(p)$ with $|z_n-a_n|\to0$. A subsequence of $a_n$, hence also of $z_n$, converges to some $x\in\At(p)$. Continuity and the cocycle identity give $\ph(r,p)x=y$. Finally, any two such families attract each other and are invariant and closed, hence coincide.
\end{proof}

\subsection{Subcritical and critical growth}

\begin{theorem}\label{th:att}
In the setting of Proposition~\ref{prop:coc}, the following conclusions hold for \eqref{eq:auto} and \eqref{eq:nonauto}.
\begin{enumerate}
\item[(i)] Under \eqref{S}, for every $\ep\ge0$ there is a unique tempered $\D$-pullback attractor.
\item[(ii)] Under \eqref{T}, the same holds for all $\ep\ge0$ if $\alpha>2$.
\item[(iii)] Under \eqref{T} with $\alpha=2$, there is a constant $C_4\ge1$, depending only on the fixed coefficients and exponents, such that the same conclusion holds whenever
\begin{equation}\label{eq:neg}
 \E\log a_0(\ep M_0^*)<0,\qquad
 a_0(z)=e^{-\lambda}+C_4z(1+z)L_0(z).
\end{equation}
In particular this holds for every sufficiently small $\ep\ge0$.
\end{enumerate}
In (iii) one may fix the intensity before choosing the invariant full-measure set. In the autonomous case the attractor depends only on $\om$.
\end{theorem}
\begin{proof}
Put $M(\om)=\ho{\om}{[0,1]}$, $z=\ep M(\om)$. In (i), \eqref{eq:subglobal} and \eqref{eq:stepS} give \eqref{eq:rec} with $a_1=\xi$ and $c_1,L_1$ bounded by $C(1+z)^N$. For a real $r\in[k,k+1)$ we have $M(\theta_r\om)\le M_k^*(\om)$. Thus \eqref{eq:tempL} holds on $\Omega_0$ by \eqref{eq:poly} and \eqref{eq:prod} with $d_0=-\log\xi$ is immediate.

For (ii) take $L_1=L_0(z)$. In the last of the $n=n(z)$ equal subintervals from \eqref{eq:pieces}, choose a time $r$ with
\[
 \|u_r\|^\alpha\le2nL_0(z)(1+|x|^2)
\]
using \eqref{eq:exp}, where $x$ is the initial value at the start of the unit interval. Only the resulting bound is used, so no measurable choice of $r$ is needed. The remaining interval has noise scale at most $y_0$. By \eqref{eq:short} and the continuous embedding,
\begin{align}
 |u_{\tau+1}|^2
 &\le C\big(1+[nL_0(z)(1+|x|^2)]^{2/\alpha}\big)\nonumber\\
 &\le\tfrac12|x|^2+C\big(1+[nL_0(z)]^{2/(\alpha-2)}\big).\label{eq:super}
\end{align}
The last step uses $2/\alpha<1$. Take $a_1=1/2$ and the remaining term as $c_1$. In \eqref{eq:poly} choose a power smaller than $\ka$. It follows that $\log(1+c_1+L_1)$ is sublinear under real shifts. Apply Lemma~\ref{lem:ball}.

In (iii) use \eqref{eq:wenergy}, \eqref{eq:critnoise} and \eqref{eq:exp}. For a sufficiently large fixed $C_4$, \eqref{eq:rec} holds with
\[
 a_1(\om)=a_0(z),\qquad c_1(\om)=C_4+a_0(z),\qquad L_1(\om)=L_0(z).
\]
The constants in this argument are independent of $\ep$ because the intensity was included in the driver. Again \eqref{eq:tempL} holds. For $0\le\ep\le1$,
\[
 |\log a_0(\ep M_0^*)|\le C\big(1+(M_0^*)^{1/\ka}\big).
\]
Hence $\E\log a_0(\ep M_0^*)\to-\lambda$ as $\ep\downarrow0$. The logarithm is integrable for each fixed $\ep$ as well.

Fix an intensity satisfying \eqref{eq:neg}. Put $\ell_j=\log a_0(\ep M_j^*)$, $d_0=-\E\ell_0>0$ and define $T_0=0$, $T_{j+1}-T_j=\ell_j$ for $j\in\Z$. Since $\ell_j=\ell_0\circ\theta_j$ and both $\theta_1$ and $\theta_{-1}$ are ergodic by Lemma~\ref{lem:shift}, Birkhoff's theorem gives $T_j=-d_0j+o(|j|)$ almost surely in both directions. Thus $|T_j+d_0j|\le C_\eta(\om)+\eta|j|$ for all $j\in\Z$. For $r\in[n,n+1)$ we have $M(\theta_{r-i}\om)\le M_{n-i}^*(\om)$. Monotonicity of $a_0$ now gives, for $k\ge1$,
\begin{align*}
 \log P_k(\theta_r\om)
 &\le \sum_{i=1}^k\ell_{n-i}=T_n-T_{n-k}\\
 &\le -d_0k+\eta(|n|+|n-k|)+C_\eta(\om)\\
 &\le -(d_0-\eta)k+2\eta|r|+C'_\eta(\om).
\end{align*}
Thus \eqref{eq:prod} holds simultaneously for every real $r$. To specify an invariant full-measure set, take the paths in $\Omega_0$ satisfying \eqref{eq:prod} for every rational $0<\eta<d_0/2$ with some finite constant for each $\eta$. The supremum over $r$ can be taken over the rationals by continuity of shifts in local $C^\ka$. Under translation by $h$ the constant increases by at most the factor $e^{2\eta|h|}$. This set is measurable and invariant. A smaller positive rational exponent gives the same estimate for any admissible real exponent. Lemma~\ref{lem:ball} proves (iii). Formula \eqref{eq:Ksets} gives independence of $\tau$ in the autonomous case.
\end{proof}

\begin{proof}[Proof of Theorem~\ref{th:short}]
Choose $\ka\in(1-\chi/2,H)$ and $\alpha=q=2$, $\varpi=0$, $D=\nu\|u-v\|^2$, $w=1$, $\sigma=0$ and $\mu=1$. Then $a=1$ and $\delta=1+\theta<2$ for any $\theta\in(2(1-\ka),1)$. Apply Theorems~\ref{th:exist}, \ref{th:uniq}, Proposition~\ref{prop:coc} and Theorem~\ref{th:att}(i).
\end{proof}

\begin{corollary}[Vanishing noise]\label{cor:usc}
In cases (i) and (ii) of Theorem~\ref{th:att} fix $\ep_0>0$. In case (iii) choose $\ep_0>0$ satisfying \eqref{eq:neg}. On one invariant set of full probability, for all $\tau$,
\[
 \lim_{\ep\downarrow0}\dist(\At_\ep(\tau,\om),\At_0(\tau))=0 .
\]
Here $\At_0$ is the pullback attractor for the deterministic equation.
\end{corollary}
\begin{proof}
The bounds in \eqref{eq:rec} for $\ep_0$ dominate all corresponding bounds for $0\le\ep\le\ep_0$, by monotonicity in $z$. Construct every attractor with this same ball $B$ in \eqref{eq:R}. At zero intensity we may also use deterministic constants in \eqref{eq:rec}. The resulting deterministic attractor attracts every $E\in\D$ by Lemma~\ref{lem:ball}, including the common random ball. By uniqueness it equals the family constructed using that ball. Fix $p$ and an integer $n$. By invariance, the semidistance in question is bounded by
\begin{align*}
 &\sup_{x\in B(\Theta_{-n}p)}
 |\ph_\ep(n,\Theta_{-n}p)x-\ph_0(n,\Theta_{-n}p)x|\\
 &\hspace{10mm}+\dist\big(\ph_0(n,\Theta_{-n}p)B(\Theta_{-n}p),\At_0(\tau)\big).
\end{align*}
For fixed $n$ the first term tends to zero by \eqref{eq:stab}. The second tends to zero as $n\to\infty$ by attraction of $B$. The order of these two limits requires no estimates uniform in $n$ in \eqref{eq:stab}.
\end{proof}

\section{Limits of the attractor and uniqueness results}\label{sec:inst}
\subsection{Failure of pullback absorption at large intensity}

The logarithmic condition \eqref{eq:neg} is sufficient. The next example concerns the need for some additional restriction in the critical quadratic case. It uses only one driving component.

\begin{theorem}\label{th:escape}
For every $H\in(1/2,1)$ there is an autonomous equation on $L^2((0,\pi);\R^2)$ driven by a scalar fractional Brownian motion of intensity $\ep\ge0$ and satisfying (A1)--(A4), (G), \eqref{T} and (U1) with $\alpha=2$. Its drift is strictly dissipative and linear, and its diffusion is smooth, nonlinear and of linear growth. The following assertions hold.
\begin{enumerate}
 \item[(i)] The solution cocycle is globally well posed and compact at positive times for every $\ep$. For all sufficiently small $\ep$ it has a tempered random attractor.
 \item[(ii)] There are a deterministic $x_*\in\X$ and a finite $\ep_c>0$ such that, on one event of probability one, for every $\ep>\ep_c$,
 \begin{equation}\label{eq:explode}
  \liminf_{n\to\infty}\frac1n
  \log|\ph_\ep(n,\theta_{-n}\om)x_*|>0 .
 \end{equation}
 In particular no compact random set attracts even this singleton in the pullback sense.
\end{enumerate}
\end{theorem}

\begin{proof}
Let $V=H_0^1((0,\pi);\R^2)$ with the gradient norm. For $e(\xi)=\sqrt{2/\pi}\sin\xi$, set $x_i=(u_i,e)_{L^2}$ and $\Pi u=(x_1e,x_2e)$. This is the $\X$-orthogonal projection onto the first mode in each component. Fix $a_*>k>0$ and $\ell_*>0$. Let $M(x_1,x_2)=(x_2,x_1)$ act pointwise. Set
\begin{align}
 A(u)&=\Delta u+(1-a_*)\Pi u+kM\Pi u,\nonumber\\
 G(u)&=\big(g(x_1)e,-g(x_2)e\big),\qquad
 g(x)=x h(x),\quad h(x)=1+\frac{\ell_*}{1+x^2} .\label{eq:unstableG}
\end{align}
For $m=1$ we identify $G$ with its column. By orthogonality also in the gradient norm,
\[
 \du{A(u)}u\le-\|(1-\Pi)u\|^2-(a_*-k)|\Pi u|^2
 \le-\min(1,a_*-k)\|u\|^2 .
\]
Put $c_*=\min(1,a_*-k)$. Since $|u|\le\|u\|$, the last bound gives
\[
 2\du{A(u)}u\le-c_*\|u\|^2-c_*|u|^2.
\]
The linear map $A:V\to V^*$ is bounded. Thus (A1)--(A4) hold with $\alpha=q=2$, $\varpi=0$, $L=0$ and $D=c_*\|u-v\|^2$. For $w=1$, \eqref{eq:uw} follows from $\|A(u)-A(v)\|_*^2\le C D$. Boundedness of $g'$ and $g''$ gives the diffusion regularity in (U1) and (G) with $\sigma=\mu=1$. Thus $a=1$ and \eqref{T} holds. Along the first component $F((xe,0))/x^2=h(x)\to1$ as $x\to\infty$, precluding \eqref{S}. Theorems~\ref{th:exist} and \ref{th:uniq}, Proposition~\ref{prop:coc} and Theorem~\ref{th:att}(iii) prove (i).

Take $x_*=(e,e)$ at time $s$ and use the driver $\ep b$ for any scalar locally $\ka$-H\"older path $b$. Testing against each higher Dirichlet mode gives $\dot u_{i,j}=-j^2u_{i,j}$ for its coefficient in component $i$, $j\ge2$. All these coefficients vanish initially, hence identically. The solution is $(Xe,Ye)$, where $X_s=Y_s=1$ and
\begin{align}
 \dd X&=(-a_*X+kY)\dd t+\ep g(X)\dd b,\nonumber\\
 \dd Y&=(kX-a_*Y)\dd t-\ep g(Y)\dd b .\label{eq:cooperative}
\end{align}
The bounded drift along the trajectory on compact intervals and \eqref{eq:yl} with $p=2$ imply local $\ka$-H\"older continuity of $X,Y$. Put
\[
 \Lambda(x)=\int_1^x\frac{\dd r}{r h(r)},\quad x>0,\qquad h_*=1+\ell_*.
\]
Then $1\le h\le h_*$ and $\Lambda(0+)=-\infty$. Up to a first exit from the positive quadrant, the Young chain rule gives
\[
 \dd\Lambda(X)=\frac{-a_*+kY/X}{h(X)}\dd t+\ep\dd b,\qquad
 \dd\Lambda(Y)=\frac{-a_*+kX/Y}{h(Y)}\dd t-\ep\dd b .
\]
The rule follows by Taylor expansion on compact subintervals before exit, since $2\ka>1$. Both drifts are bounded below by $-a_*$. Thus for $s\le t\le T$ before exit,
\[
 \min\{\Lambda(X_t),\Lambda(Y_t)\}
 \ge -a_*(T-s)-\ep\sup_{s\le r\le T}|b_r-b_s|.
\]
Global existence and continuity exclude a finite exit through either axis.

Define
\[
 U=\tfrac12(\Lambda(X)+\Lambda(Y)),\quad
 V_0=\tfrac12(\Lambda(X)-\Lambda(Y)),\quad
 Z=\tfrac12\log(X/Y),\quad C_t=\cosh(2Z_t).
\]
When $h\equiv1$, we recover the logarithmic coordinates $(\tfrac12\log(XY),Z)$ used by Bena\"{\i}m et al.~\cite{BLSS} for two coupled populations.
Since $|\Lambda(X)-\Lambda(Y)|\le|\log X-\log Y|$, we have $|V_0(t)|\le |Z_t|\le C_t$. Write $h_X=h(X_t)$ and $h_Y=h(Y_t)$. The noise cancels in $U$, and the drifts of $U$ and $V_0$ are respectively
\begin{align*}
 \dot U_t&=-\tfrac{a_*}{2}(h_X^{-1}+h_Y^{-1})
   +\tfrac k2(e^{-2Z_t}/h_X+e^{2Z_t}/h_Y),\\
 q_t&=\tfrac{a_*}{2}(h_Y^{-1}-h_X^{-1})
   +\tfrac k2(e^{-2Z_t}/h_X-e^{2Z_t}/h_Y).
\end{align*}
Using $1\le h_X,h_Y\le h_*$ yields
\begin{equation}\label{eq:logsum}
 \dot U_t\ge -a_*+\frac{k}{h_*}C_t,\qquad
 \dd V_0(t)=q_t\dd t+\ep\dd b_t,\qquad |q_t|\le a_*+k C_t.
\end{equation}
For any integer $j$ with $[j,j+1]$ in the solution interval, take $\psi(r)=\sin(\pi r)$ on $[0,1]$ and define
\[
 \Xi_j(b)=\int_j^{j+1}\psi(t-j)\dd b_t .
\]
As $\psi$ vanishes at both endpoints, integration by parts in the second equation of \eqref{eq:logsum} gives
\begin{align}
 \ep|\Xi_j(b)|
 &\le\int_j^{j+1}\big(|\psi'(t-j)|\,|V_0(t)|+|\psi(t-j)|\,|q_t|\big)\dd t\nonumber\\
 &\le(\pi+a_*+k)\int_j^{j+1} C_t\dd t . \label{eq:forced}
\end{align}
In particular this lower bound on the integral of $C_t$ is independent of the state at the start of the interval.

Take $b=B^H$. Integration by parts gives the measurable representation
\[
 \Xi_j(\om)=-\int_0^1\psi'(r)(\om(j+r)-\om(j))\dd r
           =\Xi_0(\theta_j\om).
\]
By Lemma~\ref{lem:shift} this sequence is stationary and ergodic. Each variable is centred Gaussian with variance
\[
 \varsigma_H^2=\E\Xi_0^2=H(2H-1)\int_0^1\int_0^1
 \psi(r)\psi(t)|r-t|^{2H-2}\dd r\dd t>0 .
\]
Indeed the covariance of two step sums is given by this bilinear integral with their step functions, by integrating the mixed derivative of the covariance over each rectangle. Uniform approximation of $\psi$ and integrability of the kernel give convergence in $L^2$ and the displayed variance. The Gaussian limit agrees with the pathwise Young integral. Birkhoff's theorem for $\theta_{-1}$ gives, on a full-measure subset of $\Omega_0$ independent of $\ep$,
\[
 \frac1n\sum_{j=-n}^{-1}|\Xi_j|\longrightarrow
 m_H:=\E|\Xi_0|=\sqrt{2/\pi}\,\varsigma_H>0 .
\]
For a solution started at $-n$, its transformed mean satisfies $U^{(-n)}(-n)=0$. Summing \eqref{eq:logsum}--\eqref{eq:forced} gives
\[
 U^{(-n)}(0)\ge -a_* n+\frac{k\ep}{h_*(\pi+a_*+k)}
          \sum_{j=-n}^{-1}|\Xi_j|.
\]
Consequently
\[
 \liminf_{n\to\infty}\frac{U^{(-n)}(0)}{n}
 \ge -a_*+\frac{k\ep m_H}{h_*(\pi+a_*+k)} .
\]
Set $\ep_c=a_* h_*(\pi+a_*+k)/(k m_H)$. For $\ep>\ep_c$, $U^{(-n)}(0)>0$ for all sufficiently large $n$. Since $\Lambda(x)\le\log^+x$ on $(0,\infty)$, at these endpoints
\[
 \log\sqrt{X^2+Y^2}\ge\log\max(X,Y)\ge U^{(-n)}(0).
\]
By autonomy and \eqref{eq:coc} with $\tau=-n$, the endpoint is $y_n=\ph_\ep(n,\theta_{-n}\om)x_*=S_{\ep\om}(0,-n)x_*$. This proves \eqref{eq:explode}. For any compact random set $K$, $\dist(\{y_n\},K(\om))\ge |y_n|-|K(\om)|\to\infty$ on the same event.
\end{proof}

\begin{remark}
The bound $\ep_c$ is sufficient for escape. The following extension shows which features of $g$ enter the lower bound. The two components respond to a common signal with opposite signs. The coupling converts the imbalance into growth of the transformed mean. The argument also works at $\ell_*=0$, where the first-mode noise matrix $\mathrm{diag}(1,-1)$ does not commute with $kM$. For $\ell_*>0$ the mechanism persists under the smooth nonlinear perturbation in \eqref{eq:unstableG}. For comparison, with the same drift and scalar homogeneous diffusion $G(u)=cu$, the noise contributes only the factor $\exp(\ep c(B^H_0-B^H_{-n}))$ on $[-n,0]$. Its logarithm is $o(n)$ almost surely by the ergodic theorem for unit increments.

More generally, take $g(x)=xh(x)$ with $g$ globally Lipschitz and $C^{1,\chi}_{\loc}$, $\chi>2(1-\ka)$, and assume $0<h_-\le h(x)\le h_+<\infty$ for $x>0$. No symmetry is required for this extension of the escape bound. The arguments above use only positive values of $X,Y$. The chain rule is valid since $\Lambda$ is $C^2$ on compact subintervals of $(0,\infty)$. Now $|V_0|\le |Z|/h_-$,
\[
 \dot U\ge-a_*/h_-+kC_t/h_+,\qquad
 |q_t|\le(a_*+kC_t)/h_-,\qquad
 \ep|\Xi_j|\le\frac{\pi+a_*+k}{h_-}\int_j^{j+1}C_t\dd t .
\]
As $\Lambda(x)\le h_-^{-1}\log^+x$, the conclusion of \eqref{eq:explode} follows whenever
\[
 \ep>\frac{a_*h_+(\pi+a_*+k)}{k h_-^2 m_H}.
\]
The small-intensity conclusion follows as before from \eqref{T} and (U1).
\end{remark}

\subsection{The sign of the growth exponent at infinity}
We now locate the transition for the specific perturbation $g(x)=x(1+\ell_* /(1+x^2))$. The sign of the linear growth exponent at infinity determines the existence of a tempered attractor whenever this exponent is nonzero. The explicit bound $\ep_c$ in the proof above gives the simultaneous pathwise escape assertion of Theorem~\ref{th:escape}.

\begin{proposition}\label{prop:sign}
In \eqref{eq:cooperative} let $L_{t,s}$ be the solution matrix obtained by replacing $g(x)$ by $x$ and taking $b=B^H$. Use the maximum norm and its induced matrix norm. The limit
\[
 \lambda_{\rm lin}(\ep)=\lim_{n\to\infty}n^{-1}\E\log\|L_{n,0}\|_\infty
\]
exists, is even and convex on $\R$ and has a unique positive zero $\ep_*$. For each fixed $\ep$, the same limit holds almost surely with the expectation omitted. For $g(x)=x(1+\ell_* /(1+x^2))$ with $\ell_*>0$, the SPDE of Theorem~\ref{th:escape} has a unique tempered pullback attractor if $0\le\ep<\ep_*$. For each $\ep>\ep_*$ there is a deterministic $d>0$ such that no compact random set attracts the singleton $\{(de,de)\}$ in the pullback sense. The case $\ep=\ep_*$ is left open.
\end{proposition}

\begin{proof}
Write $F_{t,s}$ for the nonlinear flow in \eqref{eq:cooperative}, $\mathbf1=(1,1)^\top$ and $\sigma_1=1$, $\sigma_2=-1$. Let $P_w(x)$ solve $\partial_w P_w=g(P_w)$, $P_0(x)=x$. On a compact interval $I$ put
\[
 C_I=\exp\big(\|g'\|_\infty|\ep|\operatorname{osc}_I b\big),\qquad
 D_I=\log C_I+(a_*+k)|I|C_I^2 .
\]
For $s\le t$ in $I$ set $w_i(t)=\sigma_i\ep(b_t-b_s)$. Then $C_I^{-1}\le P'_{w_i(t)}(x)\le C_I$, where the prime denotes the spatial derivative. By the Young chain rule the substitution $X_i(t)=P_{w_i(t)}(v_i(t))$ gives, for $j=3-i$,
\[
 \dot v_i=\frac{-a_*P_{w_i}(v_i)+kP_{w_j}(v_j)}{P'_{w_i}(v_i)} .
\]
The right side is increasing in $v_j$, so comparison gives order preservation. Indeed, adding a positive constant to each equation for the upper solution prevents a first contact between strictly ordered solutions. Continuous dependence then gives the assertion for weak inequalities. The flow is odd by uniqueness. In the positive cone,
$\dot v_i\ge-a_*C_I^2v_i+kC_I^{-2}v_j$ and $|\dot v|_\infty\le(a_*+k)C_I^2|v|_\infty$. Thus for $r>0$,
\begin{equation}\label{eq:signbound}
 e^{-D_I}\le (F_{t,s}(r\mathbf1))_i/r\le e^{D_I}.
\end{equation}
These bounds hold also for $L$ since $\|g'\|_\infty\ge1$. In the linear case forward and backward Gronwall estimates on $v$ give $\|L_{t,s}^{\pm1}\|_\infty\le e^{D_I}$. For fixed $I$, $D_I$ is integrable by the Gaussian tail estimate in the proof of Corollary~\ref{cor:moment}.

Uniformly for $s\le t$ in $I$ we have
\begin{equation}\label{eq:signlimit}
 r^{-1}F_{t,s}(r\mathbf1)\longrightarrow L_{t,s}\mathbf1\qquad(r\to\infty).
\end{equation}
Indeed $v_i/r$ stays in $[e^{-D_I},e^{D_I}]$. For $u$ in this interval and bounded $w$, $P_w(ru)/r\to e^wu$ and $P'_w(ru)\to e^w$ uniformly. This follows by integrating the logarithmic derivatives $g(P_w)/P_w$ and $g'(P_w)$, both tending uniformly to one since $P_w(ru)\ge e^{-|w|\|g'\|_\infty}ru$. The equation for $v/r$ therefore differs from its linear counterpart by a uniformly vanishing term. Gronwall's inequality gives \eqref{eq:signlimit}.

Put $M_n=\max_i(L_{n,0}\mathbf1)_i=\|L_{n,0}\|_\infty$ and $m_n=\min_i(L_{n,0}\mathbf1)_i$. Positivity and stationary increments make $\E\log M_n$ subadditive and $\E\log m_n$ superadditive. Their difference is bounded uniformly in $n\ge1$. Indeed on $I=[n-1,n]$ the lower comparison above gives
\[
 m_n\ge C_I^{-1}e^{-a_*C_I^2}\sinh(kC_I^{-2})M_{n-1},
 \qquad M_n\le e^{D_I}M_{n-1},
\]
by exponentiating the matrix with diagonal $-a_*C_I^2$ and off-diagonal $kC_I^{-2}$. Since $\sinh x\ge x$ for $x\ge0$, the logarithmic gap has bounded expectation. Hence by subadditivity both expectations divided by $n$ converge to the same finite limit.

This limit is also the almost sure exponent for each fixed $\ep$. For any integer $N\ge1$ write $n=jN+r$, $0\le r<N$, and $I_j=[jN,(j+1)N]$. Successive applications of positivity and \eqref{eq:signbound} give
\[
 e^{-D_{I_j}}\prod_{l=0}^{j-1}m_N(\theta_{lN}\om)
 \le m_n\le M_n\le
 e^{D_{I_j}}\prod_{l=0}^{j-1}M_N(\theta_{lN}\om).
\]
By integrability and Borel--Cantelli, $D_{I_j}=o(j)$ almost surely. Taking logarithms and dividing by $n$, the ergodic theorem for $\theta_N$ bounds the lower and upper limits by $N^{-1}\E\log m_N$ from below and $N^{-1}\E\log M_N$ from above. Letting $N\to\infty$ proves the assertion.

Exchanging the coordinates proves evenness. For convexity we adapt the spin representation of Collin, Giacomin and Hu~\cite{CGH} for the continuum random field Ising chain. Fix $b$ and let $N$ be an auxiliary Poisson process of rate $k$ with jump times $t_1<\cdots<t_{N_n}$ in $(0,n)$. Set $t_0=0$, $t_{N_n+1}=n$. Then
\[
 (L_{n,0}\mathbf1)_i=e^{(k-a_*)n}\E_N\exp\!\left(
 \ep\sigma_i\sum_{l=0}^{N_n}(-1)^{N_n-l}(b_{t_{l+1}}-b_{t_l})\right).
\]
Iterating the variation-of-constants formula for the diagonal equations gives weight $e^{-a_*n}k^m$ on the simplex of $m$ jumps. Tracing the sign $\sigma_i$ back from time $n$ gives $\sigma_i(-1)^{m-l}$ on $(t_l,t_{l+1})$. The joint density of these $m$ jumps and no others is $e^{-kn}k^m$, giving the prefactor. The signed sum of increments is bounded in modulus by $(N_n+1)\operatorname{osc}_{[0,n]}b$, so the expansion converges absolutely. H\"older's inequality gives log-convexity of each row sum in $\ep$, hence convexity of $\log M_n$.

At $\ep=0$ the limit is $k-a_*<0$. For $(X,Y)^\top=L_{t,0}\mathbf1$ write $Z=\tfrac12\log(X/Y)$ and $U=\tfrac12\log(XY)$. The resulting equations have the form of the switching system of Bena\"{\i}m et al.~\cite{BLSS}, with dispersal rate $k$, loss rate $a_*-k$ and $\ep\dd b_t$ in place of $u(t)\dd t$. Indeed, the Young chain rule gives $\dd Z_t=-k\sinh(2Z_t)\dd t+\ep\dd b_t$ and $\dot U_t=-a_*+k\cosh(2Z_t)$. Testing the first equation as in \eqref{eq:forced} gives $|\ep\Xi_j|\le(\pi+k)\int_j^{j+1}\cosh(2Z_t)\dd t$. Since $U_n\le\log M_n$, summation and expectation give
\[
 \lambda_{\rm lin}(\ep)\ge -a_*+k|\ep|\E|\Xi_0|/(\pi+k).
\]
A finite convex function on $\R$ is continuous. Since its value at zero is negative and the lower bound tends to infinity, it has a positive zero. The secant from zero to this root has strictly positive slope. Monotonicity of secant slopes makes every value to the right positive, and convexity makes all intermediate values negative. In particular,
\[
 0<\ep_*\le \frac{a_*(\pi+k)}{k m_H}<\ep_c .
\]

Suppose first that $\lambda_{\rm lin}(\ep)<0$. Put
\[
 Q_R=\sup_{r\ge R}|F_{N,0}(r\mathbf1)|_\infty/r,\qquad
 A_R=2Q_R^2,\qquad W=\sup_{0\le s\le1}\log A_R(\theta_s\om).
\]
The suprema are measurable by continuity in the finite parameters. We can choose an integer $N$ and then $R>0$ so that $\E W=-d_0<0$. Indeed \eqref{eq:signbound}--\eqref{eq:signlimit} on $[0,N+1]$ give by dominated convergence
\[
 \lim_{R\to\infty}\E W=\log2+2\E\sup_{0\le s\le1}\log\|L_{N+s,s}\|_\infty
 \le\log2+2\E\log M_N+4\E D_{[0,1]},
\]
using $L_{N+s,s}=L_{N+s,N}L_{N,0}L_{s,0}^{-1}$. The right side is negative for large $N$. In taking the supremum the two end factors are controlled by $\exp D_{[N,N+1]}$ and $\exp D_{[0,1]}$, respectively. Their logarithms have the same expectation by stationary increments.

Apply Lemma~\ref{lem:ball} to the two first-mode coefficients in Euclidean norm with time rescaled by $N$ and base $\theta_{Nt}$. Oddness and order preservation bound the absolute values of both coordinates at time $N$ by $Q_R\max(R,|x|_\infty)$. Thus \eqref{eq:rec} holds with $a_1=A_R$, $c_1=A_R R^2$ and $L_1=2e^{2D_{[0,N]}}$. Integrability gives $D_{[j,j+N+1]}=o(|j|)$ almost surely in both directions. This proves \eqref{eq:tempL} since $[Nr,Nr+N]\subset[j,j+N+1]$ for $j=\lfloor Nr\rfloor$.

For $p=0,\ldots,N-1$ form the two-sided sums $S_0^p=0$,
$S_{j+1}^p-S_j^p=W(\theta_{p+jN}\om)$. By ergodicity $S_j^p=-d_0j+o(|j|)$. Writing $\lfloor Nr\rfloor=p+jN$ gives
\[
 \sum_{i=1}^l\log A_R(\theta_{Nr-iN}\om)
 \le S_j^p-S_{j-l}^p
 \le C_\eta-(d_0-\eta)l+2\eta |r|
\]
since $|j-r|\le1$. This is \eqref{eq:prod}. The set where the two bounds hold with path-dependent constants is shift invariant and measurable. Indeed one may test rational $\eta>0$ and rational shifts by continuity, which for $Q_R$ follows from \eqref{eq:signlimit} on compact intervals by adjoining $r=\infty$ to its supremum.

Rescaling preserves temperedness and pullback attraction. The product of the resulting attractor with zero in the higher modes attracts every $E\in\D$. Its first-mode projection is contained in the tempered ball of radius $|E|$ (the radius is measurable since $\{|E|>a\}$ tests intersection with an open set), and all higher modes decay at least as $e^{-4t}$. Invariance follows from the decoupling, and uniqueness from mutual attraction.

Finally let $\lambda_{\rm lin}(\ep)>0$. Choose $N$ with $\E\log m_N>0$. By \eqref{eq:signbound}--\eqref{eq:signlimit} we may take $R$ so large that
\[
 q=\inf_{r\ge R}\min_i (F_{N,0}(r\mathbf1))_i/r
 \quad\text{satisfies}\quad \E\log q>0 .
\]
The products $J_n=\prod_{j=0}^{n-1}q(\theta_{jN}\om)$ grow exponentially almost surely by ergodicity. With $J_0=1$ we have $\inf_{n\ge0}J_n>0$ almost surely. Choose deterministic $d$ such that the event $D=\{d\inf_{n\ge0}J_n\ge R\}$ has positive probability. On $D$ order preservation gives $F_{nN,0}(d\mathbf1)\ge dJ_n\mathbf1$ by induction. Thus for every $K>0$,
\[
 \liminf_{n\to\infty}\Prob\{|F_{nN,0}(d\mathbf1)|_\infty>K\}\ge\Prob(D).
\]
By stationarity the pullback endpoints have the same laws. Attraction by a compact random set would bound their norms almost surely along this sequence, implying tightness in the two-dimensional first mode. This contradicts the displayed estimate. Here the argument uses equality of the individual endpoint laws only. It does not identify the two sequences path by path.
\end{proof}

\subsection{The rate of escape above the transition}

The proof of Proposition~\ref{prop:sign} for positive exponent used only a positive probability of forward escape. To identify the almost sure pullback rate one must also control the time spent at small and intermediate amplitudes. In this example $g'(0)=h_*=1+\ell_*>1$, so the linear exponent at the origin is positive whenever the exponent at infinity is positive.

\begin{corollary}\label{cor:escape}
For the system of Proposition~\ref{prop:sign}, fix $\ep>\ep_*$. On a shift-invariant event of probability one, for every $d>0$,
\begin{equation}\label{eq:actualrate}
 \lim_{t\to\infty}\frac1t\log|\ph_\ep(t,\theta_{-t}\om)(de,de)|
       =\lambda_{\rm lin}(\ep)>0 .
\end{equation}
Here $t$ ranges over real times. The event in this statement may depend on $\ep$.
\end{corollary}

\begin{proof}
\emph{Comparison at both ends of the cone.}
Use the notation of the preceding proof. Writing $L^{(\eta)}$ for the linear flow at intensity $\eta$, we have, uniformly on each compact time interval,
\[
 \lim_{r\downarrow0}r^{-1}F_{t,s}(r\mathbf1)
               =L^{(h_*\ep)}_{t,s}\mathbf1.
\]
Indeed $|P_w(ru)|\le e^{|w|\|g'\|_\infty}r|u|$, so $P_w(ru)/r\to e^{h_*w}u$ and $P'_w(ru)\to e^{h_*w}$ uniformly for bounded $u,w$. The rescaled equation for $v$ gives the limit as in \eqref{eq:signlimit}.

Fix a sufficiently large integer $N\ge2$. Both $\E\log m_N(\ep)$ and $\E\log m_N(h_*\ep)$ are positive by the sign of the two exponents. Define
\[
 q_0=\inf_{0<r\le\delta}\min_i\frac{(F_{N,0}(r\mathbf1))_i}{r},
 \qquad
 q_\infty=\inf_{r\ge R}\min_i\frac{(F_{N,0}(r\mathbf1))_i}{r}.
\]
Choose $0<\delta<1<R$ such that $\E\log q_0>0$, $\E\log q_\infty>0$ and
\begin{equation}\label{eq:bracket}
 \E\log q_\infty\ge \E\log m_N(\ep)-1,\qquad
 \E\log Q_R\le \E\log M_N(\ep)+1 .
\end{equation}
This is possible by the two limits and domination of all three absolute logarithms by $D_{[0,N]}$. Write
\[
 Z_-(\om)=\delta\inf_{j\ge0}\prod_{i=1}^j q_0(\theta_{-iN}\om),\qquad
 T(\om)=R\left(\inf_{j\ge0}\prod_{i=0}^{j-1} q_\infty(\theta_{iN}\om)\right)^{-1}.
\]
The empty products are one. By the ergodic theorem, $0<Z_-\le\delta$ and $R\le T<\infty$ almost surely, also at all integer block shifts. Since $Z_-(\theta_N\om)=\min(\delta,q_0(\om)Z_-(\om))$, an input above $Z_-\mathbf1$ stays above the shifted lower bound at subsequent block endpoints. Starting above $T\mathbf1$ keeps both coordinates at least $R$ at every subsequent endpoint, by induction using the forward products defining $T$.

\smallskip\noindent
\emph{A transition event of positive probability.}
We claim that
\begin{equation}\label{eq:crossing}
 \mathcal C=\{F_{N,0}(Z_-\mathbf1)\ge T(\theta_N\om)\mathbf1\}
 \quad\text{satisfies}\quad\Prob(\mathcal C)>0 .
\end{equation}
Let $\mathcal G$ be generated by all increments over intervals contained in $(-\infty,0]$ or in $[1,\infty)$. In particular no increment spanning the gap is included. Both $Z_-$ and $T\circ\theta_N$ have $\mathcal G$-measurable versions. The transformed ordinary equation defines the block map for every continuous increment path, with continuous dependence on that path and the initial state. Extrema over amplitudes can be taken over countable dense sets. These versions agree with the Young maps on $\Omega_0$.

The conditional law of $\Xi_0$ from \eqref{eq:forced} given $\mathcal G$ has full support on $\R$. To see this, extend $\psi$ by zero and let $f$ be $\psi$ minus any finite linear combination of indicators of the exterior intervals. For bounded compactly supported functions of this form the covariance formula gives
\begin{align*}
 \operatorname{Var}\left(\int f\,\dd B^H\right)
 &=c_H\int_0^\infty r^{2H-4}\int_\R
            \left(\int_u^{u+r}f(x)\dd x\right)^2\dd u\dd r,\\
 c_H&=H(2H-1)(2-2H)(3-2H).
\end{align*}
Indeed the overlap kernel $(r-|x-y|)_+$ integrates against $r^{2H-4}\dd r$ to $|x-y|^{2H-2}/((2-2H)(3-2H))$ off the diagonal. Absolute integrability follows by the same formula with $|f|$. Restricting to $0<u<u+r<1$ gives a strictly positive lower bound independent of the exterior indicators. For instance the contribution from $1/4<u<3/8$, $1/8<r<1/4$ is positive since $f=\psi$ throughout $[u,u+r]$. Thus the squared distance to the closed Gaussian span of the exterior increments is strictly positive. The orthogonal residual is jointly Gaussian with every finite exterior family and hence independent of $\mathcal G$. Its variance is strictly positive, so the conditional law is a translate of a nondegenerate Gaussian.

On $I=[1,N]$, the comparison used for $m_n$ also shows for every $x\ge0$ that
\[
 \min_i(F_{N,1}(x))_i\ge b_I |x|_\infty,\qquad
 b_I=C_I^{-1}e^{-a_*C_I^2(N-1)}\sinh(kC_I^{-2}(N-1))>0 .
\]
For the solution from $Z_-\mathbf1$, estimates \eqref{eq:logsum} and \eqref{eq:forced} imply
\[
 \Lambda(|F_{1,0}(Z_-\mathbf1)|_\infty)\ge U_1\ge
 \Lambda(Z_-)-a_*+\frac{k\ep|\Xi_0|}{h_*(\pi+a_*+k)} .
\]
Thus $\mathcal C$ contains the event
\[
 |\Xi_0|>\frac{h_*(\pi+a_*+k)}{k\ep}
 \left[\Lambda\big((T\circ\theta_N)/b_I\big)-\Lambda(Z_-)+a_*\right]_+ .
\]
The threshold is finite and $\mathcal G$-measurable, including the factor $b_I$ from $[1,N]$. Writing this threshold as $K$, the conditional probability is $\Prob(|m+\sigma Z|>K\mid\mathcal G)>0$, where $m$ is the Gaussian projection, $\sigma>0$ the residual standard deviation and $Z$ the independent standardised residual. Integration proves \eqref{eq:crossing}.

\smallskip\noindent
\emph{Real pullback times.}
Write $t=nN+h$ with $0\le h<N$, let $D_n'=D_{[-(n+1)N,-nN]}$ and set
$S_j(g)=\sum_{i=1}^j\log g(\theta_{-iN}\om)$ with $S_0=0$. Almost surely $D_n'=o(n)$ by integrability, and $S_j(g)/j\to\E\log g$ for $g=q_0,q_\infty,Q_R$. The first-mode pullback endpoint is $F_{0,-t}(d\mathbf1)$ by \eqref{eq:coc}. At time $-nN$ the coordinates lie between $d e^{-D_n'}$ and $d e^{D_n'}$, uniformly in $h$.

Take rational $0<\zeta<1/3$ and $m=\lfloor(1-\zeta)n\rfloor$. Start with the clipped lower bound $x_n=\min(\delta,d e^{-D_n'})$ at $-nN$. For $i=n,\ldots,m+1$ replace the lower bound $x_i\le\delta$ by $x_{i-1}=\min(\delta,q_0(\theta_{-iN}\om)x_i)$. Positivity and order preservation justify each step. Unrolling gives
\[
 x_m=\min\left\{\delta\min_{m\le i<n} e^{S_i(q_0)-S_m(q_0)},\ x_n e^{S_n(q_0)-S_m(q_0)}\right\}.
\]
Extending the first minimum to the infimum over all $i\ge m$ can only decrease it. Thus the minimum coordinate at $-mN$ is at least
\[
 \min\{Z_-(\theta_{-mN}\om),\ x_n\exp(S_n(q_0)-S_m(q_0))\}.
\]
The logarithm of the second entry is $\zeta n\E\log q_0+o(n)$ since $\log x_n=o(n)$. By the ergodic theorem for $\mathbf1_{\mathcal C}$ the number of indices $j$ between $\lceil(1-2\zeta)n\rceil$ and $m$ with $\theta_{-jN}\om\in\mathcal C$ is $\zeta n\Prob(\mathcal C)+o(n)$. This follows by subtracting two partial sums, even though the window moves. For large $n$ choose one such $j$. The lower bound $Z_-$ propagates to that block. At its end both coordinates exceed or equal the shifted $T$, leaving $j-1$ full blocks. Thus the minimum coordinate at zero is at least $R\exp(S_{j-1}(q_\infty))$. The upper comparison $x\mapsto Q_R\max(R,x)$ bounds the maximum coordinate by
\[
 \max(R,d e^{D_n'})\exp\Big(\max_{0\le i\le n}S_i(Q_R)\Big).
\]
Since $\E\log Q_R\ge\E\log q_\infty>0$, $n^{-1}\max_{0\le i\le n}S_i(Q_R)\to\E\log Q_R$. For the maximum this follows by writing $S_i=i\E\log Q_R+o(i)$ and separating a fixed prefix. Since $j-1\ge(1-2\zeta)n-1$, the lower and upper rates are bounded below by $(1-2\zeta)N^{-1}\E\log q_\infty$ and above by $N^{-1}\E\log Q_R$, respectively. Let $\zeta\downarrow0$, use \eqref{eq:bracket} and send $N$ to infinity. Only countably many block lengths, choices of thresholds and values of $\zeta$ were used. The events can be chosen simultaneously for all $d>0$.

For rational $d>0$ the supremum of the absolute error in \eqref{eq:actualrate} over $t\ge m$, $m\ge1$ an integer, is unchanged on restricting to rational $t$ by time continuity. Intersect the convergence events for these $d$ and squeeze each remaining amplitude between two rational ones by order preservation. This gives a measurable event on the invariant path space. For $x\ge0$ the comparison for $v$ gives $e^{-D_I}|x|_\infty\le |F_{t,s}(x)|_\infty\le e^{D_I}|x|_\infty$. Thus for any fixed shift $h$ and $t>|h|$, the logarithms of the maximum norms of $F_{h,h-t}(d\mathbf1)$ and $F_{0,h-t}(d\mathbf1)$ differ by at most $D_{[\min(0,h),\max(0,h)]}$. The latter endpoint has pullback time $t-h$. This proves invariance.
\end{proof}

\subsection{A sharp modulus criterion for one-sided Lipschitz drifts}

In this and the next subsection we impose only the hypotheses stated here. Let $g$ be continuous, nondecreasing and concave on $[0,1]$, with $g(0)=0$, $g(1)=1$. Extend it by one beyond $1$. Put
\begin{equation}\label{eq:modulus}
 \Lambda(u)=e^ug(e^{-u}),\qquad
 \mathcal I_H(g)=\int_0^1\left(\frac r{g(r)}\right)^{1-H}\frac{\dd r}{r}
 =\int_0^\infty\Lambda(u)^{H-1}\dd u .
\end{equation}
Here $\Lambda$ is nondecreasing and $\Lambda\ge1$. The Osgood condition is $\int_0^\infty\dd u/\Lambda(u)=\infty$. For rough equations with Osgood drift see \cite[Theorem~3.9]{GLN}, and for Bihari estimates with mixed noise see \cite{DES}. A one-sided inequality changes the threshold in the following class.

\begin{theorem}\label{th:nonunique}
Fix $1/2<H<1$ and let $d_0$ range over all positive integers. Consider $\dd X=A(X)\dd t+G(X)\dd B$ on $\R^{d_0}$ with scalar $B=\ep B^H$, $G\in C_c^\infty(\R^{d_0};\R^{d_0})$ and a globally one-sided Lipschitz drift of at most linear growth satisfying $|A(x)-A(y)|\le C_R g(|x-y|)$ on each ball of radius $R$.
\begin{itemize}
\item[(i)] If $\mathcal I_H(g)=\infty$, every such equation has a unique global Young solution on a single event of probability one for all initial states and $\ep\ge0$.
\item[(ii)] If $\mathcal I_H(g)<\infty$, there exist such coefficients on $V=\X=\R^4$ satisfying (A1)--(A4), (G), \eqref{S} and \eqref{T} with $\alpha=2$, but neither (U1) nor (U2). On one event of probability one, for every $\ep>0$ there is a continuum of Young variational solutions from zero, distinct on every $[0,T]$, $T>0$. The same drift is locally $\nu$-H\"older for every $0<\nu<1$.
\end{itemize}
Sharpness refers to the class over all finite dimensions. For $g_s(r)=r(1+\log(1/r)/(s+1))^s$, $0<r\le1$, $s>0$, with $g_s(0)=0$, (i) holds for $s\le 1/(1-H)$ and (ii) applies above it.
\end{theorem}

\begin{proof}
\emph{Scalar flow.}
Fix $1/2<\ka<H$. For a locally $\ka$-H\"older path the ordinary flow $\Phi_w$ of $G$ gives, starting at time $u$,
\begin{equation}\label{eq:scalarflow}
 X_t=\Phi_{B_t-B_u}(v_t),\qquad
 \dot v_t=[D\Phi_{B_t-B_u}(v_t)]^{-1}A(\Phi_{B_t-B_u}(v_t)).
\end{equation}
By \eqref{eq:yl}, every solution in Definition~\ref{def:sol} is locally $\ka$-H\"older since the drift is bounded along compact trajectory segments. The Young chain rule applied to $\Phi_{B_u-B_t}(X_t)$ cancels the noise. Conversely a $C^1$ solution $v$ yields $X,G(X)\in C^\ka$ on compact intervals, so the chain rule gives the original equation. The transformed field is continuous with at most linear growth on finite intervals, giving global existence.
If $\Lambda$ is bounded, the transformed field is locally Lipschitz. In state dimension one even an unbounded $\Lambda$ poses no problem, irrespective of \eqref{eq:modulus}. Indeed $\Phi'$ and its reciprocal are positive and bounded on compact ranges. Writing $w=v-v'$, $z=\Phi(v)-\Phi(v')$ for the same flow parameter and $M=1/\Phi'$, we have $wM(v)\Delta A=M(v)(w/z)z\Delta A\le Cw^2$ for $w\ne0$. The remaining term $w(M(v)-M(v'))A(\Phi(v'))$ is also bounded by $Cw^2$. Gronwall gives uniqueness. In higher dimensions with $\Lambda$ unbounded we use the following path property.

\smallskip\noindent
\emph{Oscillation sums.}
On $[0,T]$ for each positive integer $T$, for all sufficiently fine dyadic meshes $h$ and every run of $m$ consecutive cells $J$,
\[
 \sum_J\operatorname{osc}_J B\le C_B(mh^H+h^{H/2}).
\]
Indeed for $B^H$ the sum is the supremum of a continuous centred Gaussian process indexed by $(s_J,t_J)\in J^2$ in each cell (either orientation), summing the corresponding signed increments. Its expected supremum is $c_Hmh^H$ by scaling and stationarity. Each fixed sum has variance at most $(mh)^{2H}$, by integrating $H(2H-1)|r-s|^{2H-2}$ against two copies of a signed step function bounded by one on the run. By Borell--TIS \cite[Theorem~2.1.1]{AT} the probability of exceeding $(c_H+1)mh^H$ is at most $\exp(-m^{2-2H}/2)$. For $m\ge h^{-H/2}$ the union bound over $O_T(h^{-2})$ runs is summable over dyadic levels. Indeed the total probability at level $h$ is at most $C_T h^{-2}\exp(-h^{-H(1-H)}/2)$. Apply Borel--Cantelli and enlarge shorter runs inside $[0,T]$ to $\lceil h^{-H/2}\rceil$ cells. Their oscillation sums are then at most $C h^{H/2}$ by nonnegativity. Intersect over $T$ and with local $\ka$-H\"older regularity. This path event works for all $\ep$ and initial states. The constants may depend on them.

\smallskip\noindent
\emph{Crossing a distance scale.}
If two solutions starting together separate before $T$, let $b_n$ be the first time $|z|=e^{-n}$ for $z=X-X'$ and $a_n$ the last visit to $e^{-n-1}$ before $b_n$. For large $n$, $b_{n+1}\le a_n$ and $e^{-n-1}\le |z|\le e^{-n}$ throughout the crossing. Write $\tau_n=b_n-a_n$, $L=\Lambda(n+1)$ and take dyadic $1/(2L)<h\le1/L$. Cut $[a_n,b_n]$ at grid points. On each piece $[u,v]$ of a cell $J$, restart \eqref{eq:scalarflow} at $u$. Write $w$ for the difference of transformed paths and $\omega_J=\operatorname{osc}_J B$. For large $n$, $\omega_J\le1$ simultaneously on the mesh, and $w$ never vanishes during the crossing since the flow is injective. On a fixed ball containing both ranges and their inverse flow images for parameters of modulus at most one,
\[
 |z-w|\le C\omega_J|w|,\quad |\Delta A|\le C L|z|,\qquad
 \|M_t-I\|_{C^1}\le C\omega_J,\quad M_t=(D\Phi_{B_t-B_u})^{-1}.
\]
These follow from smooth flow dependence for $\omega_J\le1$ and $g(|z|)/|z|\le L$. For transformed states $v_1,v_2$, $\dot w-\Delta A=(M_t(v_1)-I)\Delta A+(M_t(v_1)-M_t(v_2))A(X')$. Thus
\[
 (w,\dot w)=(z,\Delta A)+(w-z,\Delta A)+(w,\dot w-\Delta A)
 \le C(1+L\omega_J)|w|^2
\]
by the one-sided bound. At the left endpoint $w(u)=z(u)$, while $|z(v)|\le(1+C\omega_J)|w(v)|$. Integrating $(\log|w|)'$ on this piece gives
\[
 \log\frac{|z(v)|}{|z(u)|}\le C(v-u)+C(1+L(v-u))\omega_J .
\]
The log ratios telescope to one, even if some are negative. Since $Lh\le1$ and at most $2+\tau_n/h$ cells meet the crossing in positive length,
\[
 1\le C\tau_n+C\sum_J\omega_J\le C_B(\tau_n h^{H-1}+h^{H/2}).
\]
As $L\to\infty$ the last error tends to zero. Thus $\tau_n\ge c_B h^{1-H}\ge c'_B\Lambda(n+1)^{H-1}$. Since $\Lambda^{H-1}$ is nonincreasing, its integral over $[n+1,n+2]$ is at most $\Lambda(n+1)^{H-1}$. The sum of the lower bounds therefore diverges by \eqref{eq:modulus}, whereas the crossing intervals have disjoint interiors and total length at most $T$. Differentiation gives concavity of $g_s$, with $\Lambda(u)=(1+u/(s+1))^s$, so the integral diverges exactly for $s(1-H)\le1$.

\smallskip\noindent
\emph{Construction for (ii).}
Davie \cite{Davie} obtained Young nonuniqueness for specially chosen controls with limited vector-field regularity. Gassiat \cite{Gassiat} used repeated gains and resets for a reflected equation with $H<1/2$. The gain $\log\cosh$ there is quadratic at zero. Such squared increments are summable here. A preliminary observation will produce a first-order gain with positive mean.

We may replace $g$ by $\min(g,g_{s_\ast})$ with $s_\ast>1/(1-H)$. The minimum is concave, its integral is still finite by comparison with the sum, and a counterexample for the smaller modulus suffices. Use $g,\Lambda$ for the resulting functions, so $\Lambda(u)\le C(1+u)^{s_\ast}$. Define
\[
 F(u)=\int_u^\infty\Lambda(v)^{H-1}\dd v,\quad w(u)=1+F(u)^{-1/2},
 \qquad \int_0^{s_n}w\Lambda^H=n\quad(n\ge0).
\]
Thus $s_0=0$. All blocks and sums over blocks start at index one unless otherwise specified. For $\gamma>0$ small put
\[
 \ell_n=\gamma/\Lambda(s_n),\quad S_n=e^{-s_n},\quad a_n=S_n^2,\quad R_n=S_n^3,\qquad
 t_n=5\sum_{j\ge n}\ell_j .
\]
Integrating $w\Lambda^H/\Lambda$ over $[s_{n-1},s_n]$ gives at least $1/\Lambda(s_n)=\ell_n/\gamma$. As $-F'=\Lambda^{H-1}$, the sum is at most $F(0)+2\sqrt{F(0)}$. Take $t_1<1/4$. Also $s_{n+1}-s_n\le\gamma^{-H}\ell_n^H/w(s_n)$. Since $s_n,w(s_n)\to\infty$, summation first gives $\sum_j\ell_j^H=\infty$, then $s_n=o(\sum_{j<n}\ell_j^H)$ by splitting off any fixed prefix.

Split $I_n=[t_{n+1},t_n]$ into five consecutive intervals $M_n,L_n,E_n,U_n,D_n$ of length $\ell_n$. Take $0\le\psi\in C_c^\infty((0,1))$ of integral one and put $\psi_K(c)=\psi((c-\inf K)/|K|)$, extended by zero. Write $x=(c,y,z)$, $z=(z_1,z_2)$, $Jz=(-z_2,z_1)$ and $e_2=(0,1)$. On $I_n$ set
\[
 a(c)=a_n\psi_{M_n}(c),\quad
 \Omega_n(c,y)=\ell_n^{-1}(\psi_{L_n}-\psi_{U_n})(c)\,
 \beta(y/(a_n\ell_n^H)),\qquad \beta(v)=\pi/4+\tfrac14\tanh v.
\]
For $r=|z|$ define $h_R(r)=(r-R)_+\wedge R$, $m_R=1-h_R^2/R^2$ and
\[
 P(c,y,z)=\Omega_n m_{R_n}(r)Jz-3|\Omega_n|h_{R_n}(r)z/r,
\]
taking zero at $z=0$. This equals $\Omega_n Jz$ for $r\le R_n$.

Let $\eta=1/8$, $K_n=\log(1/\eta)/\ell_n$ and $[v]_S=(-S)\vee(v\wedge S)$. Use
\[
 H_n(v)=K_n[v]_{S_n}\quad(n\ge2),\qquad
 H_1(v)=\ell_1\operatorname{sgn}(v)g(|v|),\qquad
 L(c,v)=\psi_{D_n}(c)H_n(v).
\]
The final pulse in chronological order extinguishes small inputs exactly. Earlier pulses leave small residuals. Extend $a,P,L$ by zero off the blocks. Take $\chi_0\in C_c^\infty(\R^4;[0,1])$ equal to one on the unit ball, and set
\begin{align*}
 A_0(x)&=(1,-L(c,y),P(c,y,z)-L(c,z_2)e_2),\\
 A(x)&=\chi_0(x)A_0(x)-(1-\chi_0(x))x,\qquad
 G(x)=\chi_0(x)(0,a(c),0,z_2).
\end{align*}

\smallskip\noindent
\emph{Verification of the coefficients.}
For fixed $c,y$, $P$ is dissipative in $z$. In the radial and tangential frame, with $R=R_n$, the symmetric derivative has diagonal $-3|\Omega_n|(h_R',h_R/r)$ and off-diagonal entry $\Omega_n r m_R'/2$. For $R<r<2R$ its determinant is
$|\Omega_n|^2(h_R/r)[9-(r/R)^3(r/R-1)]\ge0$.
Elsewhere the off-diagonal entry vanishes almost everywhere. Integration along segments proves the claim. Uniformly in $z$, the Lipschitz constant in $(c,y)$ on each block is at most
$C R_n(\ell_n^{-2}+a_n^{-1}\ell_n^{-1-H})$,
bounded since $R_n/a_n=S_n$ decays faster than every power of $\ell_n$. The damping is nondecreasing in its second variable and uniformly Lipschitz in $c$ since $\sup_{n\ge2}K_nS_n/\ell_n<\infty$ and $|H_1|\le\ell_1$. Insert the intervening zero endpoints for comparisons across blocks. All pieces tend uniformly to zero at the accumulation point. For two states, vary $z$ first in $P$ and the damped variable first in each $L$. These contributions to $(\Delta A_0,\Delta x)$ are nonpositive. The others are bounded by
$C((|\Delta c|+|\Delta y|)|\Delta z|+|\Delta c|\,|\Delta y|)\le C'|\Delta x|^2$.
Thus $A_0$ is bounded and globally one-sided Lipschitz. Multiplication by $\chi_0$ preserves this inequality with a larger constant. The rest of $A$ is Lipschitz and $A=-x$ outside a ball.

For $|\Delta z|=r\le1$, $|\Delta_zP|\le C\ell_n^{-1}\min(r,R_n)\le C'g(r)$ since $g(R_n)/R_n\ge g(S_n)/S_n=\gamma/\ell_n$ and $g(r)/r$ decreases. Likewise $K_n\min(r,2S_n)\le Cg(r)$ for $n\ge2$. Concavity controls the odd extension of $g$ by $2g$. Since $g(r)\ge r$ on $[0,1]$, this proves the local modulus, and $g(r)=O_\nu(r^\nu)$ for every $0<\nu<1$. The function $a$ is smooth since $a_n\ell_n^{-k}\to0$ for every $k$. Thus $G$ is smooth with compact support, and both $G(x)^*x$ and its derivative are bounded. Since $A=-x$ outside a ball, we obtain the stated conditions with $\varpi=\sigma=\mu=0$ and $D=0$. At a peak of $\psi_{L_n}$, for sufficiently large $n$, take $y=0$ and two distinct $z$ of norm less than $R_n$. The drift difference is perpendicular to the state difference and their norm ratio is $|\Omega_n|\to\infty$. Thus \eqref{eq:lm} gives $D\le C|\Delta z|^2$ for any admissible $D$, contradicting \eqref{eq:ud} under either uniqueness condition. The same pairs violate the local transverse bound in \cite[(4.13)]{RS}, since the entire drift difference is orthogonal to the separation.

\smallskip\noindent
\emph{Exact extinction and continuation.}
Inside the unit ball the clock runs at unit speed. On a pulse with $H_n(v)=\ell_n\operatorname{sgn}(v)g(|v|)$ starting at $u$, with $c=t$, set $w=|e^{-(B_t-B_u)}z_2(t)|$ or $w=|y(t)|$. By the product rule and $g(av)\ge\min(1,a)g(v)$ for $a,v\ge0$, until zero
\[
 -w'\ge e^{-\operatorname{osc}_{D_n}B}\ell_n\psi_{D_n}(t)g(w).
\]
Zero is absorbing by monotonicity of the square. For $0<r\le1$,
\begin{equation}\label{eq:reset9}
 J_*(r)=\int_0^r\frac{\dd v}{g(v)}
 =\int_{\log(1/r)}^\infty\frac{\dd u}{\Lambda(u)}
 \le F(\log(1/r))\longrightarrow0\quad(r\downarrow0).
\end{equation}
Thus $J_*(w(u))<e^{-\operatorname{osc}_{D_n}B}\ell_n^2$ suffices for extinction, with $J_*(0)=0$.

For any positive starting clock $c_u$, $c_t\ge e^{-(t-u)}c_u$ since $\dot c=\chi_0(1+c)-c$. Only finitely many pulse indices occur on any compact time interval. Off exact damping neighbourhoods the drift is locally Lipschitz. In those neighbourhoods $P=a=0$ and, with $D_t=\int_u^t\chi_0(X_r)\dd B_r$, both $y^2$ and $(e^{-D}z_2)^2$ are nonincreasing by the product rule. Thus zero coordinates among $y,z_2$ stay zero locally. Nonzero ones stay away from zero briefly, where concavity makes $g$ locally Lipschitz. The flow of $G$ preserves the resulting subspace locally, so \eqref{eq:scalarflow} has locally Lipschitz drift there. Restarting gives uniqueness on compact intervals. The solution depends continuously on the initial state and the driver in uniform norm at positive clocks, on the set of $\ka$-H\"older drivers. Indeed, for converging data the transformed paths are bounded and equi-Lipschitz by linear growth. Uniform convergence of the flow and its spatial derivative on the relevant compact sets permits passage in the ordinary integral equation. All subsequential limits agree by uniqueness, without a common bound on the driving H\"older seminorms. The map is causal and Borel, since the H\"older path set is Borel by testing rational increments. Extend the endpoint map by zero off this Borel set on each restricted time interval.

\smallskip\noindent
\emph{Observation and gain.}
Work provisionally with $c=t$, $\chi_0=1$, linear rotation $\Omega_nJz$ and $H_n(v)=K_nv$ for $n\ge2$. In units $u=(t-t_{n+1})/\ell_n$ define
\[
 W_n(u)=\ell_n^{-H}(B^H_{t_{n+1}+\ell_n u}-B^H_{t_{n+1}}),\qquad
 Y_n=\int_0^1\psi\,\dd W_n,\qquad
 b_n(u)=\ep\ell_n^H W_n(u).
\]
Starting at $t_N$ with $y=0$, the observation at $t_j$, $2\le j<N$, is
$y_j^N=\eta(y_{j+1}^N+\ep a_j\ell_j^H Y_j)$. For $1\le j<N$, during both rotations on $I_j$ its value divided by $a_j\ell_j^H$ is $\ep Z_j^N$, where
\[
 Z_j^N=\sum_{r=j}^{N-1}\eta^{r-j}\frac{a_r\ell_r^H}{a_j\ell_j^H}Y_r,\qquad Z_j=Z_j^\infty .
\]
The $Z_j$ exist in $L^2$ with uniformly bounded variance by the geometric weights. Pathwise, integration by parts gives $|\ell_r^H Y_r|\le C\ell_r^\ka$ and the same bound on partial observations. Since $a_r,\ell_r$ decrease, $|y|\le C_Ba_j\ell_j^\ka$ throughout $I_j$ and $|\ep(Z_j-Z_j^N)|\le C_B\eta^{N-j}\ell_j^{\ka-H}$. The pathwise series and the $L^2$ versions therefore agree simultaneously at all countably many indices. Here and below pathwise constants may depend on the fixed intensity.

Write $\Theta(u)=\int_0^u(\psi(v-1)-\psi(v-3))\dd v$ on $[0,5]$. It rises from zero to one, equals one on $[2,3]$ and decreases to zero. For angle $\theta=\Theta\beta(\ep v)$ let $P_n(v)$ be the endpoint matrix for $z$ omitting damping. For $Q_b=\operatorname{diag}(1,e^b)$ and $\mathcal R_\theta=\exp(\theta J)$ put $z=Q_{b_n}\mathcal R_\theta V$. Then
\[
 V'=\theta'\mathcal R_{-\theta}(Q_{b_n}^{-1}JQ_{b_n}-J)\mathcal R_\theta V.
\]
Since $\int|\theta'|\le C$ and $\|b_n\|_\infty\le C_B\ell_n^\ka$, one iteration of this ordinary equation has operator error $O_B(\ell_n^{2\ka})$ by Gronwall. Indeed the $L^1$ norm of the matrix in the equation for $V$ is $O_B(\ell_n^\ka)$, and the remainder after linearisation in $b_n$ has $L^1$ norm $O_B(\ell_n^{2\ka})$. Uniformly on the block the propagator differs from $\mathcal R_\theta$ by $O_B(\ell_n^\ka)$. At the endpoint $\theta=0$ and $Q$ preserves the first coordinate. The derivative $D$ of $Q_b^{-1}JQ_b$ at zero has both off-diagonal entries $-1$ and zero diagonal. Thus $(\mathcal R_{-\theta}D\mathcal R_\theta)_{11}=-\sin(2\theta)$, giving
\begin{align*}
 (P_n(v))_{11}
 &=1-\int_0^5 b_n\,\dd(\sin^2\theta)+O_B(\ell_n^{2\ka})
 =1+\ep\ell_n^H f_{n,\ep}(v)+O_B(\ell_n^{2\ka}),\\
 f_{n,\ep}(v)&=\int_0^5 q_\ep(v,u)\dd W_n(u),\qquad
 q_\ep(v,u)=\sin^2(\Theta(u)\beta(\ep v)).
\end{align*}
All bounds are uniform in $v$. The matrices depend continuously on $v$ and $P_n(v)=I+O_B(\ell_n^\ka)$ since $\theta(5)=0$. By integration by parts and bounded derivatives of $\beta$, the first-order term $\ep\ell_n^H f_{n,\ep}(v)$ is bounded by $C_B\ell_n^\ka$ and Lipschitz in $\ep v$ with that same bound on the Lipschitz constant.

\smallskip\noindent
\emph{Correlated gains.}
Put $F_{j,\ep}=f_{j,\ep}(Z_j)$, $\mu_{j,\ep}=\E F_{j,\ep}$, $C_j(u)=\E[Z_j W_j(u)]$. Using $F_{j,\ep}=-\int_0^5 W_j(u)\partial_u q_\ep(Z_j,u)\dd u$ and the Gaussian identity $\E[W_j(u)h(Z_j)]=C_j(u)\E h'(Z_j)$ yields
\[
 \mu_{j,\ep}=-\int_1^4 C_j(u)\frac{\mathrm d}{\mathrm du}
     \E[\partial_v q_\ep(Z_j,u)]\dd u.
\]
The mixed derivative is bounded for fixed $\ep$ and $\partial_v q_\ep$ vanishes at both endpoints. Integration by parts gives
\[
 \mu_{j,\ep}=\int_1^4 C_j'(u)\E[\partial_v q_\ep(Z_j,u)]\dd u,\qquad
 0<c_\ep\le\mu_{j,\ep}\le C_\ep\quad(\ep>0).
\]
Indeed $\ell_j^H Z_j$ has deterministic kernel $\phi_j=\sum_{r\ge j}\eta^{r-j}(a_r/a_j)\psi_{M_r}$ against $B^H$, by $L^2$ passage from finite sums. The kernel series also converges in the bounded variation norm since all $\psi_{M_r}$ have the same total variation and $a_r\le a_j$. Write $l=t_{j+1}$ and $d_H=H(2H-1)$. Both $Z_j$ and $W_j$ carry a factor $\ell_j^{-H}$. The covariance identity and differentiation for $1<u<4$ give
\begin{align*}
 C_j(u)&=d_H\ell_j^{-2H}\int_\R\phi_j(s)\int_l^{l+\ell_j u}|r-s|^{2H-2}\dd r\dd s,\\
 C'_j(u)&=d_H\ell_j^{1-2H}\int_\R\phi_j(s)|l+\ell_j u-s|^{2H-2}\dd s.
\end{align*}
The support lies to the left of $l+\ell_j\sup\operatorname{supp}\psi<l+\ell_j$. Thus differentiation on $[1,4]$ and integration by parts above are justified for each $j$. Each term is nonnegative. Substituting $s=l+\ell_j v$ in the current block cancels the powers of $\ell_j$ and gives
\[
 C'_j(u)\ge d_H\int_0^1\psi(v)|u-v|^{2H-2}\dd v\ge d_H4^{2H-2},\qquad 2\le u\le3 .
\] Also $\partial_v q_\ep=\ep\Theta\beta'(\ep v)\sin(2\Theta\beta(\ep v))\ge0$. Choose $A_*>0$ with $\inf_j\Prob(|Z_j|\le A_*)\ge1/2$. On $|v|\le A_*$ and $2\le u\le3$, $\Theta=1$ and the derivative has positive minimum $m_{\ep,*}$ for each fixed $\ep>0$. Hence one may take $c_\ep=d_H4^{2H-2}m_{\ep,*}/2$, with no uniformity required as $\ep\downarrow0$. The upper bound follows from the common law of $W_j$ and boundedness of $\partial_u q_\ep$.

For a finitely supported sequence $0\le\lambda_j\le1$ put
\[
 M=\sum_j\lambda_j\ell_j,\quad k_j=\sum_{r\ge j}\eta^{r-j}\mathbf1_{I_r},\quad K=\sum_j\lambda_j k_j .
\]
The kernels for $\ell_j^H(Z_j,W_j(u))$ are $\phi_j$ and $\mathbf1_{[t_{j+1},t_{j+1}+\ell_j u]}$, bounded by $Ck_j$ a.e. Cross covariances of these scaled pairs at $i,j$ are bounded by $C\iint k_i(r)k_j(s)|r-s|^{2H-2}\dd r\dd s$. For the unscaled pairs $U,V$ interpolate their cross covariance $D$ by $\tau D$, keeping both marginals fixed. Then
\[
 \operatorname{Cov}(f(U),h(V))=\int_0^1\sum_{a,b}D_{ab}
   \E_\tau[\partial_a f(U)\partial_b h(V)]\dd\tau .
\]
Indeed $\partial_\tau p_\tau=\sum D_{ab}\partial_{U_a}\partial_{V_b}p_\tau$ for the joint density. The interpolated covariance is a convex combination of the block diagonal and joint covariances. Add $\delta I$ to both before interpolating, integrate by parts twice, and let $\delta\downarrow0$. Uniform Gaussian moments justify the limit, including coincident indices and zero increments. The functions $f(v,x)=-x\partial_u q_\ep(v,u)$ and their gradients, even after one intensity derivative, grow at most quadratically uniformly on $[0,L]$ in $\ep$ and $[0,5]$ in $u$. For $X_j(\ep)=\ell_j^H(F_{j,\ep}-\mu_{j,\ep})$, apply the identity to the integrands or their intensity derivatives and integrate over both time variables. By Cauchy--Schwarz and the uniform marginal moments, for $a=0,1$,
\[
 \big|\E[\partial_\ep^a X_i(\ep)\partial_\ep^a X_j(\ep)]\big|
 \le C_L\iint k_i(r)k_j(s)|r-s|^{2H-2}\dd r\dd s .
\]
Here the factors $\ell_i^H\ell_j^H$ restore the scaled covariance. Consequently, for $S=\sum\lambda_j X_j$,
\[
 \E\|S\|_{C[0,L]}^2
 \le C_L\iint K(r)K(s)|r-s|^{2H-2}\dd r\dd s\le C_L M^{2H}.
\]
For the first inequality use $\|S\|_\infty^2\le2|S(0)|^2+2L\int_0^L|S'(v)|^2\dd v$. Since $\ell_j$ decreases, $\|K\|_\infty\le(1-\eta)^{-1}$ a.e. and $\|K\|_1\le5M/(1-\eta)$. Splitting at $|r-s|=M>0$ bounds the integral by $C(\|K\|_1\|K\|_\infty M^{2H-1}+\|K\|_1^2 M^{2H-2})$.

For each $L\in\N$ the $X_j$ are measurable as $C[0,L]$-valued variables by pathwise continuity and measurability at rational arguments. Interpolate the values $\sum_{j<n}X_j$ linearly at $t_n$. For $0<s<t\le t_1$ the increment uses only finitely many weights $\lambda_j=|[s,t]\cap I_j|/(5\ell_j)$ with a common minus sign. Thus $M=(t-s)/5$ and the second moment in $C[0,L]$ is bounded by $C_L|t-s|^{2H}$. Extend to zero by completeness in $L^2(\Prob;C[0,L])$. Since $2H>1$, Kolmogorov continuity in the separable space $C[0,L]$ gives a continuous modification agreeing at all countably many $t_n$ almost surely. Equality at a node is equality in $C[0,L]$, so the countable intersection over $n,L$ and with local $\ka$-H\"older regularity involves no exceptional sets indexed by real intensities. Continuity at zero on this event gives
\begin{equation}\label{eq:centred}
 \sum_{j\ge1}\ell_j^H(F_{j,\ep}-\mu_{j,\ep})
 \quad\text{converges locally uniformly for $\ep\ge0$.}
\end{equation}

\smallskip\noindent
\emph{The matrix product from deterministic states.}
Fix such a path and $\ep>0$. Let
\[
 d_j=\ep\mu_{j,\ep}\ell_j^H,\qquad D_k^0=\sum_{j<k}d_j,\qquad
 x_N^\vartheta=(t_N,0,\vartheta e^{-D_N^0},0),\quad 0\le\vartheta\le1 .
\]
Denote by $U^{N,\vartheta}$ the true solution from $x_N^\vartheta$ at $t_N$. For $2\le j<N$ in the auxiliary system let $P_j^N=P_j(Z_j^N)$, $m_j^N=(P_j^N)_{11}$. The damping commutes with the diagonal noise on $D_j$, so $z_j^N=\operatorname{diag}(1,\eta)P_j^Nz_{j+1}^N$ at $t_j$. Choose $j_0(B,\ep)\ge2$ so $m_j^N\ge1/2$ for $N>j\ge j_0$, increasing it as needed. As $m_j^N-1=O_B(\ell_j^\ka)$, replacing $\log m_j^N$ by $m_j^N-1$ costs $O_B(\ell_j^{2\ka})$. Replacing $\ep Z_j^N$ by $\ep Z_j$ in the first-order term costs at most $C_B\ell_j^\ka\eta^{N-j}\ell_j^{\ka-H}$. Hence
\[
 e_j^N:=\log m_j^N-d_j=\ep X_j(\ep)+
 O_B(\ell_j^{2\ka}+\eta^{N-j}\ell_j^{2\ka-H}) .
\]
The first remainder has a summable bound since $2\ka>1$. The second uses the terminal weight. Indeed
$\sum_{j=k}^{N-1}\eta^{N-j}\ell_j^{2\ka-H}\le\ell_k^{2\ka-H}\eta/(1-\eta)=o(1)$
uniformly in $N\ge k$, since $2\ka-H>0$. Thus $\sum_{j=k}^{N-1}e_j^N$ vanishes uniformly in $N\ge k$ as $k\to\infty$ by \eqref{eq:centred}, and converges for fixed large $k$ as $N\to\infty$ by convergence of each finite prefix and this tail bound.

For $j_0\le k\le l\le N$ set $W_{k,l}^N=V_k^N\cdots V_{l-1}^N$ (empty product $I$), where
\[
 V_j^N=(m_j^N)^{-1}\operatorname{diag}(1,\eta)P_j^N
 =\begin{pmatrix}1&b\\ c&d\end{pmatrix},\qquad |b|+|c|\le C_B\ell_j^\ka,\quad |d|\le1/2.
\]
Expanding $|V_j^N(u,v)|^2$ and bounding $2|(b+cd)uv|$ by $v^2/4+C_B\ell_j^{2\ka}u^2$ gives $\|V_j^N\|^2\le1+C_B\ell_j^{2\ka}$ for large $j$. Thus $\|W_{k,l}^N\|\le\exp(C_B\sum_{j\ge k}\ell_j^{2\ka})$ uniformly in the terminal index. With $e_1=(1,0)$,
\begin{equation}\label{eq:past}
 z_k^N=\vartheta\exp\Big(-D_k^0+\sum_{j=k}^{N-1} e_j^N\Big)W_{k,N}^N e_1 .
\end{equation}
Write $(u_j,v_j)=W_{j,N}^N e_1$. Since $v_N=0$ and $|v_j|\le C_B\ell_j^\ka+|v_{j+1}|/2$, we have $|v_j|\le C_B\sum_{i=j}^{N-1}2^{j-i}\ell_i^\ka\le 2C_B\ell_j^\ka$. Then $|u_j-u_{j+1}|\le C_B\ell_j^\ka|v_{j+1}|\le C'_B\ell_j^{2\ka}$. Consequently,
\[
 |W_{k,N}^Ne_1-W_{k,l}^Ne_1|
 \le C_B|W_{l,N}^Ne_1-e_1|
 \le C_B\Big(\ell_l^\ka+\sum_{j\ge l}\ell_j^{2\ka}\Big).
\]
For fixed $k,l$ the prefix converges since $Z_j^N\to Z_j$. For terminal indices $N,M\ge l$, the limsup of the first-column difference as $N,M\to\infty$ is at most twice the right-hand side. Letting $l\to\infty$ proves convergence in \eqref{eq:past}. Taking $l=k$ gives $W_{k,N}^Ne_1=e_1+o(1)$ uniformly in $N\ge k$ as $k\to\infty$. In fact the second column tends to zero at fixed $k$. For $D=\operatorname{diag}(1,\eta)$, telescoping around $D$ gives
\[
 |W_{k,N}^N e_2|\le\eta^{N-k}+\sum_{j=k}^{N-1}
 \|W_{k,j}^N\|\,\|V_j^N-D\|\eta^{N-1-j}
 \le\eta^{N-k}+C_B\sum_{j=k}^{N-1}\ell_j^\ka\eta^{N-1-j}\to0
\]
by geometric domination after reindexing from the right.

All bounds so far concern auxiliary trajectories. As $\inf_j\mu_{j,\ep}>0$, we have $s_j=o(D_j^0)$. The within-block propagators are bounded since the diagonal damping factor is contractive. Thus, uniformly for $N>j$ and every label, on $I_j$,
\[
 |z|/R_j\le C_B\exp(3s_j-D_{j+1}^0)\to0,\qquad |y|/S_j\le C_B S_j\ell_j^\ka\to0 .
\]
Choose $k_0(B,\ep)$ so that $|z|<R_j$, $|z_2|,|y|<S_j$ and $|x|<1$ for all $j\ge k_0$. These paths solve the original equation on $[t_N,t_{k_0}]$ and hence equal $U^{N,\vartheta}$ there by positive-clock uniqueness.

\smallskip\noindent
\emph{Passage to zero.}
For fixed $k\ge k_0$, $y_k^N=\eta\ep a_k\ell_k^H Z_k^N\to\eta\ep a_k\ell_k^H Z_k$. Thus the states converge at $t_k$ with clock $t_k>0$. Continuous dependence gives a unique limit $X^{\ep,\vartheta}$ on compact subintervals of $(0,\infty)$. The limits for different $k$ agree on overlaps by uniqueness at positive clocks. Extend $U^{N,\vartheta}$ by zero before $t_N$ for the convergence argument only. The within-block bounds show that on $[0,t_k]$ their norms for $N\ge k$ are bounded by $C_B(t_k+a_k\ell_k^\ka+R_k)$ for large $k$. Thus convergence is uniform on compact intervals including zero, with continuous limit starting at zero.

To check the equation at zero write $X=X^{\ep,\vartheta}$ and $v_t=\Phi_{B_0-B_t}(X_t)$. By the flow property and the Young chain rule, on every $[a,T]$, $a>0$, we have
\[
 v_t-v_a=\int_a^t [D\Phi_{B_r-B_0}(v_r)]^{-1}A(X_r)\dd r .
\]
The integrand extends continuously to zero and $v_a\to0$. Letting $a\downarrow0$ gives the ordinary equation on $[0,T]$. By \eqref{eq:scalarflow}, $X$ is a $\ka$-H\"older Young solution from zero. This argument requires no uniform variation estimate for the zero extensions. Finally \eqref{eq:past} and its uniform tail estimates yield
\begin{equation}\label{eq:readout}
 \lim_{k\to\infty} e^{D_k^0} z^{\ep,\vartheta}(t_k)=\vartheta e_1 .
\end{equation}
This separates every pair of labels on every initial interval and proves (ii).
\end{proof}

\begin{remark}[Power scales for $g_s$]\label{rem:allreset}
If $s>1/(1-H)$, choose $1<p<(H+1/s)^{-1}$ and $p/s<b<d<1-pH$. One may use $\ell_j=\gamma j^{-p}$, $S_j=e^{-j^b/2}$, $a_j=S_j^2$, $R_j=e^{-j^d}$, $\eta_j=(j+1)^{-6}$ and $K_j=-\log(\eta_j)/\ell_j$. Indeed $K_j\lesssim g_s(S_j)/S_j$, $R_j/a_j$ decays faster than every power of $\ell_j$, and $j^d=o(\sum_{i<j}\ell_i^H)$. Replace $\eta^{r-j}$ by $\prod_{i=j}^{r-1}\eta_i\le8^{j-r}$ throughout, including in the gains and normalisation. For the second column telescope against $D_j^*=\operatorname{diag}(1,\eta_j)$ at step $j$. Then $\|V_j^N-D_j^*\|\le C_B\ell_j^\ka$ and the right tail contributes $\prod_{i=j+1}^{N-1}\eta_i\le8^{j+1-N}$.

The following alternative requires the additional inequality $b(s-1)>2p$, which is not used for clipped damping. Under this restriction one may instead use $H_j(v)=\ell_j\operatorname{sgn}(v)g_s(|v|)$ on every block. First set $\eta_j=0$ only in the formal endpoint recursion and recompute the gains with $Z_j=Y_j$. The first-column estimates give incoming $|z|=o(R_j)$ uniformly in $N>j$. Starting at $j=N-1$, suppose $y=z_2=0$ at entry to $I_j$. Before damping the inputs stay in the linear regime and enter $D_j$ with moduli at most $C_B(R_j+a_j\ell_j^\ka)$. Since $J_*(r)=\frac{s+1}{s-1}(1+\log(1/r)/(s+1))^{1-s}$, their extinction costs are $O_B(j^{-b(s-1)})=o(\ell_j^2)$. The transformed magnitudes decrease and \eqref{eq:reset9} gives exact extinction. Descending induction verifies the recursion down to one fixed large index.
\end{remark}

\begin{remark}\label{rem:embed}
The example embeds into a parabolic equation. On $L^2(0,\pi)$ identify the first four normalised Dirichlet modes with $\R^4$, use $A,G$ on that span and the Dirichlet Laplacian with zero noise on its orthogonal complement. For $V=H^1_0(0,\pi)$ the splitting is orthogonal in both norms. Equivalence on the first four modes and the energy contribution $-\|u^\perp\|^2$ on the complement give (A1)--(A4), (G), \eqref{S} and \eqref{T}. All the solutions above extend by zero in the complement.

For $H>3/4$ and $\ep>0$ choose $3/4<\ka<H$. We check the uniqueness question after Theorem~2.19 of \cite{BW} in both realisations. Use $L^2$ on four points with counting measure or on $(0,\pi)$. Write $\Pi$ for the first four modes (the identity in the first case). With the gradient norm in the parabolic case, $\|\Pi u\|^2\le16|\Pi u|^2$. The finite-dimensional drift is continuous, equals $-x$ outside a ball and has a global one-sided Lipschitz constant $L\ge0$. For the extended drift $\bar A$, orthogonality gives
\[
 \du{\bar A(u)}u\le C-|\Pi u|^2-\|(1-\Pi)u\|^2
 \le C-\tfrac1{16}\|u\|^2,\qquad
 \|\bar A(u)\|_*\le C(1+\|u\|).
\]
Consequently Assumptions~2.1 and 2.2 there hold with $\alpha=2$, $h=2L$, $\eta=0$ in (H2) and constant time bounds in (H3)--(H4). For Definition~2.16 use $E=\{a\mathbf1:a\in\R\}$ with $\|a\mathbf1\|_E=|a|$. Multiplication by $a\mathbf1$ has norm $|a|$. Thus $X=B\mathbf1$, $B=\ep B^H$, and $\sigma=G$ extended by projection and inclusion satisfy Assumption~2.18. The constructed paths have only four modes and belong to $C^\ka([0,T];\X)\cap L^2(0,T;V)$, hence also to $B^{1/2}_{2,\infty}(0,T;\X)$.

Take $q=4$, $\gamma=\ka$ in Lemma~6.1 of \cite{BW}, so $\ka+1/4>1$. The local approximation is the average of $G(u)$ times the increment of $B$. Let $S_\pi(s,t)$ sum these terms over the affine image in $[s,t]$ of a partition $\pi$ of $[0,1]$. Write $J_t=\int_0^tG(u_r)\dd B_r$ in the Young sense and $R_\pi(s,t)=S_\pi(s,t)-(J_t-J_s)$. On a piece of length $h$, replacing the average by the left value costs $O(h^{2\ka})$ after multiplication, as does the Young remainder. Therefore
\[
 |R_\pi(s,t)|\le C_T|t-s|^{2\ka}|\pi|^{2\ka-1},\qquad
 \sup_{0<h\le\tau}\|R_\pi(\cdot,\cdot+h)\|_{L^4(0,T-h;\X)}
 \le C_T\tau^{2\ka}|\pi|^{2\ka-1}.
\]
Dividing by $\tau^{\ka+1/4}$ and taking the supremum gives convergence to zero in $\mathbb B^{\ka+1/4}_{4,\infty}$, the norm in \cite[Lemma~3.1, (3.3)]{BW} with $p_1=\infty$, $p_2=4$. Thus the increments agree almost everywhere and, by continuity, everywhere. The primitives start at zero. Pairing with every test vector in $V$ gives precisely (2.2) in Definition~2.7 there, with $+\int_0^t\bar A(u_r)\dd r$ on the right. This is the sign in the defining integral identity. Hence there are distinct weak solutions in that sense. No converse identification of solution classes is needed.
\end{remark}

\subsection{Adapted solutions and continuity in the initial state}

\begin{corollary}\label{cor:adapt}
For the example of Theorem~\ref{th:nonunique}(ii) the solutions $X^{\ep,\vartheta}$ from zero may be chosen adapted to $\mathcal F_t=\sigma(B^H_s:0\le s\le t)\vee\mathcal N$, where $\mathcal N$ consists of all subsets of ambient null sets, with \eqref{eq:readout} holding on one event of probability one for all $\ep>0$ and $\vartheta\in[0,1]$. For fixed $\ep>0$ their laws on $C([0,T];\R^4)$ are mutually singular for distinct labels for every $T>0$.
\end{corollary}
\begin{proof}
The approximations start from deterministic states at deterministic times and use only the restricted noise by \eqref{eq:scalarflow} and positive-clock uniqueness. For $t<t_N$ use the deterministic value zero. For $t\ge t_N$ the endpoint is a Borel function of the increments on $[t_N,t]$. Thus each approximation is adapted. Take limits at each time, assigning zero where convergence fails. On the common exceptional null set take the zero path under the augmented filtration. No random starting index is needed in this definition. For fixed intensity all $D_k^0$ are deterministic. On $C([0,T];\R^4)$ the limit of $e^{D_k^0}z_1(t_k)$ using $t_k\le T$ is Borel (assign $-1$ if undefined), as a pointwise limit of rescaled continuous evaluations on their Borel Cauchy set. Its level sets separate the laws.
\end{proof}

Recovery of a label is already implicit in the reflected construction in \cite{Gassiat}. In the notation of that product argument, $\log\cosh\delta=\delta^2/2+O(\delta^4)$, the centred square series converges and the fourth powers are summable. Thus the factor $\exp(\E S_{k-1}/2)$ recovers the label from the second coordinate at $t_k$ in the limit. Moreover, in that reflected example the positive branch keeps $y>x\ge0$ at positive times since $y^2-x^2$ is preserved between projections and each projection only reduces $x$ \cite[Remark~3.4 and Section~3.2]{Gassiat}. In general path-law singularity alone gives no such marginal conclusion.

\begin{corollary}\label{cor:nosel}
Consider the example in the proof of Theorem~\ref{th:nonunique}(ii) with clipped linear damping for $j\ge2$. For each fixed $\ep>0$,
\begin{equation}\label{eq:separation}
 \Prob\{z_1^{\ep,1}(t)>0\text{ for all }t>0\}>0,\qquad z^{\ep,0}\equiv0\quad\text{a.s.}
\end{equation}
The time-$t$ laws for labels zero and one have total variation distance bounded away from zero uniformly in $t>0$. For $0<t\le t_1-\ell_1$ the laws for label zero and any positive label are mutually singular. At each $t>0$ no selection of the marginal laws from deterministic initial states is weakly continuous at zero. In particular there is no solution cocycle continuous in the state variable.
\end{corollary}
\begin{proof}
The zero label keeps $z=0$. For positive labels, $z(t_k)\ne0$ eventually by \eqref{eq:readout}. On $[t_k,t_1-\ell_1]$ we have $0<c(t)\le t$ since $c(t_k)=t_k$ for large $k$ and $-c\le\dot c\le1$. Thus only finitely many indices occur and the final damping is absent. With $D_t=\int_{t_k}^t\chi_0(X_r)\dd B_r$ the vector $v=(z_1,e^{-D}z_2)$ satisfies $|\dot v|\le C_{k,B}|v|$ by the product rule, $|P|\le C_k|z|$ and $|H_j(z_2)|\le K_j|z_2|$. Thus $|v(t)|\ge |v(t_k)|e^{-C_{k,B}(t-t_k)}$. The set $\{z\ne0\}$ separates the indicated laws.

For label one, \eqref{eq:readout} and the within-block rotation estimate imply $z_1(t)>0$ for all sufficiently small $t>0$ almost surely. Indeed on $I_j$ the angle lies in $[0,\pi/4+1/4]$, the incoming ratio $z_2/z_1$ tends to zero and the relative propagator error is $O_B(\ell_j^\ka)$ before damping. More precisely, up to damping the first coordinate divided by its incoming value is at least $\cos(\pi/4+1/4)-|z_2(t_{j+1})/z_1(t_{j+1})|-O_B(\ell_j^\ka)$. During damping $z_1$ is constant.

Choose $\rho>0$ with $J_*(\rho)<e^{-2}\ell_1^2$ and $\rho<1/8$. For some deterministic $n\ge2$ with $R_n<\rho$ and some $a>0$, the following conditions define an event $\Gamma\in\mathcal F_{t_n}$ of positive probability.
\[
 \begin{gathered}z_1(t)>0\quad(0<t\le t_n),\qquad c(t_n)=t_n,\\
 |y(t_n)|\le\rho/2,\quad a\le z_1(t_n)\le R_n/2,\quad
 |z_2(t_n)|\le z_1(t_n)/8 .\end{gathered}
\]
Indeed with $z_1(t_n)>0$ in place of the lower bound these conditions hold eventually almost surely. Take the countable union over $a=1/m$. Positivity up to $t_n$ is measurable there by testing minima on $[t_k,t_n]$, $k>n$.

From the compact set of states satisfying these endpoint bounds, first take constant noise on $[t_n,t_1]$. On each remaining block the observation is constant through both rotations, which cancel. Damping can only decrease $|y|$ and $|z_2|$. The initial radius is at most $\sqrt{65}R_n/16<R_n$. Hence all radii stay below $R_j$ for $j<n$ and the unit cutoff is inactive. During either rotation $z_1$ is bounded below by $a(\cos(\pi/4+1/4)-1/8)>0$. At entry to $D_1$, $|y|,|z_2|\le\rho/2$. All these paths stay strictly inside $|x|<3/4$ since $t_1<1/4$ and $\rho<1/8$. Compactness of the initial set and uniform-topology continuity at positive clocks give a deterministic $\delta\in(0,1)$ such that for
$\sup_{t_n\le t\le t_1}|B_t-B_{t_n}|<\delta$
the path stays in $|x|<3/4$ with $z_1>0$ through $t_1$, and both entry values have modulus less than $\rho$. Thus $c=t$ there, so entry to $D_1$ is at the same deterministic time $t_1-\ell_1$ for every such path. Now \eqref{eq:reset9} gives $y(t_1)=z_2(t_1)=0$ since the oscillation is at most two.

Write $E_\delta$ for this uniform ball of increments. Apply \cite[Proposition~4.2]{GRS} to $\exp(\ep B^H)$ with zero deterministic trend. Taking logarithms and subtracting the starting value gives positive conditional probability of $E_\delta$ in the augmented right-continuous natural filtration. Conditioning down to $\mathcal F_{t_n}$ preserves strict positivity by the tower property, since a strictly positive variable has positive integral on every set of positive probability. Local $\ka$-H\"older regularity holds with conditional probability one. Thus
\[
 \Prob(\Gamma\cap E_\delta)=\E[\mathbf1_\Gamma\Prob(E_\delta\mid\mathcal F_{t_n})]>0 .
\]
After $t_1$ the continuation with $c\ge t_1$, $y=z_2=0$ has zero noise and $\dot z_1=-(1-\chi_0)z_1$. It cannot cross $c=t_1$ downwards since $|z_1|\le3/4$ and $\dot c=1$ there. Positive-clock uniqueness identifies this continuation whatever the future noise. This proves \eqref{eq:separation}. Testing $\{z_1>0\}$ bounds $\sup_E|\nu_t^1(E)-\nu_t^0(E)|$ from below by the probability in \eqref{eq:separation}, where $\nu_t^i$ denotes the time-$t$ law for label $i$.

Finally $x_N^\vartheta\to0$ for both labels. On every $[0,T]$,
$U^{N,\vartheta}_{t_N+\cdot}\to X^{\ep,\vartheta}$ uniformly almost surely by uniform convergence on $[0,T+1]$ and uniform continuity of the limit. Autonomy, stationary increments and positive-clock uniqueness identify the law on the left with that of any solution started at time zero from $x_N^\vartheta$. Indeed the shifted input $B_{t_N+\cdot}-B_{t_N}$ has the prescribed law and the positive-clock solution is a deterministic Borel function of that input. No conditioning on $\Gamma$ is involved in this identification. For any selection $\nu_t(x)$ and $f(x)=\min(1,(z_1)^+)$, bounded convergence now yields
\[
 \lim_{N\to\infty}\int f\,\dd\nu_t(x_N^0)=0,\qquad
 \lim_{N\to\infty}\int f\,\dd\nu_t(x_N^1)=\E f(X^{\ep,1}_t)>0 .
\]
The gap has a positive minimum on each compact subinterval of $(0,\infty)$ by continuity. Weak continuity at zero would force equality. An almost surely continuous solution map would imply such weak continuity by bounded convergence.
\end{proof}

\begin{remark}[Separation at all times]\label{rem:fullsep}
In Corollary~\ref{cor:nosel} change only the last damping term in the $z_2$ equation to use
\[
 \widetilde H_1(z_1,z_2)=\ell_1\operatorname{sgn}(z_2)\min\{g(|z_2|),|z_1|\}.
\]
Keep $H_1(y)$ unchanged. We retain \eqref{eq:separation}. Moreover, for this modified equation the marginal laws for label zero and any positive label are mutually singular at every $t>0$. Indeed the new term is nondecreasing in $z_2$ and Lipschitz in $z_1$, preserving the one-sided bound and modulus. The construction near time zero and \eqref{eq:readout} are unchanged since only $D_1$ is affected. At positive clocks the same local argument applies. Zero damped coordinates stay zero, and the minimum is locally Lipschitz away from $z_2=0$. Since $|\widetilde H_1|\le\ell_1|z|$, on every $[t_k,T]$ with $k$ large the transformed vector $v$ satisfies $(|v|^2)'\ge-2C_{k,T,B}|v|^2$. By \eqref{eq:readout} no positive label can hit $z=0$. The set $\{z\ne0\}$ separates the laws, giving total variation distance one.

For \eqref{eq:separation} take $0<\xi,\rho<1/8$ with $J_*(\rho)+2\xi<e^{-2}\ell_1^2$. Choose $n,a$ afresh in $\Gamma$ with $|z_2|\le\xi z_1$ using \eqref{eq:readout}. Constant noise preserves this inequality at block endpoints. By compactness shrink the tube so that at entry to $D_1$, $q=z_1\ge a/2$ and $r=|z_2|<\min(\rho,2\xi q)$. The value $q$ is constant during the pulse since $P=0$ there and the path stays inside the unit ball. The transformed estimate applies to the concave function $g\wedge q$, and
$\int_0^r\dd v/(g(v)\wedge q)\le J_*(r)+r/q<e^{-2}\ell_1^2$.
Both inputs are therefore extinguished on this event, and the same continuation proves \eqref{eq:separation}.
\end{remark}

\begin{remark}
For the parabolic embedding of Remark~\ref{rem:embed}, any selection restricted to initial data in the four-mode subspace and projected onto it would be a selection for the example. The orthogonal component solves the homogeneous heat equation from zero. Projection is continuous, so the same obstruction holds. A deterministic example without a Feller selection, $\dot x=\operatorname{sgn}(x)\sqrt{|x|}$, appears in \cite[Section~6.2]{KS}. Its drift violates the one-sided bound. In a preprint on three-dimensional stochastic fluid equations, Goel \cite[Theorem~1.1]{Goel} reports singular path laws at a limiting datum and a separation along two sequences of smooth initial data for each sufficiently small $t>0$, with a test function that may depend on $t$. Our conclusion requires no Markov property and leaves open discontinuous selections and multivalued dynamics.
\end{remark}

\section{Applications}\label{sec:examples}

We take $1/2<H<1$ and any fixed intensity $\ep\ge0$. In each application we specify conditions for a unique global solution and a unique tempered pullback attractor. In the presence of time-dependent forcing we use the time parameter in the base space as in Section~\ref{sec:rds}. For the Cahn--Hilliard equation we distinguish the hypotheses for well-posedness from those for attraction. For a time-dependent external force we assume a Borel representative $f:\R\to V^*$ with $\sup_t\|f(t)\|_*<\infty$. A time-independent force gives an autonomous example.

\subsection{The two-dimensional Navier--Stokes equations}\label{sec:navier}

On a bounded smooth domain $\mathcal O\subset\R^2$, let $\X,V$ be the closures of the divergence-free test vector fields in $L^2$ and $H_0^1$, respectively. Use $\|u\|=\|\nabla u\|_{L^2}$. With viscosity $\nu>0$ and $b_0(u,v,w)=\int_{\mathcal O}(u\cdot\nabla)v\cdot w\dd x$, set
\[
 \du{A(t,u)}w=-\nu(\nabla u,\nabla w)_{L^2}-b_0(u,u,w)+\du{f(t)}w .
\]
By integration by parts $b_0(u,v,w)=-b_0(u,w,v)$. The two-dimensional inequality $\|u\|_{L^4}^2\le C|u|\|u\|$ gives
\[
 2\du{A(t,u)}u\le-\nu\|u\|^2+C_\nu\|f(t)\|_*^2,\qquad
 \|A(t,u)\|_*\le \nu\|u\|+C|u|\|u\|+\|f(t)\|_* .
\]
Splitting the negative term and using Poincar\'e's inequality gives \eqref{eq:co}. Take $\alpha=2$, $\varpi=2$. Hemicontinuity follows from trilinearity. Writing $z=u-v$, we obtain
\[
 2\du{\Delta A_t}z=-2\nu\|z\|^2-2b_0(z,v,z)
 \le-\nu\|z\|^2+C_\nu\|v\|^2|z|^2 .
\]
For the additional drift estimate, move the derivative to a test function $w$ with $\|w\|\le1$. Then
\[
 |b_0(u,u,w)-b_0(v,v,w)|
 \le C(\|u\|_{L^4}+\|v\|_{L^4})\|z\|_{L^4}.
\]
Squaring on an $\X$-ball bounds the right-hand side squared by
$C_R(\|u\|+\|v\|)|z|\|z\|$. Consequently
\[
 \|\Delta A_t\|_*^2\le C_{\nu,R}\big(\|z\|^2+(\|u\|^2+\|v\|^2)|z|^2\big),
\]
as required in (U1) with $w=1$, $D=\nu\|z\|^2$.

For bounded linear operators $T_k:\X\to\X$ on the solenoidal space, take
\begin{equation}\label{eq:saturated}
 G_k(u)=\frac{T_k u}{\sqrt{1+|u|^2}},\qquad 1\le k\le m .
\end{equation}
Each column is bounded by $\|T_k\|$ and has bounded second derivative on balls. Differentiation gives
\[
 DG_k(u)h=\frac{T_kh}{\sqrt{1+|u|^2}}-
              \frac{(u,h)T_ku}{(1+|u|^2)^{3/2}},\qquad
 \|DG_k(u)\|\le\frac{2\|T_k\|}{\sqrt{1+|u|^2}} .
\]
Hence $G$ is globally Lipschitz and $C^{1,1}_{\loc}$. For $F_k(u)=(G_k(u),u)$ we have
$\|DF_k(u)\|\le |G_k(u)|+|u|\|DG_k(u)\|\le3\|T_k\|$.
Thus (G) holds with $\sigma=\mu=0$. Since $a=3/2$, we get $\delta=1+\theta/2<2$ in \eqref{S}. Theorems~\ref{th:exist}, \ref{th:uniq} and \ref{th:att}(i) give the asserted conclusions. In particular $T_k$ may be the identity or may mix infinitely many modes. No regularisation from $\X$ to $V$ is required.

\subsection{The degenerate \texorpdfstring{$p$}{p}-Laplace equation}\label{sec:pl}

Let $\mathcal O\subset\R^d$ be a bounded smooth domain, $\X=L^2(\mathcal O)$ and $V=W^{1,p}_0(\mathcal O)$, $p>2$, with $\|u\|=\|\nabla u\|_{L^p}$. The embedding into $\X$ is compact. Consider
\begin{equation}\label{eq:pl}
 A(t,u)=\operatorname{div}(|\nabla u|^{p-2}\nabla u)+P(u)+f(t),
\end{equation}
where $P:\X\to\X$ is globally Lipschitz and $f:\R\to V^*$ is bounded and Borel measurable. Put $W=|\nabla u|+|\nabla v|$. The map $T(\xi)=|\xi|^{p-2}\xi$ satisfies
\begin{align*}
 (T(\xi)-T(\eta))\cdot(\xi-\eta)
 &\ge c_p(|\xi|+|\eta|)^{p-2}|\xi-\eta|^2,\\
 |T(\xi)-T(\eta)|&\le C_p(|\xi|+|\eta|)^{p-2}|\xi-\eta|.
\end{align*}
To see this, integrate $DT$ along the segment joining $\xi$ and $\eta$. Its eigenvalues at $\zeta$ lie between $|\zeta|^{p-2}$ and $(p-1)|\zeta|^{p-2}$. If $|\xi|\ge|\eta|$, then $|(1-s)\xi+s\eta|\ge|\xi|/2$ for $0\le s\le1/4$. Integrating over this interval gives the lower bound. The upper bound follows from $|\zeta|\le|\xi|+|\eta|$ on the entire segment. Hence \eqref{eq:lm} holds with constant $L$ and
\[
 D(t,u,v)=c_p\int_{\mathcal O}W^{p-2}|\nabla(u-v)|^2\dd x .
\]
Hemicontinuity follows by dominated convergence along lines. H\"older's inequality and the linear growth of $P$ give
\[
 \|A(t,u)\|_*\le C(1+\|u\|^{p-1}),\qquad
 2\du{A(t,u)}u\le -2\|u\|^p+C(1+|u|^2+\|u\|).
\]
Since $|u|\le c_e\|u\|$ and $p>2$, the second bound implies \eqref{eq:co} by absorption. Thus $\alpha=p$ and $\varpi=0$.

Here the weight is a function of the spatial point. For $\|w\|\le1$ the difference in the principal part paired with $w$ has absolute value at most
\begin{align*}
 C_p\int_{\mathcal O}W^{p-2}|\nabla(u-v)|\,|\nabla w|\dd x
 &\le C_p\sqrt{D(t,u,v)}
   \left(\int_{\mathcal O}W^{p-2}|\nabla w|^2\dd x\right)^{1/2}\\
 &\le C_p\sqrt{D(t,u,v)}\,\|W\|_{L^p}^{(p-2)/2}.
\end{align*}
Since $\|W\|_{L^p}^{(p-2)/2}\le C S(u,v)^{1/2}$, adding the Lipschitz perturbation gives \eqref{eq:ud}. To meet (U2), let $e_1,\ldots,e_k,h_1,\ldots,h_m\in V$ and put
\[
 \widetilde G_l(y)=h_l g_l(\du y{e_1},\ldots,\du y{e_k}),\quad y\in V^*,
 \qquad G_l(x)=i\widetilde G_l(jx).
\]
For $1\le l\le m$, each $g_l:\R^k\to\R$ is globally Lipschitz and $C^{1,\chi}_{\loc}$ with $\chi>1/H-1$, for instance $g_l(r)=r_1+\sin r_1$. Bounded linearity of the coordinate maps verifies the extension and derivative hypotheses. With $\sigma=\mu=1$, \eqref{T} holds. Theorem~\ref{th:att}(ii) gives the assertion even when $1/2<H\le1-1/p$. In this range the time regularity supplied by the drift primitive in $V^*$ alone would not suffice for the usual H\"older version of Young's inequality. Here and below choose $\ka<H$ so close to $H$ that $\chi>1/\ka-1$. A less regular example is $g_l(r)=r_1+\upsilon(r_1)|r_1|^{1+\chi}$, where $\upsilon$ is a smooth compactly supported cutoff equal to one near zero. For $\chi<1$ its derivative is locally $\chi$-H\"older and fails to be locally Lipschitz at zero.

The spatial range need not be contained in a fixed finite-dimensional subspace. For example, take a single driving component, choose an $\X$-orthonormal sequence $(e_n)$ in $C_c^\infty(\mathcal O)$ and positive numbers $a_n$ with $\sum_n a_n(1+\|e_n\|)^3<\infty$. Define
\[
 \widetilde G(y)=\sum_{n\ge1}a_n\big(\du y{e_n}+\sin\du y{e_n}\big)e_n,\qquad y\in V^*.
\]
The series converges uniformly on bounded $V^*$-balls in $V$. The first and second derivatives of the $n$th term have operator norms bounded by $2a_n\|e_n\|^2$ and $a_n\|e_n\|^3$, respectively. Termwise differentiation proves (U2), and the restriction to $\X$ is globally Lipschitz by the embeddings. In particular $\widetilde G(j(r e_n))=a_n(r+\sin r)e_n$. Thus the range spans infinitely many modes and the growth is genuinely linear. This is still a scalar driving signal.

\smallskip\noindent\emph{A perturbation for which \eqref{eq:one} fails.}
Here we replace the global Lipschitz assumption on $P$ in \eqref{eq:pl}. Keep any $p>2$ and take $f=0$. Choose two $L^2$-normalised functions $e_1,e_2\in C_c^\infty(\mathcal O)$ with disjoint supports. Write $\xi=(u,e_1)$, $\zeta=(u,e_2)$ and put
\[
 P(u)=\gamma|\xi|^p(1-\zeta)e_2,\qquad
 K=\sup\{|(v,e_1)|:\|v\|\le1,\ (v,e_2)=0\}.
\]
Here $0<K\le c_e$ by testing with $e_1/\|e_1\|$ and using the embedding. The supremum is attained by weak compactness in $V$. The exact range of positive coefficients for which (A3) holds is
\[
                  0<\gamma<4/K^p.
\]
Indeed,
\[
 2\du{A(u)}u=-2\|u\|^p+2\gamma|\xi|^p\zeta(1-\zeta).
\]
The last term is nonpositive outside $0<\zeta<1$. Inside this strip use $(u-\zeta e_2,e_2)=0$ to get $|\xi|\le K(\|u\|+\|e_2\|)$. Since $\zeta(1-\zeta)\le1/4$, the leading coefficient in this upper bound is $-2+\gamma K^p/2<0$. Absorbing lower powers gives (A3). Conversely, if $v$ attains $K$ with $\|v\|=1$, take $u=rv+e_2/2$. Dividing by $r^p$ and sending $r\to\infty$ gives the limit $-2+\gamma K^p/2$, whereas (A3) requires a strictly negative upper limit. This proves the asserted range. In particular, $p=4$ and $0<\gamma\le c_e^{-4}$ are admissible.

Since $\|DP(u)\|_{\LL(\X,\X)}\le C(1+|u|^p)$, conditions (A1) and (A2) hold with the same $D$ as above and $L=C(1+|u|^p+|v|^p)$. On pivot balls $\|P(u)-P(v)\|_*\le C_R|u-v|$, so \eqref{eq:ud} still holds. With $q=p/(p-1)$ we have $(p+1)q=p+2q$ and
\[
 \|P(u)\|_*^q\le C\big(|u|^{pq}+|u|^{(p+1)q}\big)
             \le C\|u\|^p(1+|u|^{2q}).
\]
Thus $\varpi=2q$ and $a=2$. Choose the single column
\[
 G(u)=e_1\,\frac{\xi}{\sqrt{1+\xi^2}},\qquad F(u)=\frac{\xi^2}{\sqrt{1+\xi^2}} .
\]
Both functions are globally Lipschitz. Replacing $\xi$ by $\du y{e_1}$ gives the required smooth extension of $G$ to $V^*$. With $\sigma=\mu=0$, condition \eqref{S} follows from $\delta=1+\theta<2$. Theorems~\ref{th:exist}, \ref{th:uniq} and \ref{th:att}(i) apply for every $1/2<H<1$ and every fixed $\ep\ge0$.

To test \eqref{eq:one} put $c_i=\|e_i\|^p$, fix $M>c_1/\gamma$ and set $v=-Me_2$, $u=re_1$. Disjoint supports give the exact quotient
\[
 \frac{2\du{A(u)-A(v)}{u-v}}{|u-v|^2}
   =\frac{2\big((\gamma M-c_1)r^p-c_2M^p\big)}{r^2+M^2}
   \longrightarrow+\infty \qquad (r\to\infty).
\]
The comparison state $v$ is fixed. This rules out any finite coefficient depending on $v$ alone. Interchanging $u$ and $v$ rules out dependence on $u$ alone.

\begin{remark}
For the Navier--Stokes equations the dissipation controls $\|u-v\|^2$ and (U1) applies with $w=1$. In \eqref{eq:pl} the spatial weight can vanish where both gradients vanish. We use (U2) with a smoothing diffusion. Uniqueness for a general degenerate principal part with a nonsmoothing nonlinear diffusion remains outside the scope of this argument. For a different two-dimensional fluid problem, Blessing, Crisan and Lang \cite{BCL} obtain global well-posedness in a high-regularity vorticity space with fractional transport noise. The transport operator is outside the bounded-operator setting of (G).
\end{remark}

\subsection{The stochastic porous medium equation}\label{sec:pme}

Let $\mathcal O\subset\R^d$ be a bounded smooth domain. Fix $p>2$, set $q=p/(p-1)$ and let $\Phi(r)=|r|^{p-2}r$. The porous medium exponent is $p-1$. We consider
\begin{equation}\label{eq:pme}
 \dd u_t=\Delta\Phi(u_t)\dd t+
 \ep\sum_{k=1}^m G_k(u_t)\dd B_t^{H,k},\qquad u_0=x,
\end{equation}
with homogeneous Dirichlet boundary conditions on $\Phi(u)$. We allow signed initial data. Unlike the $p$-Laplace operator in \eqref{eq:pl}, the Laplacian here acts on a nonlinear function of the state. This changes both the pivot space and the form of the difference dissipation.

Equip $H_0^1(\mathcal O)$ with the gradient norm and put $R_D=(-\Delta_D)^{-1}:H^{-1}(\mathcal O)\to H_0^1(\mathcal O)$. We use the triple
\begin{equation}\label{eq:pmetrip}
 V=L^p(\mathcal O)\subset\X=H^{-1}(\mathcal O)\subset V^*=L^q(\mathcal O),
 \qquad (x,y)_{-1}=\du{x}{R_Dy}_{H^{-1},H_0^1}.
\end{equation}
Indeed $L^p\hookrightarrow L^2$ and $L^2\hookrightarrow H^{-1}$ is compact by duality and the Rellich theorem. The first embedding in \eqref{eq:pmetrip} is dense since its image contains the test functions. In the $L^q,L^p$ duality, the canonical injection $j$ of Section~\ref{sec:pre} is given by $jx=R_Dx$, since $(x,v)_{-1}=\int_{\mathcal O}(R_Dx)v\dd \xi$ for $v\in V$.

The variational realisation of $\Delta\Phi$ is the map $A:V\to V^*$ defined by
\begin{equation}\label{eq:pmeA}
 \du{A(u)}v=-\int_{\mathcal O}\Phi(u)v\dd \xi .
\end{equation}
In fact, writing $N_t=\ep\int_0^tG(u_r)\dd B^H_r$, equation \eqref{eq:path} becomes
\[
 \int_0^t\Phi(u_r)\dd r=R_D(x+N_t-u_t)\in H_0^1(\mathcal O).
\]
Thus the time integral of $\Phi(u)$ has zero trace. Applying $-\Delta_D$ recovers the integrated equation in $H^{-1}$. This formulation requires no pointwise-in-time trace of $\Phi(u_t)$.

\begin{theorem}[Porous medium equation]\label{th:pme}
Let $1/2<H<1$, $\ep\ge0$ and $x\in H^{-1}(\mathcal O)$. If $G:\X\to\LL(\R^m,\X)$ is globally Lipschitz, then \eqref{eq:pme} admits a global Young variational solution for each driving path on the invariant set of Lemma~\ref{lem:shift}. This existence assertion alone does not specify an adapted selection. Every such solution belongs, on each finite interval $[0,T]$, to
\[
 C([0,T];H^{-1}(\mathcal O))\cap L^p(0,T;L^p(\mathcal O))
 \quad\text{and satisfies}\quad \vr u2{[0,T];H^{-1}}<\infty .
\]
Suppose further that $G$ admits a $C^{1,\chi}_{\loc}$ extension $\widetilde G:L^q(\mathcal O)\to\LL(\R^m,L^p(\mathcal O))$ with $\chi>1/H-1$ and $G(x)=i\widetilde G(R_Dx)$. Choose $1/2<\ka<H$ so that $\chi>1/\ka-1$. Then the solution is pathwise unique and satisfies \eqref{eq:stab} with $E_0=L^q(\mathcal O)$, $p_0=1/\ka$ and $\iota_0=j$. The solutions generate a continuous random dynamical system on $H^{-1}(\mathcal O)$, compact at each positive time, with a unique tempered pullback attractor for every fixed intensity $\ep$.
\end{theorem}

\begin{proof}
Write $\|\cdot\|_r$ for the spatial $L^r$ norm. The power function induces a continuous map from $L^p$ to $L^q$, so (A1) holds. By \eqref{eq:pmeA},
\[
 \|A(u)\|_*^q=\|u\|_p^p,\qquad
 2\du{A(u)}u=-2\|u\|_p^p\le C-\|u\|_p^p-\lambda |u|_{-1}^2 ,
\]
where $|u|_{-1}^2=(u,u)_{-1}$ and the last bound follows from $p>2$ and the continuous embedding. Thus (A3) and (A4) hold with $\alpha=p$ and $\varpi=0$.

Put $W=|u|+|v|$ and $z=u-v$. The scalar power inequalities used for \eqref{eq:pl} give
\[
 (\Phi(u)-\Phi(v))z\ge c_p W^{p-2}|z|^2,\qquad
 |\Phi(u)-\Phi(v)|\le C_p W^{p-2}|z| .
\]
Consequently (A2) holds with $L=0$ and
\begin{equation}\label{eq:pmeD}
 D(u,v)=c_p\int_{\mathcal O} W^{p-2}|z|^2\dd \xi
 \ge c_p\|u-v\|_p^p .
\end{equation}
Global Lipschitz continuity gives (G) with $\sigma=\mu=1$. Since $a=1$, we have $\mu+a=2$, so \eqref{T} holds. Theorem~\ref{th:exist} proves the existence and regularity assertions.

To check the drift part of (U2), let $\|w\|_p\le1$. Weighted Cauchy--Schwarz followed by H\"older's inequality with exponents $p/(p-2)$ and $p/2$ yields
\begin{align*}
 |\du{A(u)-A(v)}w|
 &\le C_p\int_{\mathcal O} W^{p-2}|z||w|\dd \xi\\
 &\le C_p\sqrt{D(u,v)}
       \left(\int_{\mathcal O} W^{p-2}|w|^2\dd \xi\right)^{1/2}\\
 &\le C_p\sqrt{D(u,v)}\,\|W\|_p^{(p-2)/2}.
\end{align*}
Taking the supremum gives
\begin{equation}\label{eq:pmeU}
 \|A(u)-A(v)\|_*\le
 C_p\big(1+\|u\|_p^p+\|v\|_p^p\big)^{1/2}\sqrt{D(u,v)} .
\end{equation}
This is \eqref{eq:ud}. Under the extension hypothesis, Theorem~\ref{th:uniq} applies. By \eqref{eq:pmeD} the same estimate also controls $\int_0^T\|u_r-v_r\|_p^p\dd r$. Proposition~\ref{prop:coc} and Theorem~\ref{th:att}(ii) complete the proof since $\alpha=p>2$.
\end{proof}

For a concrete nonlinear multiplicative diffusion take $e_k,h_k\in L^p(\mathcal O)$, $g(r)=r+\sin r$, and set
\begin{equation}\label{eq:pmeG}
 G_k(x)=h_k g((x,e_k)_{-1}),\qquad
 \widetilde G_k(y)=h_k g\left(\int_{\mathcal O} y e_k\dd \xi\right),\quad y\in L^q(\mathcal O).
\end{equation}
Both observations are bounded linear functionals on their respective spaces. Boundedness of $g'$ and $g''$ gives the required Lipschitz and derivative estimates. The identity $jx=R_Dx$ proves compatibility, and $G_k(0)=0$.

\begin{remark}\label{rem:pme}
For the porous medium equation, Theorem~7.4(2) of \cite{BW} gives existence for a multiplicative Young integral with driving regularity greater than $3/4$. Here the driver is finite dimensional, and uniqueness for $H>1/2$ uses the additional extension hypothesis. In particular, \eqref{eq:pmeG} acts through spatial observations. A general pointwise nonlinearity need not extend continuously to $H^{-1}$. To see this, let $u_n$ alternate periodically between two values $a,b$ in equal strips of width $1/n$ in the first coordinate. Then $u_n\rightharpoonup(a+b)/2$ in $L^2$ and hence strongly in $H^{-1}$. For a continuous scalar function $f$, $f(u_n)$ likewise converges to $(f(a)+f(b))/2$ in $H^{-1}$. A continuous extension of the pointwise map would imply the midpoint identity for every $a,b$, forcing $f$ to be affine. Gess \cite{GessPM} proves attraction for linear space-time multiplicative noise. Fehrman and Gess treat nonlinear conservative noise in \cite{FGC} and linear multiplicative noise in \cite{FGL}. Here the nonlinear coefficient in \eqref{eq:pmeG} is a spatial observation followed by a prescribed profile.
\end{remark}

\smallskip\noindent\emph{A pivot-space rate for the two degenerate equations.}
For both versions of \eqref{eq:pl} above and for \eqref{eq:pme} with the extension in Theorem~\ref{th:pme}, write $d=|x-y|+M_I(b-\widetilde b)$. On the bounded sets of Theorem~\ref{th:uniq} we have
\[
 \vr{u-v}2{I;\X}\le C_{R,T}d^{1/2+1/p}.
\]
Indeed $D\ge c_p\|u-v\|^p$ follows from the pointwise weight bound. Hence $\|u-v\|_{p,I;V}\le Cd^{2/p}$ by \eqref{eq:stab}. Before bounding the weight by $S^{1/2}$, the estimate of the principal part in both cases gives
\[
 \|\Delta A_t\|_*\le C_R\big((\|u\|+\|v\|)^{(p-2)/2}\sqrt D+|u-v|\big).
\]
Since $1/q=(p-2)/(2p)+1/2$, H\"older's inequality in time and \eqref{eq:stab} give $\|\Delta A\|_{q,I;V^*}\le Cd$. The difference of the two noise primitives has $\ka$-H\"older seminorm at most $Cd$ as in Corollary~\ref{cor:approx}. Lemma~\ref{lem:var} now gives the squared bound $C(d^{1+2/p}+d^2)$, as required.

\subsection{The stochastic Cahn--Hilliard equation}\label{sec:ch}

We use the $L^2$ formulation of R\"ockner, Shang and Zhang \cite[Example~4.4, (4.24)--(4.27)]{RSZ}. See also \cite{RSZcorr} for the correction to their Wiener-driven theory. We verify the estimates directly and do not invoke a stochastic representation theorem. We retain their range of growth exponents. Here the noise is a finite-dimensional fractional Brownian motion, and the proof uses pathwise estimates. Conservation of mass determines the phase space for attraction.

Let $\mathcal O\subset\R^n$ be a bounded connected smooth domain, $1\le n\le3$. Write $\bar u=|\mathcal O|^{-1}\int_{\mathcal O}u\dd\xi$ and fix $\ell\in\R$. On the affine space $\X_\ell=\{u\in L^2(\mathcal O):\bar u=\ell\}$ consider
\begin{equation}\label{eq:ch}
 \begin{aligned}
 \dd u_t&=\Delta\big(-\Delta u_t+\Phi(u_t)\big)\dd t
       +\ep\sum_{k=1}^m G_k(u_t-\ell)\dd B_t^{H,k},\qquad u_0=x\in\X_\ell,\\
 \partial_\nu u&=\partial_\nu\big(-\Delta u+\Phi(u)\big)=0
                      \qquad\text{on }\partial\mathcal O .
 \end{aligned}
\end{equation}
Use $v=u-\ell$, the pivot $\X=\X_0$ with norm $|\cdot|=|\cdot|_{L^2}$, and
\[
 V=\{v\in H^2(\mathcal O)\cap\X:\partial_\nu v=0\},\qquad
 \|v\|=|\Delta v|.
\]
Let $\lambda_1>0$ be the first positive Neumann eigenvalue of $-\Delta$. Neumann elliptic regularity and $|v|\le\lambda_1^{-1}\|v\|$ give equivalence with the $H^2$ norm. The nonconstant Neumann modes span a dense subspace of $\X$, and $V\hookrightarrow\X$ is compact. The drift on $\X$ is
\begin{equation}\label{eq:chA}
 \du{A_\ell(v)}w=-(\Delta v,\Delta w)+(\Phi(\ell+v),\Delta w),\qquad w\in V .
\end{equation}
Membership in $L^2(0,T;V)$ gives the first boundary condition for almost every time. The second boundary condition in \eqref{eq:ch} is the natural no-flux condition in \eqref{eq:chA}. No trace of $\partial_\nu\Delta v$ is required on $H^2$. The same pairing vanishes for constant tests, as do the noise pairings since the columns take values in $\X$. Decomposing a Neumann test function into its mean and its centred part thus recovers the equation for $u$ with $\bar u_t=\ell$.

Suppose $\Phi\in C^1(\R)$ and, for some $K>0$,
\begin{equation}\label{eq:chPhi}
 2\le p\le 1+4/n,\qquad -K\le\Phi'(s)\le K(1+|s|^{p-1}),\qquad s\in\R .
\end{equation}
Assume $G:\X\to\LL(\R^m,\X)$ is globally Lipschitz and $C^{1,\chi}_{\loc}$ for some $\chi>2(1-H)$, and $F(v)=G(v)^*v$ is globally Lipschitz. The columns already take values in the centred space, so $G(0)$ may be nonzero. One can add a constant centred column to any column in \eqref{eq:saturated} with any $T_k\in\LL(\X,\X)$. Without this addition and for $T_1=\id$ the first column contributes $|v|^2/\sqrt{1+|v|^2}$ to the energy integrand.

\begin{theorem}[Cahn--Hilliard equation]\label{th:ch}
Fix $1/2<H<1$ and assume the preceding conditions. For every $\ep\ge0$ and $x\in\X_\ell$, equation \eqref{eq:ch} has a pathwise unique global Young variational solution. On every $[0,T]$, $v=u-\ell$ belongs to $C([0,T];\X)\cap L^2(0,T;V)$, has finite $2$-variation in $\X$ and satisfies the stability estimate \eqref{eq:stab} with $E_0=\X$. The solution maps form a continuous random dynamical system on $\X_\ell$, compact at every positive time.

If, in addition, there exist $R_0>0$ and $0\le b_0<\lambda_1$ such that
\begin{equation}\label{eq:chtail}
 \Phi'(s)\ge-b_0\qquad\text{for } |s|\ge R_0 ,
\end{equation}
then this system has a unique tempered pullback attractor on $\X_\ell$ for every fixed $\ep\ge0$.
\end{theorem}

\begin{proof}
Constants may depend on $\ell$ and $\mathcal O$. We work with the centred variable and fix $1-\chi/2<\ka<H$.

\smallskip\noindent\emph{Step 1. Fully local monotonicity and the drift difference.}
Set $\beta=n(p-1)/2\le2$ and $Q(v)=\|v\|_\infty^{2(p-1)}$. The Gagliardo--Nirenberg inequality and the norm equivalence on $V$ give
\begin{equation}\label{eq:chgn}
 Q(v)\le C\|v\|^\beta |v|^{2(p-1)-\beta}.
\end{equation}
For $v,w\in V$, put $z=v-w$ and $\Delta A=A_\ell(v)-A_\ell(w)$. By \eqref{eq:chPhi},
\[
 |\Phi(\ell+v)-\Phi(\ell+w)|^2
 \le C_\ell(1+Q(v)+Q(w))|z|^2 .
\]
Testing \eqref{eq:chA} first against $z$ and then against the unit ball of $V$ gives
\begin{align}
 2\du{\Delta A}z+\|z\|^2
 &\le C_\ell(1+Q(v)+Q(w))|z|^2,\label{eq:chlm}\\
 \|\Delta A\|_*^2
 &\le 2\|z\|^2+C_\ell(1+Q(v)+Q(w))|z|^2 .\label{eq:chdiff}
\end{align}
Thus $A_\ell$ is continuous from $V$ to $V^*$. By \eqref{eq:chgn}, (A2) holds with $\alpha=2$, $D=\|z\|^2$ and $\eta=\rho=C_\ell Q$. On a bounded pivot ball the coefficient in \eqref{eq:chdiff} is at most $C_{\ell,R}S(v,w)$, so (U1) holds with unit weight. Since $A_\ell(0)=0$ and $Q(v)|v|^2\le C\|v\|^2|v|^{2(p-1)}$ by \eqref{eq:chgn} and $|v|\le C\|v\|$, we have (A4) with $q=2$ and $\varpi=2(p-1)$.

\smallskip\noindent\emph{Step 2. Dissipation at fixed mean.}
Write $a_\pm=\max\{\pm a,0\}$ and put
\[
 J(v)=\int_{\mathcal O}(\Phi'(\ell+v))_+|\nabla v|^2\dd\xi,\qquad
 J_-(v)=\int_{\mathcal O}(\Phi'(\ell+v))_-|\nabla v|^2\dd\xi .
\]
Integration by parts yields
\begin{equation}\label{eq:chbalance}
 2\du{A_\ell(v)}v=-2\|v\|^2-2J(v)+2J_-(v).
\end{equation}
For all $v\in V$ we have $J_-(v)\le K\|\nabla v\|_2^2\le K|v|\|v\|$. Hence the right-hand side is at most $-\|v\|^2-2J(v)+K^2|v|^2$. Under \eqref{eq:chtail}, let $T_{R_0}(s)=\max(-R_0,\min(s,R_0))$. The gradient of $v$ vanishes almost everywhere on the two truncation levels. The Sobolev chain rule and the Neumann boundary condition give
\[
 \int_{\{|\ell+v|<R_0\}}|\nabla v|^2\dd\xi
 =-(T_{R_0}(\ell+v),\Delta v)\le R_0|\mathcal O|^{1/2}\|v\|.
\]
Since $\|\nabla v\|_2^2\le\lambda_1^{-1}\|v\|^2$, we obtain
$J_-(v)\le (b_0/\lambda_1)\|v\|^2+K R_0|\mathcal O|^{1/2}\|v\|$. The strict inequality $b_0<\lambda_1$ leaves room to absorb the last term. Splitting the remaining dissipation gives $c,\lambda>0$ such that
\begin{equation}\label{eq:chco}
 2\du{A_\ell(v)}v\le C-c\|v\|^2-\lambda|v|^2-2J(v).
\end{equation}

\smallskip\noindent\emph{Step 3. The energy estimate for all admissible powers.}
We have $\sigma=\mu=0$ in (G). If $p\le3$, then $a=(p+1)/2\le2$ and
$\delta=1+\theta(p-1)/2<2$ for any $\theta\in(2(1-\ka),1)$. Thus \eqref{S} holds. Theorems~\ref{th:exist} and \ref{th:uniq}, with Remark~\ref{rem:co} for finite times, give the solution estimates. Under \eqref{eq:chtail}, \eqref{eq:chco} gives (A3) and Theorem~\ref{th:att}(i) applies.

The remaining range $3<p\le5$ occurs only on an interval. Here the exponent in (A4) alone need not give \eqref{S} for $\ka$ close to $1/2$. We prove the estimates needed in its place. Set
\[
 h(s)=\sqrt{(\Phi'(\ell+s))_+},\qquad
 \Psi(s)=\int_0^s (1+|r|)h(r)\dd r .
\]
Since $h(r)\le C_\ell(1+|r|)^2$, for $r$ between $0$ and $s$ we have
$h(r)^2\le C_\ell(1+|s|)(1+|r|)h(r)$. Integrating and bounding the negative part of $\Phi'$ by $K$ gives
\[
 |\Phi(\ell+s)|\le C_\ell(1+|s|)(1+|\Psi(s)|).
\]
A continuous mean-zero $v$ vanishes somewhere on the interval. Integrating from such a point and using Cauchy--Schwarz, we find
\[
 \|\Psi(v)\|_\infty\le\int_{\mathcal O}(1+|v|)h(v)|v'|\dd\xi
 \le (|\mathcal O|^{1/2}+|v|)\sqrt{J(v)} .
\]
Consequently $|\Phi(\ell+v)|\le C_\ell(1+|v|)(1+(1+|v|)\sqrt{J(v)})$. Substitution in \eqref{eq:chA} gives
\begin{equation}\label{eq:chstrong}
 \|A_\ell(v)\|_*^2\le C_\ell(1+|v|^4)\big(1+\|v\|^2+J(v)\big).
\end{equation}
The additional integral is finite along any local solution before the improved estimate is used. Indeed $J(v)=J_-(v)-(\Phi(\ell+v),\Delta v)$, and Step~1 bounds $|\Phi(\ell+v)|$ by $C_{\ell,R}(1+\|v\|)$ when $|v|\le R$. Thus $J(v)\le C_{\ell,R}(1+\|v\|^2)$ on such balls.

For $I=[s,t]$ of length at most one and a driver $b$, write
\[
 \widehat E_I=1+\sup_I|v|^2+\int_I(\|v_r\|^2+J(v_r))\dd r,\qquad
 W_I=\vr v2{I;\X},\quad y_I=M_I(b)|I|^\ka .
\]
These estimates apply also to \eqref{eq:gal}, since the projections drop out against the Galerkin test functions. By \eqref{eq:chstrong}, $\|A_\ell(v)\|_{2,I;V^*}^2\le C\widehat E_I^3$. Summing \eqref{eq:partition} as in Lemma~\ref{lem:single} now gives
\[
 W_I^2\le C\widehat E_I^2+C y_I\widehat E_I^{1/2}W_I,\qquad
 W_I\le C(\widehat E_I+y_I\widehat E_I^{1/2}).
\]
In particular $\|F(v)\|_{\infty,I}\le C\widehat E_I^{1/2}$ and $\vr{F(v)}2I\le C W_I$. Choose $2(1-\ka)<\theta<1$. Interpolation gives
\[
 \vr{F(v)}{2/\theta}I\le (2\|F(v)\|_{\infty,I})^{1-\theta}\vr{F(v)}2I^\theta
 \le C(1+y_I)^\theta\widehat E_I^{(1+\theta)/2}.
\]
Since $\theta/2+\ka>1$, Young's inequality gives, for $I'\subset I$ and $w_0(r)=1$ or $e^{\lambda(r-s)}$,
\begin{equation}\label{eq:chyoung}
 2\left|\int_{I'} w_0 F(v_r)\dd b_r\right|
 \le C y_I(1+y_I)^\theta\widehat E_I^{(1+\theta)/2}
 \le \eta_0\widehat E_I+C_{\eta_0}(1+M_I(b))^N ,
\end{equation}
where $\eta_0>0$ is arbitrary and $N=2(1+\theta)/(1-\theta)$. The weight contributes only its bounded supremum and total variation.

The energy identity up to $r\in I$ and Step~2 yield
\[
 |v_r|^2+c_0\int_s^r(\|v_h\|^2+J(v_h))\dd h
 \le |v_s|^2+C(r-s)+K_0|I|\widehat E_I+
          2\left|\int_s^r F(v_h)\dd b_h\right|,
\]
where $K_0=0$ under \eqref{eq:chtail}. Taking the supremum for the first term and setting $r=t$ for the integral, choose $(1+c_0^{-1})(\eta_0+K_0|I|)\le1/2$. This gives
\begin{equation}\label{eq:chlocal}
 \widehat E_I\le C_0\big(1+|v_s|^2+(1+M_I(b))^N\big).
\end{equation}
A fixed subdivision suffices on finite intervals. Under \eqref{eq:chtail} this holds on whole unit intervals. Using the exponential weight in \eqref{eq:chco} as in \eqref{eq:wenergy}, and then \eqref{eq:chyoung} with a new $\eta_0$ such that $\eta_0 C_0\le(1-e^{-\lambda})/2$, gives
\begin{equation}\label{eq:chstep}
 |v_{s+1}|^2\le \tfrac12(1+e^{-\lambda})|v_s|^2+
          C(1+M_{[s,s+1]}(b))^N .
\end{equation}

\smallskip\noindent\emph{Step 4. Passage to the limit and attraction.}
For $p>3$, \eqref{eq:chlocal} prevents finite-time blow-up in the Galerkin equations. Together with \eqref{eq:chstrong} and the estimate for $W_I$ it gives \eqref{eq:unif}. Steps~2 and~3 of the proof of Theorem~\ref{th:exist} now apply with the ordinary growth bound of Step~1. They use \eqref{eq:unif} for compactness and (A1)--(A4) for identification, with the finite-time modification in Remark~\ref{rem:co}. No convergence of $J$ is needed. The same finite-interval bounds for solutions give \eqref{eq:preD}, so \eqref{eq:chlm} and \eqref{eq:chdiff} allow the proof of Theorem~\ref{th:uniq} with (U1). For all $p$ the continuity and measurability argument of Proposition~\ref{prop:coc} yields the cocycle. Indeed, without \eqref{eq:chtail} the extra term in the short-time upper bound for the squared norm is at most $K^2 h\sup_I|v|^2$ on an interval of length $h$, and tends to zero. Under \eqref{eq:chtail}, for $p>3$ the bounds \eqref{eq:chlocal} and \eqref{eq:chstep} give \eqref{eq:rec} with a deterministic contraction and polynomial dependence on the unit-interval driving seminorm. By \eqref{eq:poly}, Lemma~\ref{lem:ball} applies. Translation by $\ell$ carries the centred dynamics and the attractor to $\X_\ell$, preserving temperedness since $|\ell+v|^2=|\mathcal O|\ell^2+|v|^2$.

Finally, the no-flux condition can be read directly from the solution. Set
\[
 \mathcal M_t=\int_0^t\big(-\Delta v_r+\Phi(\ell+v_r)\big)\dd r,\qquad
 N_t=\ep\int_0^t G(v_r)\dd B^H_r .
\]
Indeed, $|\Phi(\ell+v)|^2\le C_\ell(1+|v|^2+Q(v)|v|^2)$ by the pointwise growth bound. Step~1 and the finite-interval pivot bound therefore give $\Phi(\ell+v)\in L^2(0,T;L^2(\mathcal O))$ and $\mathcal M_t\in L^2(\mathcal O)$. For every $w$ in the domain of the Neumann Laplacian $\Delta_N$, \eqref{eq:chA} gives $(\mathcal M_t,\Delta_N w)=(v_t-v_0-N_t,w)$, including constant tests. Self-adjointness implies $\mathcal M_t\in D(\Delta_N)$ and $\Delta_N\mathcal M_t=v_t-v_0-N_t$. Thus the time integral of the chemical potential has zero normal derivative.
\end{proof}

\begin{remark}[The double-well potential]\label{rem:chcubic}
The derivative $\Phi(s)=s^3-s$ of $(s^2-1)^2/4$ satisfies \eqref{eq:chPhi} and \eqref{eq:chtail} with $p=3$ and $b_0=0$ in dimensions one and two. The range in \eqref{eq:chPhi} stops at $7/3$ in dimension three.

For a concrete example take $a_k\in L^\infty(\mathcal O)$ and put
\begin{equation}\label{eq:chG}
 G_k(v)(\xi)=\frac{a_k(\xi)v(\xi)-\overline{a_kv}}{\sqrt{1+|v|^2}} .
\end{equation}
The numerator is the orthogonal projection of $a_kv$ onto $\X$, so its operator norm is at most $\|a_k\|_\infty$. This is a special case of \eqref{eq:saturated}. With $\Phi(s)=s^3-s$, each fixed-mass space therefore has a tempered attractor for arbitrary noise intensity in dimensions one and two. The subtraction in \eqref{eq:chG} preserves mass even for spatially varying $a_k$.

The two coefficients in \eqref{eq:chlm} do not imply failure of \eqref{eq:one}. In fact the cubic case also satisfies \eqref{eq:one}. Write $a=\ell+v$, $b=\ell+w$, $z=v-w$. Integration by parts gives
\begin{align*}
 (\Phi(a)-\Phi(b),\Delta z)
 &=\int_{\mathcal O}(1-3a^2)|\nabla z|^2\dd\xi
    -3\int_{\mathcal O}(a+b)z\nabla w\cdot\nabla z\dd\xi\\
 &\le C\|\nabla z\|_2^2+C(1+\|b\|_\infty^2)\|\nabla w\|_2^2\|z\|_\infty^2 .
\end{align*}
Here Young's inequality absorbs the term containing $a$ into $3a^2|\nabla z|^2$. Since $\|\nabla z\|_2^2\le |z|\|z\|$ and $\|z\|_\infty^2\le C\|z\|^{n/2}|z|^{2-n/2}$, the last bound is at most $\tfrac12\|z\|^2+C_\ell(1+\|w\|^4)^{4/(4-n)}|z|^2$. Adding $-\|z\|^2$ proves the claim.
\end{remark}

\begin{remark}[Why the restrictions on attraction matter]\label{rem:chmean}
No compact random set in the whole $L^2$ space can attract all mass classes. The mean is a continuous functional and the set of means of a compact set is bounded. Attraction of the countable family of integer constant initial profiles, whose means are conserved, would force that set of means to contain every integer almost surely. When $G(0)=0$ the constants are themselves equilibria. Even at fixed mean, \eqref{eq:chPhi} alone does not ensure attraction. Let $\Phi(s)=-\lambda_1s$ and let $e$ be a unit first nonconstant Neumann eigenfunction. In \eqref{eq:saturated} take $m=1$ and $T_1$ the orthogonal projection onto $e^\perp$ in $\X$. Both drift and noise vanish at every $\ell+re$, $r\in\R$. This unbounded line of equilibria excludes a compact pullback attractor on $\X_\ell$.
\end{remark}

\par\medskip

\begingroup
\small
\setlength{\bibsep}{4pt}

\endgroup

\end{document}